\documentclass{monograph}

\usepackage[utf8]{inputenc}

\usepackage{amsmath,bm}
\usepackage{amsfonts}
\usepackage{color}

\usepackage{mathrsfs}
\usepackage{graphicx} 
\usepackage{subcaption}
\usepackage{float}
\usepackage[english]{babel}
\usepackage{multirow}
\usepackage{booktabs} 

\usepackage{pgfplots,color}
\usepackage{tikz}
\usetikzlibrary{3d,calc}
\usepackage{tikz-3dplot}
\usepackage{tcolorbox}
\usepackage{enumerate}
\usepackage{bm}
\usepackage{url}
\usepackage{algorithm} 
\usepackage{algorithmic} 
\usepackage{mathtools}
\usepackage[mathcal]{euscript}
\usepackage{amssymb}

\DeclareMathOperator*{\argmin}{arg\,min}
\DeclareMathOperator{\Reg}{\texttt{Reg}}

\DeclareFontFamily{OT1}{pzc}{}
\DeclareFontShape{OT1}{pzc}{m}{it}{<-> s * [1.200] pzcmi7t}{}
\DeclareMathAlphabet{\mathpzc}{OT1}{pzc}{m}{it}

\newcommand{\BIT}{\begin{itemize}}
\newcommand{\EIT}{\end{itemize}}

\newcommand{\ie}{{i.e.}}
\newcommand{\reals}{\mathbb{R}}
\newcommand{\expect}{\mathbb{E}}

\newcommand{\regret}{\mathsf{Reg}}
\newcommand{\dregret}{\mathsf{DReg}}
\newcommand{\grad}{\nabla}
\newcommand{\hess}{\nabla^2}
\newcommand{\proj}{\mathpzc{P}}
\newcommand{\opH}{\mathpzc{H}}
\newcommand{\opC}{\mathpzc{C}}

\newcommand{\bfw}{\mathbf{w}}
\newcommand{\bfr}{\mathbf{r}}

\newcommand{\bfg}{\mathbf{g}}
\newcommand{\bff}{\mathbf{f}}
\newcommand{\bfh}{\mathbf{h}}
\newcommand{\bfl}{\boldsymbol{\ell}}
\newcommand{\bfm}{\mathbf{m}}

\newcommand{\bfH}{\mathbf{H}}
\newcommand{\bfV}{\mathbf{V}}
\newcommand{\bfS}{\mathbf{S}}
\newcommand{\bfrho}{\boldsymbol\rho}

\newcommand{\bfD}{\mathbf{D}}

\newcommand{\calX}{\mathcal{X}}
\newcommand{\calB}{\mathcal{B}}

\newcommand{\calO}{\mathcal{O}}
\newcommand{\calS}{\mathcal{S}}
\renewcommand{\calB}{\mathcal{B}}

\newcommand{\frX}{\mathfrak{X}}
\newcommand{\frR}{\mathfrak{R}}
\newcommand{\frK}{\mathfrak{K}}

\newcommand{\tilsigma}{\varsigma}

\newcommand{\norm}[1]{\left\lVert#1\right\rVert}
\newcommand{\expinv}[2]{\exp_{#1}^{-1}\left(#2\right)}
\newcommand{\llangle}{\left\langle}
\newcommand{\rrangle}{\right\rangle}

\newcommand{\BEAN}{\begin{eqnarray*}}
\newcommand{\EEAN}{\end{eqnarray*}}
\newcommand{\BEA}{\begin{eqnarray}}
\newcommand{\EEA}{\end{eqnarray}}
\newcommand{\BEQ}{\begin{equation}}
\newcommand{\EEQ}{\end{equation}}

\newcommand{\R}{\mathbb{R}}
\newcommand{\E}{\mathbb{E}}
\newcommand{\X}{\mathcal{X}}

\newcommand{\M}{\mathcal{M}}
\newcommand{\K}{\mathcal{K}}

\newcommand{\N}{\mathcal{N}}

\usepackage{nicefrac}

\newcommand{\vfX}{\mathsf{X}}
\newcommand{\vfY}{\mathsf{Y}}
\newcommand{\vfZ}{\mathsf{Z}}
\newcommand{\vfW}{\mathsf{W}}
\newcommand{\vfT}{\mathsf{T}}
\newcommand{\vfS}{\mathsf{S}}
\newcommand{\vfV}{\mathsf{V}}
\newcommand{\vfU}{\mathsf{U}}
\newcommand{\vfJ}{\mathsf{J}}
\newcommand{\vfK}{\mathsf{K}}

\newcommand{\ovka}{\kappa_u}
\newcommand{\unka}{\kappa_l}

\newcommand{\stie}{\mathsf{St}}

\renewcommand{\H}{\mathbb{H}}
\renewcommand{\S}{\mathbb{S}}

\usepackage{color}
\renewcommand*{\mathcolor}{}
\def\mathcolor#1#{\mathcoloraux{#1}}
\newcommand*{\mathcoloraux}[3]{%
  \protect\leavevmode
  \begingroup
    \color#1{#2}#3%
  \endgroup
}

\newtheorem{assumption}{Assumption}[chapter]

\newenvironment{mybox}[1]{%
\tcolorbox[savedelimiter=mybox,
savelowerto=\jobname_bspsave2.tex,
lowerbox=ignored,
colback=red!5,colframe=red!75!black,fonttitle=\bfseries,title=#1]}%
{\endtcolorbox}

\title{Riemannian Online Learning}

\maintitleauthorlist{
Xi Wang \\
The University of Sydney \\
xi.wang@sydney.edu.au
\and
Guodong Shi\\
The University of Sydney \\
guodong.shi@sydney.edu.au
}

\usepackage[backend=bibtex,style=authoryear,dashed=false,natbib=true,giveninits,
            uniquename=false,uniquelist=false,maxcitenames=2]{biblatex}
\usepackage{monograph-biblatex}
\usepackage{mwe}

\author[1]{Wang,Xi}
\author[2]{Shi,Guodong}
\affil[1]{The University of Sydney; xi.wang@sydney.edu.au}
\affil[2]{The University of Sydney; guodong.shi@sydney.edu.au}

\begin{document}

\makeabstracttitle

\begin{abstract}
In emerging fields such as machine learning, quantum computing, biomedical imaging, and robotics, data and decisions often exist in curved, non-Euclidean spaces due to physical constraints or underlying symmetries. Riemannian online optimization provides a new framework for handling learning tasks where data arrives sequentially in geometric  spaces. This monograph offers a comprehensive overview of online learning over Riemannian manifolds.
\end{abstract}

\chapter{Introduction}

\section{Riemannian Optimization}
Riemannian optimization is a powerful tool for decision-making in situations where the data and decision space are structured as non-flat spaces due to physical constraints and/or underlying symmetries~\citep{absil2008optimization}. In a Riemannian optimization problem, one seeks to minimize a function defined on a Riemannian manifold 
\begin{align*}
 \min_{x\in \K}   \bff (x)
\end{align*}
where $\K\subseteq \mathcal{M}$ is a decision set within a  manifold $\mathcal{M}$.  In emerging applications from machine learning, quantum computing, biomedical imaging, and robotics, Riemannian optimization holds the promise of providing significantly improved scalability, efficiency, and accuracy compared to their Euclidean counterparts. 

\subsection{Geometrical Deep Neural Networks} Consider a supervised learning problem on  a dataset $\{x_i, y_i\}_{i=1}^n$, where each $x_i\in \mathbb{R}^d$ is a feature vector and $y_i\in \mathbb{R}$ is the corresponding label. The standard deep-learning approach attempts to minimize a Euclidean cost function
\begin{equation}
  g(W) = \sum_{i=1}^n \ell (W_1,W_2,\dots,W_m, x_i, y_i)
\end{equation}
to train a neural network as the learning model. Here $W_j \in \R^{d_j \times k_j}$ is the weight matrix in the $j$-th layer of the  neural network, and $\ell(\cdot)$ is typically a regularized loss function capturing the difference between the neural network prediction for $x_i$ and the ground truth $y_i$.    
\begin{itemize}
\item[(i)] (Orthogonal Neural Networks) We may impose an orthogonality condition on the weight matrices $W_j$, i.e.,  $W_j^\top W_j=I$ for all $j$. The set of the $d\times k$ orthogonal matrices form the Stiefel manifold
\begin{align*}
   \mathsf{St}(d, k) = \{X\in \mathbb{R}^{d\times k}: X^\top X=I\}. 
\end{align*}
Training such a neural network with orthogonal weight matrices leads to  the following   optimization problem:
\begin{align*}
      \min        &\quad g(W) \\
      \text{s.t.} &\quad W =(W_1, \ldots, W_m), \\ 
                  &\quad W_j \in \stie(d_j, k_j),\ j\in [m].
\end{align*}
The resulting deep neural network is called the orthogonal neural network~\citep{brock2018large,lezcano2019cheap,wang2020orthogonal,li2021orthogonal}, which preserves the norm between the input and the output of each layer, implying improved stability of the performance and avoiding potentially exploding or vanishing gradients compared to the Euclidean networks.   
\item[(ii)] (Hyperbolic Neural Networks) We may also enforce that the weight matrices $W_j$ lie on the product of an Euclidean space and a hyperbolic space, i.e., $W_j = (U_j, b_j)$ with $U_j\in \mathbb{R}^{d_j\times k_j}$ and $b_j$ belonging to a $d_j$-dimensional hyperbolic space. The hyperbolic space of dimension $d$ is defined as
\begin{align*}
  \H^d = \{x\in \mathbb{R}^d: -x_1^2 + \sum_{i=2}^d x_i^2 =  1 \}.
\end{align*} 

Training such a neural network with hyperbolic weight can be formulated as the following optimization problem:
\begin{align*}
      \min        &\quad g(U, b) &\\
      \text{s.t.} &\quad U = (U_1, \ldots, U_m), & U_j \in \mathbb{R}^{d_j\times k_j},\ j \in [m], \\ 
                  &\quad b = (b_1, \ldots, b_m), & b_j \in \H^{d_j},\ j \in [m].
\end{align*}
The resulting deep neural network is termed as the hyperbolic neural network~\citep{ganea2018hyperbolic,chami2019hyperbolic,yang23hyperbolic}, which embeds the input data into a hyperbolic space. Since the volume of the hyperbolic space grows exponentially with the radius, the resulting hyperbolic embedding can significantly improve the representation capacity, especially for  data with a tree-like structure such as textual entailment data or phylogenetic trees of DNA sequences.
\end{itemize}

\subsection{Quantum Tomography} The state space of a quantum system is a complex Hilbert space with dimension $d$, denoted by $\mathcal{H}$.  Any state of the quantum system is represented by a linear Hermitian operator over $\mathcal{H}$, known as the density operator and denoted by $\rho$. The laws of quantum physics further require $\rho$ to take value in the following manifold
$$
\mathsf{Q}:=\{\rho: \rho\in \mathcal{L}(\mathcal{H}), \rho=\rho^{\dagger}, \rho\geq 0, {\rm Tr} (\rho)=1 \}.
$$
Here, $\mathcal{L}(\mathcal{H})$ is the space of linear operators over $\mathcal{H}$, $\rho^\dagger$ is the adjoint operator of $\rho$, and $\rho\geq 0$ means all eigenvalues of $\rho$ are non-negative real numbers. Quantum mechanics also strongly constrain the physically realizable measurements on a quantum state $\rho$. Formally and generally, a quantum measurement is represented by a so-called positive operator-valued measurement (POVM) over the space $\mathcal{H}$, i.e.,  $\{{M}_m \}_{m=1}^M$ 
with $\sum_{m=1}^M {M}_m^\dagger  {M}_m ={I}$. The outcome of measuring $\rho$ under $\{{M}_m \}_{m=1}^M$ takes random values from $\{1,2,\dots,m\}$, with
$$
p_m:=P(m)= {\rm Tr}(\rho {M}_m^\dagger {M}_m ). 
$$

Tomography of unknown quantum states from measurements is a foundational task for quantum computing. Practically, the procedure of quantum tomography is carried out as follows. First, we prepare $N=nM$ identical copies of an uncertain quantum state $\rho$. Then, we  perform measurement along each $\mathsf{M}_m$ within the POVM $\{\mathsf{M}_m \}_{m=1}^M$ independently for $n$ copies. Next,  for each $1\leq m\leq M$, we record the number of times that the measurement operator $\mathsf{M}_m$ is observed among those $n$ experiments, denoted by $\#m$, from the $n$ experiments. A natural estimator of the true probability $p_m$ is given by
\begin{align}
\widehat{p}_m=\frac{\#m}{n}\label{pm_est}.
\end{align}

To estimate the quantum state $\rho$ from the data $\widehat{p}_m$, one may seek to solve the following  optimization problem over the manifold  $\mathsf{Q}$ (\cite{MU2020108837})
\begin{align*}
  \min_{\rho} &\quad   \sum_{i=1}^M \Big|{\rm Tr}(\rho {M}_m^\dagger {M}_m )-\widehat{p}_m \Big|^2 + \gamma {\rm Tr} (\rho^\dagger \rho)\\
  \text{s.t.} & \quad \rho \in \mathsf{Q}. 
\end{align*}
Here the second term  $\gamma {\rm Tr} (\rho^\dagger \rho)$ in the cost function is a rank regularize since the quantum state $\rho$ tends to have a low rank.

\subsection{Diffusion Tensor Imaging Denoising}
Let there be a set of diffusion tensor magnetic resonance imaging (DT-MRI) data, denoted as $\{A_i\}_{i=1}^n$, which for example, represents the brain of a human. Physically, each $A_i \in \R^{N\times N}$ is a noisy image of the covariance  $X$ of the Brownian motion of water at the fibers of axons. Therefore, both $A_i$ and $X$ must lie on the manifold of symmetric positive-definite matrices, i.e.,
\begin{align*}
   \mathsf{SPD}(N) = \{X\in \mathbb{R}^{N\times N}: X^\top = X, X \succ 0\}. 
\end{align*}
 In diffusion tensor imaging denoising, one aims to estimate the true diffusion tensor $X$ from the noisy data $A_i \in \R^{N\times N}$, by solving the following optimization problem over the manifold $\mathsf{SPD}(N)$~\citep{fletcher2007riemannian,bonnabel2010riemannian,zhang2016first}
\begin{align*}
  \min_{X} &\quad \sum_{i=1}^n \| \log ( A_i^{-1/2} X A_i^{-1/2})\|_F^2 \\
  \text{s.t.} &\quad X \in \mathsf{SPD}(N).
\end{align*}
Here $\|\cdot\|_F$ is the Frobenius norm and $\log(\cdot)$ is the matrix logarithm.
 
\subsection{Robotic Estimation}
  Consider a rigid-body robot moving in our 3D world. The robot's pose $X$ with respect to a ground frame must adhere to the physical constraints of rigid body motion. This means $ X $ must belong to the following set
  \begin{align*}
    \mathsf{SE}(3) = \left\{ (R, t) \mid R \in \mathbb{R}^{3 \times 3}, R^\top R = I_3, \det(R) = 1, t \in \mathbb{R}^3 \right\}
  \end{align*}
  which is known as the special Euclidean group. Here $R$ represents the rotation of the robot body and $t$ represents the translation of the center of the mass. 
  
  Let there also be  $N$ reference points in the space, where the coordinate of the $i$-th point is denoted as $ m_i \in \mathbb{R}^3 $. When the robot observes the $i$-th reference point by a body-fixed camera, it can collect the projection of the reference point onto the image plane of the robot's camera, denoted as $ u_i \in \mathbb{R}^2 $. In a canonical robotic estimation problem \citep{absil2008optimization}, the robot aims to establish an estimate of its true pose $X$ by solving the following optimization problem over the group $\mathsf{SE}(3)$
\begin{align*}
  \min &\quad \sum_{i=1}^N \left\| \left(I_3 - \begin{bmatrix}
    u_i \\ 1
  \end{bmatrix}
  \begin{bmatrix}
    u_i^\top & 1
  \end{bmatrix}\right) (R m_i + t) \right\|^2\\ 
  \text{s.t.} &\quad (R, t) \in \mathsf{SE}(3).
\end{align*} 

In addition to the canonical estimation methods discussed above, a substantial body of work focuses on estimation and filtering techniques for robotic systems. These techniques also leverage the principles of Riemannian optimization, treating the robot's configuration space as a Riemannian manifold to exploit its geometric structure for more efficient and accurate computations~\citep{zhang2021pose,goor2021equivariant,bouazza2023equivariant}.

\subsection{Optimizing while Respecting the Geometry}
The decision sets of these examples, either being a manifold or a group,  fall into the general class of Riemannian manifolds. There are two  general approaches to these optimization problems over a Riemannian manifold. The first {\em Euclidean embedding} approach is to embed the Riemannian manifold in a high-dimensional Euclidean space, solve the Euclidean problem by traditional optimization algorithms ignoring the manifold geometry, and finally project the Euclidean solution onto the manifold to obtain a Riemannian solution. Or, one may exploit the methodology of \textit{Riemannian optimization}, by leveraging the intrinsic  geometry of the underlying manifold and develop algorithms that preserve the geometry in the iterations. 

The premise of Riemannian optimization is twofold. First, embedding a manifold into a Euclidean space unavoidably introduces a redundancy in dimensionality. According to the Whitney's Embedding Theorem~\citep{whitney1944self}, any $d$-dimensional manifold can be embedded into a Euclidean space of dimension $2d$. The Nash's Embedding Theorem~\citep{nash1954c1} further assures that an embedding that preserves the metric can be achieved in a Euclidean space of dimension $d(d+1)/2$. This higher dimensionality in the embedded Euclidean space adds to additional computational complexity, while Riemannian optimization operates directly on the manifold, bypassing the computational overhead associated with the redundant dimensions. Second, projecting an optimal Euclidean solution back to the manifold has no guarantee of optimality for the original Riemannian problem. In contrast, Riemannian optimization is designed to preserve the geometry of the manifold in the iterative updates, ensuring that all iterates are feasible to the physical constraints and guaranteeing the optimality of the solution.


\section{Online Learning}
The concept of {online optimization} refers to a learning framework in which an online learner makes sequential decisions in an unknown environment~\citep{hazan2016introduction}. Closely related to multi-armed bandit optimization and reinforcement learning, online optimization views the decisions as a repeated learning process over a time horizon $t\in [T]$. 

Formally, online optimization is portrayed as a game between a learner and an adversary. At each time step $t \in [T]$, the learner selects a decision from a strategy set $\K \subset \R^n$. Concurrently, an adversary (or the environment) generates a loss function $\bff_t: \K \to \R$ from a predetermined class of functions, which the learner is unaware of beforehand. The learner then incurs a loss of $\bff_t(x_t)$ and receives feedback, which is utilized to adjust the strategy for subsequent rounds. Generally, there are two types of feedback, full information feedback, where the entire function $\bff_t$ is disclosed to the learner, and bandit feedback, where only the value of $\bff_t(x_t)$ is revealed.

\subsection{Regret}

The main difference between online optimization and classical optimization is the timing of the loss function. In online optimization, the loss function is revealed only after the learner has made a decision. Furthermore, this loss function may be chosen arbitrarily or even adversarially, making prediction of future losses impossible. As a result, analyzing the convergence of an online optimization algorithm is impractical. 

Instead, the performance of an online optimization algorithm is evaluated through the concept of (static) regret, defined by~\citep{hazan2016introduction}
\begin{align*}
    \regret(T) = \sum_{t=1}^T \bff_t(x_t) - \min_{x\in \K} \sum_{t=1}^T \bff_t(x).
\end{align*}
This notion of regret measures the difference between the cumulative loss of the learner and the loss of the best fixed strategy that could have been chosen with perfect hindsight after observing the entire sequence of loss functions. A smaller regret indicates better performance, and the goal of online optimization is to achieve \textit{no-regret}, meaning that regret grows sublinearly with the number of rounds~\citep{srinivas2010gaussian}, i.e.,
\begin{align*}
    \lim_{T\to \infty} \frac{\regret(T)}{T} = 0.
\end{align*}

\subsection{Dynamic Regret}\label{subsec:chap1-dynamic-reg}
The static regret provides a measure of the algorithm's overall performance over a long time horizon. However, sometimes we can shift our focus to how well the algorithm performs in each round, i.e., the gap between the current decision and the optimal decision for that round. This is captured by the so-called dynamic regret, which assesses the performance of online optimization algorithms against a comparator sequence ${u_1, u_2, \ldots, u_T}$. The resulting dynamic regret is defined as \citep{jadbabaie15online}

\begin{align*} \dregret( u_1, u_2, \ldots, u_T) = \sum_{t=1}^T \bff_t(x_t) - \sum_{t=1}^T \bff_t(u_t). 
\end{align*} 

Generally, one can not expect the dynamic regret to be sublinear with the time horizon $T$, as the comparator sequence can be chosen adversarially. Sublinear dynamic regret is achievable in two extreme cases. First, if the comparator sequence is fixed, i.e., $u_t = u$ for all $t$, then the dynamic regret is reduced to the static regret, which can be sublinear over time. Second, if the function $\bff_t$ is fixed, i.e., $\bff_t = \bff$ for all $t$, then the problem becomes an offline optimization problem. In this case, the dynamic regret is bounded by the convergence rate. These observations suggest that dynamic regret is influenced by the flexibility of the comparator sequence and the adaptability of the cost functions, both of which are aspects of the \textit{regularity} of the online optimization problem. 

We may consider the following  quantities that reflect the regularity of the problem~\citep{zhao2020dynamic}
\begin{itemize}
\item (Path length): $P_T := \sum_{t=2}^{T} d(u_t,u_{t-1})$,
which measures the flexibility of the comparator sequence;
\item (Gradient variation): $V_T:=\sum_{t=2}^{T}\sup_{x\in \K} \|\nabla \bff_t(x) - \nabla \bff_{t-1}(x)\|^2$,
which measures the adaptability of the cost function.
\end{itemize}
It then becomes possible to bound the dynamic regret with respect to these regularity quantities. A small dynamic regret can be achieved if any of the quantities is small.

\subsection{Minimizing Regret: Exploration vs. Exploitation Tradeoff}
Arguably the most fundamental algorithm for online optimization is the Online Gradient Descent (OGD) algorithm, which takes the following form~\citep{zinkevich2003online}
\begin{align*}
    x_{t+1} = \proj_{\K} \left( x_t - \eta_t \nabla \bff_t(x_t) \right),
\end{align*}
where $\proj_{\K}$ is the projection operator onto the set $\K$, and $\eta_t$ is the step size (or learning rate) at time $t$. It turns out that, as shown in \cite{zinkevich2003online}, the regret of the OGD algorithm can be controlled by its linearized  regret, i.e.,
\begin{align}\label{eq:chap1-euogd-lregret}
\regret(T) \le \sum_{t=1}^T \llangle -\nabla \bff_t(x_t), x^{*}-x_t \rrangle,
\quad
x^{*}= \arg\min_{x\in\K} \sum_{t=1}^T \bff_t(x).
\end{align}
Leveraging the linearity, we obtain the bound
\begin{align}\label{eq:chap1-euogd-regret}
\regret(T) \le \frac{D^{2}}{2,\eta_T} + \frac{G^{2}}{2} \sum_{t=1}^T \eta_t,
\end{align}
where $D$ is the diameter of the set $\K$, and $G$ is the bound of the gradient of the loss function $\bff_t$. 
By selecting the step size as $\eta_t = \frac{D}{G\sqrt{t}}$, the optimal (minimal) value of this regret upper bound   can be achieved as 
\begin{align*} 
    \regret(T) \leq \frac{3}{2}DG\sqrt{T}. 
\end{align*} 
The optimal learning rate $\eta_t = {D}/({G\sqrt{t}})$ reflects the trade-off between exploration and exploitation in online optimization. A greater learning rate allows for more aggressive exploration of the decision space, but it can result in higher regret due to the term ${G^2}\sum_{t=1}^T \eta_t/2$. Conversely, a smaller learning rate enables more effective exploitation of past information, but it may also increase regret due to the term  ${D^2}/({2\eta_T})$. In either scenario, the regret bound becomes more conservative. These insights underscore the critical importance of the learning rate  that balances exploration and exploitation in online optimization, which goes beyond the OGD algorithm and applies also to bandit convex optimization and reinforcement learning. 

\section{Riemannian Online Learning}
The Riemannian online optimization attempts to combine the strengths of Riemannian optimization and online learning, and develop efficient algorithms for online decision-making problems on Riemannian manifolds. 
\subsection{Online Decisions in Riemannian Spaces}

In Riemannian online optimization, a learner makes sequential decisions $x_t$ on a subset $\K$ of a Riemannian manifold $\mathcal{M}$ at each time $t \in [T]$. Afterwards, a loss function $\bff_t: \K \to \R$ is revealed to the learner, who then incurs the loss $\bff_t(x_t)$ and receives full or bandit feedback to update the strategy.

\begin{mybox}{Riemannian Online Optimization }

  {\bf Initialize} Manifolds $\mathcal{M}$ and subset $\K$.
  \medskip

  For $t=1,2,\dots,T$ do
  \begin{itemize}
  \item An online learner chooses a strategy $x_t$ from the subset $\K$;
  \item An adversary (or environment) produces a loss function $\bff_t: \K \to \R $ of which the learner has no prior knowledge;
  \item The learner incurs the loss $\bff_t(x_t)$, and receives the feedback to update the strategy for the next round.
  \end{itemize}
  \tcblower
\end{mybox}

The performance of a Riemannian online optimization algorithm is evaluated in terms of static regret and dynamic regret defined by
\begin{align*}
    \regret(T) &= \sum_{t=1}^T \bff_t(x_t) - \min_{x\in \K} \sum_{t=1}^T \bff_t(x);\\
    \dregret( u_1, u_2, \ldots, u_T) &= \sum_{t=1}^T \bff_t(x_t) -  \sum_{t=1}^T \bff_t(u_t),
\end{align*}
where  $\{ u_1, u_2, \ldots, u_T\}$ is a comparator sequence with $u_k\in\K$ for each $\K$. 

\subsection{Regret vs Geometry}
Extending the online learning framework to Riemannian spaces is far from straightforward. Although the offline Riemannian gradient‐descent algorithm follows naturally from its Euclidean counterpart, online algorithms face an additional obstacle: the analogue of the linearized regret in~\eqref{eq:chap1-euogd-lregret} is, according to~\cite{Alexdru2016what}, neither linear, convex, nor concave. As a result, the bound in~\eqref{eq:chap1-euogd-regret} must explicitly incorporate geometric terms. In particular, the curvature of manifolds, which measures the deviation from flat Euclidean space, becomes pivotal. Whereas Euclidean spaces differ only by dimension, Riemannian manifolds exhibit diverse curvature profiles, and these differences directly affect learning dynamics. Thus, the core objective of Riemannian online optimization is to balance exploration and exploitation with respect to the underlying geometry and to obtain optimal regret bounds related to curvature.

Achieving this objective is non-trivial meets several challenge arised in geometry, we briefly list two main challenge below.

The first one in the projection feasibility. Online algorithms must keep each iterate within a bounded strategy set via a projection map. Unlike the Euclidean case, such a projection may not to be a contraction and can even be not well-defined. For example, on the unit sphere, the projection onto a closed hemisphere is expansive map, as shown in~\cite{wang2023online}.  This undermines the standard Euclidean proof techniques that rely on non-expansiveness. 

The second main challenge is the error amplification under noise. In negatively curved (hyperbolic) spaces, geodesics emanating from the same point diverge exponentially~\citep{hamilton2021a}.  Hence, a seemingly negligible \(10^{-16}\) noise of in the descent direction can more than double the distance to the optimum after a moderate geodesic step, .which dramatically amplifies directional noise and makes robust descent much harder.

These obstacles illustrate that designing online algorithms and analyzing regret bounds on general Riemannian manifolds remains an open and challenging task.

\section{Scope and Organization}
In this monograph, we offer a unified overview of the state-of-the-art algorithms for online optimization over Riemannian manifolds. We also present a detailed and systematic analysis of achievable regret for those algorithms. The study emphasizes how the curvature of manifolds influences the trade-off between exploration and exploitation, and the performance of the algorithms.

The remainder of this monograph is organized as follows. In Chapter 2, we briefly introduce Riemannian manifolds, together with the preliminary knowledge of Riemannian optimization and Euclidean online optimization.  In Chapter 3, we present the fundamental Riemannian online gradient descent algorithm under full information feedback and analyze the achievable regret on both Hadamard manifolds and general manifolds. In Chapter 4, we extend the Riemannian online gradient descent algorithm to the bandit feedback setting. In Chapters 5 and 6, we turn to two advanced Riemannian online optimization algorithms designed for dynamic regret minimization, the Riemannian online extra gradient descent and the Riemannian online optimistic gradient descent, respectively.

\chapter{Preliminaries}\label{chap:prelim}
This chapter introduces basic concepts, algorithms, and theories for Riemannian geometry and online optimization that facilitate our later discussions on Riemannian online learning algorithms. 
\section{Riemannian Geometry}
 
\subsection{Differential Manifolds}

A differential manifold is a topological space that is locally diffeomorphic to an open set in Euclidean space at each point and allows for a globally defined differential structure. 
\begin{definition}[Smooth Manifolds]
    Let $\M$ be a second-countable Hausdorff topological space. If there exists a family of open covers $\{\mathcal U_\alpha\}_{\alpha\in I}$ of $\M$ and a corresponding family of maps $\varphi_\alpha: \mathcal{U}_\alpha \rightarrow \R^n$, satisfying the following conditions, then $\M$ is called a smooth manifold
    \begin{itemize}
        \item [(i)] For any $\alpha\in I$, the map $\varphi_\alpha: \mathcal{U}_\alpha \rightarrow \R^n$ is a homeomorphism from the open set $\mathcal{U}_\alpha$ to its image $\varphi_\alpha\left(\mathcal{U}_\alpha\right)$ in $ \R^n$.
        \item [(ii)] For any $\alpha,\beta \in I$, if $\mathcal{U}_\alpha \cap \mathcal{U}_\beta = \mathcal W \neq \emptyset$, then the transition map
        \begin{align*}
            \varphi_\beta \circ \varphi^{-1}_\alpha: \varphi_\alpha\left(\mathcal W \right) \rightarrow \varphi_\beta\left(\mathcal W \right)
        \end{align*}
        is an infinitely differentiable map in $\R^n$.
    \end{itemize}
\end{definition}
In the above definition, we term $n$ as the dimension of the manifold, denoted by ${\rm dim} \M=n$. Each pair $\left(\mathcal{U}_\alpha,\varphi_\alpha\right)$ is called a coordinate chart of the manifold, and the family of all coordinate charts $\left\{\left(\mathcal{U}_\alpha,\varphi_\alpha\right)\right\}_{\alpha\in I}$ is called an atlas of the manifold. If $p \in \mathcal{U}_\alpha$, and denote $x^i(p)$ by the $i$-th component of the mapping $\varphi_\alpha(p)$; then $\left(x^1(p), x^2(p), \ldots, x^n(p)\right)$ is called the local coordinate representation of the point $p$ in the coordinate chart $\left(\mathcal{U}_\alpha,\varphi_\alpha\right)$. 


\begin{example}[Euclidean Space]
    The $n$-dimensional Euclidean space $\R^n$ itself is an $n$-dimensional $C^\infty$ manifold. The altas of $\R^n$ consists of a single coordinate chart $\left(\R^n, \text{Id}\right)$, where $\text{Id}$ is the identity map. 
\end{example}

\begin{example}[Sphere]\label{ex:chap2-sphere}
    The $n$-dimensional sphere $\mathbb{S}^n$ is defined as
    \begin{align*}
        \mathbb{S}^n = \Big\{x\in \R^{n+1}:\ \sum_{i=i}^{n+1} x_i^2 = 1 \Big\}.
    \end{align*}
 An atlas of $\mathbb{S}^n$ can be constructed with two coordinate charts. \begin{itemize}
 \item In the first chart, the open set is given by $$\mathcal{U}_1 = \S^n \setminus \{ (0,0,\ldots,0,1)\},$$ and the map $\varphi_1: \mathcal{U}_1 \rightarrow \R^n \setminus \{0\}$  is defined as
    \begin{align*}
        \varphi_1(x) = (y_1,y_2,\ldots,y_n) = \left(\frac{x_1}{1-x_{n+1}}, \frac{x_2}{1-x_{n+1}}, \ldots, \frac{x_n}{1-x_{n+1}}\right).
    \end{align*}
    Noting that 
    \begin{align*}
      \norm{y}^2 = \sum_{i=1}^{n} y_i^2 = \frac{\sum_{i=1}^{n} x_i^2}{(1-x_{n+1})^2} = \frac{1-x_{n+1}^2}{(1-x_{n+1})^2} = \frac{1+x_{n+1}}{1-x_{n+1}},
    \end{align*}
    the inverse map $\varphi_1^{-1}$ is given by
    \begin{align*}
        \varphi_1^{-1}(y) = \left(\frac{2y_1}{\norm{y}^2+1}, \frac{2y_2}{\norm{y}^2+1}, \ldots, \frac{2y_n}{\norm{y}^2+1}, \frac{\norm{y}^2-1}{\norm{y}^2+1}\right),
    \end{align*}
    showing that $\varphi_1$ is a homeomorphism from $\mathcal U_1$ to its image $\R^n \setminus \{0\}$. 
    \item In the second chart, the open set is given by $$\mathcal{U}_2 = \S^n \setminus \{ (0,0,\ldots,0,-1)\},$$ and the map $\varphi_2: \mathcal{U}_2 \rightarrow \R^n$ is defined as
    \begin{align*}
        \varphi_2(x) = \left(\frac{x_1}{1+x_{n+1}}, \frac{x_2}{1+x_{n+1}}, \ldots, \frac{x_n}{1+x_{n+1}}\right).
    \end{align*}
    Similarly, the inverse map $\varphi_2^{-1}$ is given by
    \begin{align*}
        \varphi_2^{-1}(y) = \left(\frac{2y_1}{1-\|y\|^2}, \frac{2y_2}{1-\|y\|^2}, \ldots, \frac{2y_n}{1-\|y\|^2}, \frac{1+\|y\|^2}{1-\|y\|^2}\right),
    \end{align*}
   indicating that $\varphi_2$ is also a  homeomorphism from $\mathcal U_2$ to its image $\R^n \setminus \{0\}$.
\end{itemize}
    Next, we examine the transition maps between the two coordinate charts. For any $x\in \mathcal{U}_1 \cap \mathcal{U}_2$, we have
    \begin{align*}
        \varphi_2 \circ \varphi_1^{-1}(y) = \frac{y}{\|y\|^2}.
    \end{align*}
    Since $\norm{y} \neq 0$, the transition map $\varphi_2 \circ \varphi_1^{-1}$ is infinitely differentiable.  Therefore, the $n$-dimensional sphere $\mathbb{S}^n$ with the above atlas is an $n$-dimensional smooth manifold.
\end{example}

\begin{definition}[Differentiable Maps] \label{def:chap_2_diff_map}
  Let $\mathcal{M}$ and $\mathcal{N}$ be two  smooth manifolds 
 and let $\bff:\mathcal{M} \rightarrow \mathcal{N}$ be a map between them. If for any $p \in \mathcal{M}$, and for any coordinate chart $\left(\mathcal{V}, \psi\right)$ near $q = \bff(p) \in \mathcal{N}$, there exists a local coordinate chart $\left(\mathcal{U}, \varphi\right)$ near $p$ such that the representation of $\bff$ in these local coordinate charts 
  \begin{align}\label{eqdiff func} 
    \psi \circ \bff \circ \varphi^{-1}: \varphi(\mathcal{U}) \rightarrow \psi(\mathcal{V}) \end{align} is infinitely differentiable, then $\bff$ is called an infinitely differentiable ($C^\infty$) map on the manifold $\mathcal{M}$. 
\end{definition}

Specifically, when $\mathcal{N} = \mathbb{R}$, a map satisfying Definition~\ref{def:chap_2_diff_map} is referred to as a $C^\infty$ function on the manifold $\mathcal{M}$. The set of all $C^\infty$ functions on the manifold $\mathcal{M}$ forms a vector space, where vector addition and scalar multiplication are defined pointwise, i.e., for any $a\in \mathbb{R}$ and any $C^\infty$ functions $\bff, \bfg: \mathcal{M} \rightarrow \mathbb{R}$, we have
\begin{align*}
    (\bff + \bfg) (p) &= \bff(p) + \bfg(p)\\
    (a\cdot\bff)(p) &= a\cdot\bff(p).
\end{align*}
The vector space of $C^\infty$ functions on $\mathcal{M}$ is denoted by $C^\infty(\mathcal{M})$.

\subsection{Derivations}
  Let $\bff: \mathbb{R}^n \rightarrow \mathbb{R}$ be a $C^\infty$ function, $p \in \mathbb{R}^n$ a point, and $v \in \mathbb{R}^n$ a direction. In the Euclidean space  $\mathbb{R}^n$, the directional derivative of $\bff$ at $p$ in the direction $v$ is defined as
\begin{align*}
    {\partial}_v (\bff)(p) = \lim_{t \rightarrow 0} \frac{\bff(p+tv) - \bff(p)}{t}.
\end{align*}
This Euclidean directional derivative operator ${\partial}_v$ satisfies both linearity and the Leibniz rule. That is, for any $C^\infty$ functions $\bff, \bfg: \mathbb{R}^n \rightarrow \mathbb{R}$ and any scalar $a,b \in \mathbb{R}$, we have:
\begin{align}
  \label{eq:chap2-eu-dir-der-1}{\partial}_v(a\bff+b\bfg) = a {\partial}_v({ \bff}) + b {\partial}_v ( \bfg)  ,\\
  \label{eq:chap2-eu-dir-der-2}{\partial}_v(\bff\bfg) = \bff \cdot{\partial}_v (\bfg)   + \bfg \cdot {\partial}_v( \bff). 
\end{align}

The directional derivative on a manifold can be established by generalizing the properties \eqref{eq:chap2-eu-dir-der-1} and \eqref{eq:chap2-eu-dir-der-2} for ${\partial}_v$ to the manifold setting. An operator $ \vfX_p: C^{\infty}(\mathcal{M}) \rightarrow \mathbb{R} $ is called a derivation at the point $ p $ if it satisfies
\begin{itemize}
  \item[(i)] $\vfX_p(a \bff+b \bfg) = a \vfX_p(\bff) + b \vfX_p(\bfg), \quad \forall a,b \in \R, \forall \bff,\bfg\in C^{\infty}(\M),$
  \item[(ii)] $\vfX_p(\bff\bfg)=\vfX_p(\bff)\cdot \bfg +\vfX_p(\bfg)\cdot \bff , \quad \forall \bff,\bfg\in C^{\infty}(\M).$
\end{itemize}
 
  \begin{example}[Directional Derivatives in Local Chart]
    Consider a point $p \in \mathcal{M}$ and a local coordinate chart $\left(\mathcal{U}, \varphi\right)$ around $p$ with $\varphi(\mathcal{U})\subseteq \R^n$. We can define the operator $\frac{\partial}{\partial x^i}\Big|_p: C^{\infty}(\mathcal{M}) \rightarrow \mathbb{R}$ as follows:
    \begin{align}\label{eq:chap2-local-resp-tg}
      \frac{\partial}{\partial x^i}\Big|_p (\bff):= \frac{\partial \bff\circ\varphi^{-1}}{\partial x_i}(\varphi(p)).
    \end{align}
    Here, the right-hand side of \eqref{eq:chap2-local-resp-tg} represents the standard partial derivative in Euclidean space, since the function $f \circ \varphi^{-1}$ maps from $\mathbb{R}^n$ to $\mathbb{R}$.
    It is straightforward to verify that
    \begin{align*}
      \frac{\partial}{\partial x^i}\Big|_p(a \bff+b \bfg) &= \frac{\partial (a \bff+b \bfg) \circ \varphi^{-1}}{\partial x_i}\left(\varphi(p)\right) \\ 
      &= a \frac{\partial \bff \circ \varphi^{-1}}{\partial x_i}\left(\varphi(p)\right) + b \frac{\partial \bfg \circ \varphi^{-1}}{\partial x_i}\left(\varphi(p)\right)\\
      &= a \frac{\partial}{\partial x^i}\Big|_p(\bff) + b \frac{\partial}{\partial x^i}\Big|_p(\bfg).
    \end{align*}
    \begin{align*}
      \frac{\partial}{\partial x^i}\Big|_p(\bff\bfg) &= \frac{\partial (\bff\bfg) \circ \varphi^{-1}}{\partial x_i}\left(\varphi(p)\right)\\
      &= \frac{\partial \left\{ \left(\bff \circ \varphi^{-1}\right) \cdot \left(\bfg \circ \varphi^{-1}\right)\right\}}{\partial x_i}
      \left(\varphi(p)\right) \\
      &= \left(\frac{\partial \bff \circ \varphi^{-1}}{\partial x_i}\left(\varphi(p)\right)\right) \cdot \left(\bfg \circ \varphi^{-1}\right)\left(\varphi(p)\right) \\
      &\quad + \left(\bff \circ \varphi^{-1}\right)\left(\varphi(p)\right) \cdot \left(\frac{\partial \bfg \circ \varphi^{-1}}{\partial x_i}\left(\varphi(p)\right)\right)\\
      &= \frac{\partial}{\partial x^i}\Big|_p(\bff) \cdot \bfg(p) + \bff(p) \cdot \frac{\partial}{\partial x^i}\Big|_p(\bfg).
    \end{align*}
    Hence, the operator $\frac{\partial}{\partial x^i}\big|_p$ is a derivation at the point $p$, and is referred to as the directional derivative along the $i$-th coordinate direction at $p$. \hfill$\square$
  \end{example}
  \begin{example}[Tangent Vectors of a Curve]\label{ex:chap2-gamma-dot}
    Let $p \in \mathcal{M}$. A smooth curve passing through $p$ is represented by a $C^\infty$ map $\gamma: [-a, a] \to \mathcal{M}$ such that $\gamma(0) = p$. The tangent vector of the curve at $t=0$ is defined as the operator $\dot{\gamma}(0): C^{\infty}(\mathcal{M}) \to \mathbb{R}$, given by
    \begin{align*}
        \dot\gamma(0) (\bff) = \frac{d}{dt}\Big|_{t=0} \left( \bff \left(\gamma (t)\right) \right).
    \end{align*}
    Similar to $\frac{\partial}{\partial x^i}\big|_p$, the operator $\dot{\gamma}(0)$ is a derivation at the point $p$. \hfill$\square$
  \end{example}
  \subsection{Tangent Space}
  The set of all derivations at a point $p\in\mathcal{M}$ forms a vector space, with vector addition and scalar multiplication defined as $(\vfX_p + \vfY_p)(\bff) = \vfX_p(\bff) + \vfY_p(\bff)$ and $(a\vfX_p)(\bff) = a\vfX_p(\bff)$, respectively. This vector space is called the {\em tangent space} of $\mathcal{M}$ at $p$,  denoted by $T_p\mathcal{M}$. The following theorem shows that the tangent space is finite-dimensional, with its dimension being equal to that of the manifold.

  \begin{theorem}[Dimension of Tangent Space, \citealp{tu2011manifolds}, Proposition 8.9] \label{thm1-c2}
    Let $p \in \mathcal{M}$ and $\left(\mathcal{U}, \varphi\right)$ be a coordinate chart around $p$. Then, the operators $\frac{\partial}{\partial x^1}\Big|_p, \frac{\partial}{\partial x^2}\Big|_p, \ldots, \frac{\partial}{\partial x^n}\Big|_p$ form a basis for the tangent space $T_p\mathcal{M}$. Therefore, the dimension of the tangent space at $p$ is equal to the dimension of the manifold, i.e., ${\rm dim} T_p\mathcal{M} = n$. 
  \end{theorem}

  \begin{example}[Tangent Space of $\mathbb{R}^n$]  
    Let $p \in \mathbb{R}^n$. Since $\mathbb{R}^n$ serves as its own local coordinate chart, the basis for the tangent space $T_p\mathbb{R}^n$ at $p$ is given by the directional derivatives along the standard basis vectors, i.e., $\Big\{ \frac{\partial}{\partial x^i}\Big|_p \Big\}_{i=1}^n$. In this case, the tangent space $T_p\mathbb{R}^n$ is isomorphic to $\mathbb{R}^n$. \hfill$\square$
  \end{example}

  \begin{example}[Tangent Space of Sphere]  
   Let $p = (p_1, p_2, \ldots, p_{n+1}) \in \mathbb{S}^n$. As described in Example~\ref{ex:chap2-sphere},   the first coordinate chart is given by
    \begin{align*}
    &\mathcal{U}_1 = \mathbb{S}^n \setminus \{ (0, 0, \ldots, 0, 1) \}, \\
    &\varphi_1(x) =(y^1,y^2,\dots,y^n) =\left( \frac{x_1}{1 - x_{n+1}}, \frac{x_2}{1 - x_{n+1}}, \ldots, \frac{x_n}{1 - x_{n+1}} \right).
    \end{align*}
  From Theorem \ref{thm1-c2},  the tangent space $T_p\mathbb{S}^n$ is spanned by the basis vectors $\Big\{ \frac{\partial}{\partial y^i}\Big|_p \Big\}_{i=1}^n$. Since $\mathbb{S}^n$
    is a subset of $\R^{n+1}$, we may rewrite $\frac{\partial}{\partial y^i}\Big|_p$ in terms of the standard basis vectors of $\mathbb{R}^{n+1}$. Specifically, we have:
    \[
    \frac{\partial}{\partial y^i} = \sum_{j=1}^{n+1} \frac{\partial x_j}{\partial y^i}\Big|_p \frac{\partial}{\partial x_j}.
    \]
    It is important to emphasize that the derivatives on the right-hand side of the above equation are standard Euclidean derivatives.
    
    Through direct computation, we obtain
    \begin{align*}
      & \frac{\partial x_j}{\partial y^i}\Big|_p = \delta_{ij}(1 - p_{n+1}) - p_i p_j, &\quad i,j = 1, 2, \ldots, n; \\
      & \frac{\partial x_{n+1}}{\partial y^i}\Big|_p = p_i(1 + p_{n+1}), &\quad i = 1, 2, \ldots, n.
    \end{align*}
    Therefore, the basis vectors $\left\{ \frac{\partial}{\partial y^i}\Big|_p \right\}_{i=1}^n$ can be represented by the   vector 
    \begin{align} \label{eq:chap2-sphere-xi}
      \xi_i = \begin{pmatrix}
         \frac{\partial x_1}{\partial y^i}\big|_p\\
          \frac{\partial x_2}{\partial y^i}\big|_p\\
          \vdots\\
          \frac{\partial x_{n+1}}{\partial y^i}\big|_p
      \end{pmatrix}
       = \begin{pmatrix}
         -p_i p_1\\
          -p_i p_2\\
          \vdots\\
          1-p_{n+1} - p_i^2\\
          \vdots\\
          -p_i p_{n} \\
          p_i+ p_i p_{n+1}
      \end{pmatrix} \in \R^{n+1},\ \ i \in [N]
    \end{align}

    Now, in Euclidean geometry, the tangent (hyper)plane to the sphere at $p$ can be formulated as
    \begin{align*}
      \Pi_p(\mathbb{S}^n):= \{x \in \R^{n+1}:  p^T x = 0\}.
    \end{align*}
    It is easy to verify that 
    \begin{align}\label{eq:chap2-sphere-tangent}
        \nonumber & p^T \xi_i = 0, \quad  &i\in[N]; \\
        & \xi_i^T \xi_j = \frac{4}{(1+\|y\|^2)^2} \delta_{ij}, \quad &i,j\in [N],
    \end{align}
    which shows that the vectors $\xi_i$ lie in the tangent plane $\Pi_p(\mathbb{S}^n)$ and are orthogonal to each other. Therefore, all the $\xi_i$ spans $\Pi_p(\mathbb{S}^n)$. In this case, the tangent space $T_p\mathbb{S}^n$ at $p$ is isomorphic to the tangent plane $\Pi_p(\mathbb{S}^n)$. This consistency demonstrates that the abstract definition of the tangent space in differential manifolds coincides with the intuitive notion of the tangent plane in Euclidean spaces.  \hfill$\square$
  \end{example}

  By collecting the tangent spaces at each point, we construct the tangent bundle of the manifold $\mathcal{M}$, denoted by $T\mathcal{M} = \bigcup_{p\in \mathcal{M}} T_p\mathcal{M}$. A map $\vfX: \mathcal{M} \rightarrow T\mathcal{M}$ that assigns to each point $p \in \mathcal{M}$ a tangent vector $\vfX(p) \in T_p\mathcal{M}$ is called a vector field on the manifold $\mathcal{M}$. Moreover, if $\bff$ is a $C^\infty$ function on $\mathcal{M}$, the map 
    \begin{align*}
      \vfX \bff: \mathcal{M} \rightarrow \mathbb{R}, \quad p \mapsto \vfX(p)(\bff)
    \end{align*}
    defines a function on $\mathcal{M}$. The smoothness of a vector field $\vfX$  depends on the smoothness of the function $\vfX \bff$.
    \begin{definition}[\cite{chen1999lectures}]
      Let $\vfX: \mathcal{M} \rightarrow T\mathcal{M}$ be a vector field on the manifold $\mathcal{M}$. If for any $\bff \in C^{\infty}(\mathcal{M})$, we have $\vfX\bff \in C^{\infty}(\mathcal{M})$, then $\vfX$ is called a smooth vector field on the manifold $\mathcal{M}$, and is denoted by $\vfX \in \mathfrak{X}(\mathcal{M})$.
    \end{definition}
      
      A smooth vector field can be viewed as an operator that maps from $C^{\infty}(\mathcal{M})$ to $C^{\infty}(\mathcal{M})$. Proposition \ref{thm:chap2-vector-field} outlines the operational properties of vector fields.

      \begin{proposition}[\cite{carmo1992riemannian}, Lemma 5.2]\label{thm:chap2-vector-field}
        For any $\bff,\bfg\in C^{\infty}\left(\M\right)$, $\vfX,\vfY\in \frX(\M)$, and $a,b\in\R$, we have
        \begin{itemize}
            \item [(i)] $\vfX\left(a \bff+b \bfg\right) = a \vfX\left(\bff\right) + b \vfX\left(\bfg\right)$;
            \item [(ii)] $\vfX\left(\bff\bfg\right)=\vfX(\bff)\bfg+\vfX(\bfg)\bff$;
            \item [(iii)] $\left(\vfX,\vfY\right):= \vfX\vfY-\vfY\vfX$ is also a smooth vector field.
        \end{itemize}
        \end{proposition}

  \subsection{Riemannian Metric}
  A Riemannian manifold $(\mathcal{M}, g)$ is a differential manifold $\mathcal{M}$ equipped with a Riemannian metric $g$.
  
  \begin{definition}[Riemannian Metric]
      At any point $p \in \mathcal{M}$, the Riemannian metric $g$ defines an inner product on the tangent space $T_p\mathcal{M}$, denoted by $g_p(\cdot, \cdot)$ or $\llangle \cdot, \cdot \rrangle_p$. For simplicity, the subscript $p$ is sometimes omitted, and we write $g(\cdot, \cdot)$ or $\llangle \cdot, \cdot \rrangle$.
  \end{definition}
  
  Let $(\mathcal{U}, \varphi)$ be a coordinate chart around $p \in \mathcal{M}$, and $\left\{ \frac{\partial}{\partial x^i}\big|  \right\}_{i=1}^n$ be the basis for the tangent space $T_p\mathcal{M}$ at $p$. We define the components of the Riemannian metric $g$ as
  \begin{align*}
    G_{ij}(p) = g_p\left(\frac{\partial}{\partial x^i}, \frac{\partial}{\partial x^j}\right). 
  \end{align*}
 Then for any two vectors $\vfX_p = \sum_{i=1}^n X^i(p) \frac{\partial}{\partial x^i}$ and $\vfY_p = \sum_{j=1}^n Y^j(p) \frac{\partial}{\partial x^j}$ in $T_p\mathcal{M}$, their inner product is given by
  \begin{align*}
    g_p(\vfX_p, \vfY_p) = \sum_{i,j=1}^n X^i(p)Y^j(p)G_{ij}(p) = X^TG(p)Y.
  \end{align*}
  Thus, $G(p)$ is called the matrix representation of the Riemannian metric $g$ in the coordinate chart $\left(\mathcal{U}, \varphi\right)$, i.e., $g(p) = G_{ij}(p) dx^i \otimes dx^j$. From the properties of inner products, the matrix $G(p)$ is symmetric and positive definite.

  \begin{example}[Euclidean Space] \label{ex:chap2-euclidean-space}
    The Euclidean space $\R^n$ equipped with the standard inner product 
    \begin{align*}
      g_0(x,y) = x^Ty, \quad \forall x,y \in T_p(\R^n) \cong \R^n    
    \end{align*}
    is a Riemannian manifold. Moreover, The matrix representation of the Riemannian metric $g_0$ is obtained by
    \begin{align*}
      g_0 = \sum_{i=1}^n dx^i \otimes dx^i.
    \end{align*}
    \hfill$\square$
  \end{example}

  \begin{example}[Poincaré Disk]  \label{ex:chap2-poincare-disk}
    Consider the open unit disk in Euclidean space $\mathbb{R}^n$
    \begin{align*}
      \mathbb{D}^n = \{x \in \R^n:\  \|x\| < 1\}.
    \end{align*}
    The Poincaré metric on $\mathbb{D}^n$ is given by:
    \begin{align*}
      g_{-1} = \frac{4}{(1-\|x\|^2)^2} \sum_{i=1}^n dx^i \otimes dx^i,
    \end{align*}
  which is a Riemannian metric. Therefore, $(\mathbb{D}^n, g_{-1})$ is a Riemannian manifold, known as the Poincaré disk. \hfill$\square$
\end{example}

  \begin{example}[Sphere] \label{ex:chap2-sphere-riemannian}
    The $n$-dimensional sphere $\mathbb{S}^n$ is a Riemannian manifold with the Riemannian metric inherited from the Euclidean space $\R^{n+1}$, i.e.,
    \begin{align*}
      g_1(x,y) = \sum_{i=1}^n x^T y, \quad \forall x,y \in T_p(\mathbb{S}^n) \cong \Pi_p(\mathbb{S}^n) \subset \R^{n+1}.
    \end{align*}
    Under the isomorphism $\frac{\partial}{\partial y^i} \leftrightarrow \xi_i$ in \eqref{eq:chap2-sphere-xi}, the matrix representation of the Riemannian metric $g_1$ in the coordinate chart $\left(\mathcal{U}_1, \varphi_1\right)$ is given by
    \begin{align*}
        G_{ij}(p) = \llangle \frac{\partial}{\partial y^i}, \frac{\partial}{\partial y^j} \rrangle = \xi_i^T \xi_j = \frac{4}{(1+\|y\|^2)^2} \delta_{ij}.
    \end{align*}
    The last equality follows from the orthogonality of the vectors $\xi_i$ in~\eqref{eq:chap2-sphere-tangent}. Therefore, the Riemannian metric $g_1$ on $\mathbb{S}^n$ under the coordinate chart $\left(\mathcal{U}_1, \varphi_1\right)$ is represented as
    \begin{align*}
      g_1 = \sum_{i=1}^n \frac{4}{(1+\|y\|^2)^2} dy^i \otimes dy^i.
    \end{align*} 
    \hfill$\square$
  \end{example}

Various geometric quantities arise from the Riemannian metric for a Riemannian manifold.
\begin{itemize}
\item[(i)] (Norm of Tangent Vectors) The norm of a vector $X_p$ in the tangent space at a point $p$   can be defined as  
  \begin{align*}
    \norm{X_p} = \sqrt{g_p(X_p, X_p)}.
  \end{align*}

  \item[(ii)] (Length of Curves) The length of a $C^\infty$ curve $\gamma: [a, b] \rightarrow \mathcal{M}$ can be defined as
  \begin{align*}
    L(\gamma) = \int_a^b \|\dot{\gamma}(t)\| \, dt,
  \end{align*}
  where $\dot{\gamma}(t)$ is the tangent vector of the curve $\gamma$ at time $t$, as shown in Example~\ref{ex:chap2-gamma-dot}. 
  \item[(iii)] (Distance) A distance function on the Riemannian manifold can be defined as 
  \begin{align*}
    d(p, q) := \inf_{\gamma} L(\gamma),
  \end{align*}
  where $\gamma$ ranges over all piecewise $C^\infty$ curves connecting points $p$ and $q$. It is straightforward to verify that this distance function $d$ satisfies the following properties:
  \begin{itemize}
    \item [(i)] $d(p, q) \geq 0$ for all $p, q \in \mathcal{M}$;
    \item [(ii)] $d(p, q) = 0$ if and only if $p = q$;
    \item [(iii)] $d(p, q) = d(q, p)$ for all $p, q \in \mathcal{M}$;
    \item [(iv)] $d(p, q) \leq d(p, r) + d(r, q)$ for all $p, q, r \in \mathcal{M}$.
  \end{itemize}
Thus, the distance function $d$ defines a metric on the manifold $\mathcal{M}$, making $\mathcal{M}$ a metric space. 
\end{itemize}

A Riemannian manifold $(\mathcal{M}, g)$ is called complete if, as a metric space, $(\mathcal{M}, d)$ is complete. 

\subsection{Geodesic and the Exponential Map}
A curve $\gamma: [a, b] \rightarrow \mathcal{M}$ is said to minimize the distance between the points $\gamma(a)$ and $\gamma(b)$ if $L(\gamma) = d(\gamma(a), \gamma(b))$. A geodesic is a curve that locally minimizes the distance.

\begin{definition}[Geodesic]  
A curve $\gamma: [a, b] \rightarrow \mathcal{M}$ is called a geodesic if, for any $t \in [a, b]$, there exists a $\delta > 0$ such that the restriction of $\gamma$ to the interval $[t-\delta, t+\delta]$ minimizes the distance between $\gamma(t-\delta)$ and $\gamma(t+\delta)$.  
\end{definition}

A geodesic is a generalization of a straight line in Euclidean spaces. Like straight lines in Euclidean spaces, a geodesic is uniquely determined by its initial point $p$ and the initial tangent vector $v \in T_p\mathcal{M}$. Therefore, a geodesic is denoted by $\gamma_{p, v}(t)$, where $\gamma_{p, v}(0) = p$ and $\dot{\gamma}_{p, v}(0) = v$. The exponential map is defined as
\begin{align*}
  \exp_p: T_p\mathcal{M} \rightarrow \mathcal{M}
\end{align*}
which maps a tangent vector $v \in T_p\mathcal{M}$ to the point on the geodesic $\gamma_{p, v}(t)$ at time $t = 1$. The completeness of the Riemannian manifold ensures that the exponential map is well-defined for all $v \in T_p\mathcal{M}$ and provides a local diffeomorphism between a neighborhood of the origin in $T_p\mathcal{M}$ and a neighborhood of $p$ in $\mathcal{M}$.

\subsection{Levi-Civita Connection}
The Riemannian metric also allows us to differentiate vector fields, and in this context, we refer to the differential operator as a connection. Similar to the derivative of a vector field in Euclidean space, an affine connection $\mathfrak{D}$ on a Riemannian manifold is a $C^{\infty}(\mathcal{M})$-linear operator that satisfies the Leibniz rule. Specifically, for any smooth functions $\bff, \bfg \in C^{\infty}(\mathcal{M})$ and any vector fields $\vfX, \vfY, \vfZ \in \mathfrak{X}(\mathcal{M})$, the affine connection $\mathfrak{D}$ satisfies
\begin{align}\label{eq:chap2-conn-begin}
  & \mathfrak{D}_{\bff\vfX+\bfg\vfY}(\vfZ) = \bff\mathfrak{D}_{\vfX}\vfZ + \bfg\mathfrak{D}_{\vfY}\vfZ, \\
  & \mathfrak{D}_{\vfX}(\vfY + \vfZ) = \mathfrak{D}_{\vfX}\vfY + \mathfrak{D}_{\vfX}\vfZ, \\
  & \mathfrak{D}_{\vfX}(\bff \vfY) = \vfX(\bff) \vfY + \bff \mathfrak{D}_{\vfX}\vfY.
\end{align}

Additionally, the connection on Riemannian manifolds must be compatible with the Riemannian metric and be torsion-free. In other words, for any vector fields $\vfX, \vfY, \vfZ \in \mathfrak{X}(\mathcal{M})$, the connection $\mathfrak{D}$ must satisfy
\begin{align}
  & \vfX\left(g(\vfY, \vfZ)\right) = g(\mathfrak{D}_{\vfX}\vfY, \vfZ) + g(\vfY, \mathfrak{D}_{\vfX}\vfZ), \\
  \label{eq:chap2-conn-end} & \mathfrak{D}_{\vfX}\vfY - \mathfrak{D}_{\vfY}\vfX = [\vfX, \vfY].
\end{align}

The connection $\mathfrak{D}$ that satisfies \eqref{eq:chap2-conn-begin}–\eqref{eq:chap2-conn-end} is called the Levi-Civita connection, denoted by $\nabla$. The Levi-Civita connection $\nabla$ is unique and is completely determined by the Riemannian metric $g$.

\begin{theorem}[Fundamental Theorem of Riemannian Geometry, \cite{lee2018introduction}, Theorem 5.10]\label{thm:chap2-levi-civita}
  There exists a unique Levi-Civita connection $\nabla$ on a Riemannian manifold $(\mathcal{M}, g)$. In local coordinates $(\mathcal{U}, \varphi)$ with the basis $\left\{ \frac{\partial}{\partial x^i}  \right\}_{i=1}^n$, the Levi-Civita connection $\nabla$ is determined by the Christoffel symbols $\Gamma^k_{ij}$
  \begin{align*}
    \nabla_{\frac{\partial}{\partial x^i}}\frac{\partial}{\partial x^j} = \sum_{k=1}^n \Gamma^k_{ij} \frac{\partial}{\partial x^k},
  \end{align*}
  where
  \begin{align*}
    \Gamma^k_{ij} = \frac{1}{2} \sum_{l=1}^n G^{kl} \left( \frac{\partial G_{lj}}{\partial x^i} + \frac{\partial G_{li}}{\partial x^j} - \frac{\partial G_{ij}}{\partial x^l} \right),
  \end{align*}
  and $G^{kl}$ is the $(k, l)$-th entry of the inverse of the metric matrix $G^{-1}$.
\end{theorem}

\subsection{Variational Formula and Geodesic Equation}

The Levi-Civita connection $\nabla$ allows us to analyze the variation of the length of curves on a manifold. A variation of a curve characterizes small perturbations of the curve. Specifically, a variation of a curve $\gamma: [a, b] \rightarrow \mathcal{M}$ is a smooth map defined as
\[
  \bfH:  [c, d] \times [a, b] \rightarrow \mathcal{M}, \quad (s, t) \mapsto \bfH(s, t),
\]
where $0 \in [c, d]$ and $\bfH(0, t) = \gamma(t)$ for all $t \in [a, b]$. A proper variation is a variation with fixed endpoints, meaning that $\bfH(s, a) = \gamma(a)$ and $\bfH(s, b) = \gamma(b)$ for all $s \in [c, d]$.

We consider two families of curves over the variation $\bfH$: one is the family of main curves (or $t$-curves), denoted as $\bfH_s(t) := \bfH(s, t)$, where $s \in [c, d]$ is fixed; the other is the family of variational curves (or $s$-curves), denoted as $\bfH^t(s) := \bfH(s, t)$, where $t \in [a, b]$ is fixed. The tangent vector fields of the main and variational curves at the point $\bfH(s, t)$ are referred to as the main and variational vector fields, respectively:
\[
  \partial_s{\bfH}(s,t) = \dot \bfH_s(t), \quad \partial_t{\bfH}(s,t) = \dot \bfH^t(s).
\]

The length of the curve $\gamma$ under the variation $\bfH$ is given by the following variational formula.

\begin{theorem}[First Variation Formula, \cite{lee2018introduction}, Theorem 6.3]\label{thm:chap2-variation-first}
    Let $\bfH(s, t): [a, b] \times [c, d] \rightarrow \M$ be a family of variations of curve $\gamma$ with unit tangent vector $\|\dot \gamma\| = 1$. Denote the main vector field by $\vfT := \partial_t \bfH(s, t)$ and the variational vector field by $\vfS := \partial_s \bfH(s, t)$. Define the function $L(s)$ as the length of the main curve $\bfH_s(t)$. Then, we have
    \begin{align*}
            L^\prime(0) &= - \int_{a}^b  \llangle \vfS(0, t), \nabla_\vfT \vfT(0, t) \rrangle \, dt + \llangle \vfS(0, t), \vfT(0, t) \rrangle \big|_a^b.
    \end{align*}
\end{theorem}

The variational formula plays a crucial role in the study of geodesics. Since a geodesic $\gamma: [a, b] \rightarrow \mathcal{M}$ locally minimizes the distance between $\gamma(a)$ and $\gamma(b)$, the length of a geodesic should be critical under proper variations. This means that for any variational vector field $S$ along the geodesic, with $S(a) = S(b) = 0$, the first variation of the length 
\[
  L^\prime(0) = - \int_{a}^b  \llangle \vfS(0, t), \nabla_\vfT \vfT(0, t) \rrangle \, dt
\]
should vanish. Since the variational vector field $S$ is arbitrary, the integrand $\nabla_\vfT \vfT = \nabla_{\dot\gamma} \dot\gamma $ must be zero, leading to the following geodesic equation.

\begin{theorem}[Geodesic Equation, \cite{lee2018introduction}, Equation 4.16]\label{thm:chap2-geodesic}
   Let $\gamma(t):[a,b] \rightarrow \mathcal{M}$ be a geodesic on a Riemannian manifold $(\mathcal{M}, g)$. Then, the curve $\gamma(t)$ satisfies the geodesic equation:
  \begin{align}\label{eq:chap2-geodesic-eq}
    \nabla_{\dot{\gamma}} \dot{\gamma} = 0.
  \end{align}
\end{theorem}

From the geodesic equation \eqref{eq:chap2-geodesic-eq}, we can see that
\begin{align*}
  \dot\gamma \llangle \dot\gamma, \dot\gamma \rrangle =  \llangle \nabla_{\dot\gamma} \dot\gamma, \dot\gamma \rrangle + \llangle  \dot\gamma, \nabla_{\dot\gamma} \dot\gamma \rrangle = 0.
\end{align*} 
Therefore, the norm of the tangent vector $\|\dot{\gamma}\|$ remains constant at $c$ along the geodesic. Additionally, we can reparametrize the geodesic by a real number $k > 0$, i.e., $\tilde{\gamma}(t) = \gamma(kt)$. It can be observed that the reparametrized curve $\tilde{\gamma}(t)$ is also a geodesic, with the norm of its tangent vector $\|\dot{\tilde{\gamma}}\| = kc$. When a geodesic $\gamma$ is parametrized to obtain unit speed, i.e., $\|\dot{\gamma}\| = 1$, it is called an arc-length parametrized geodesic.

\subsection{Parallel Transport}
The geodesic equation \eqref{eq:chap2-geodesic-eq} also indicates that, similar to a straight line in Euclidean spaces, the tangent vectors of a geodesic experience no acceleration along the curve. In other words, the tangent vector remains parallel along the curve. This property intuitively leads to the concept of parallel vector fields on a curve.

\begin{definition}[Parallel Vector Field] 
  Let $\gamma: [a, b] \rightarrow \mathcal{M}$ be a $C^{\infty}$ curve on the Riemannian manifold $\mathcal{M}$. A vector field $\vfX$ along $\gamma$ is called parallel along $\gamma$ if
  \begin{align}\label{eq:chap2-parallel}
    \nabla_{\dot{\gamma}} \vfX = 0.
  \end{align}
\end{definition}

Consider a local coordinate chart $\left(\mathcal{U}, \varphi\right)$ near $\gamma$. In this chart, the curve $\gamma$ is represented as
\begin{align*}
  \gamma(t) = (\gamma^1(t), \ldots, \gamma^n(t)),
\end{align*}
and the vector field $\vfX$ is expressed as
\begin{align*}
  \vfX = \sum_{i=1}^n X^i(\gamma(t)) \frac{\partial}{\partial x^i}.
\end{align*}
In local coordinates, equation \eqref{eq:chap2-parallel} becomes the following system of linear ordinary differential equations:
\begin{align}\label{eq: parallel cor}
  \frac{dX^k}{dt} + \sum_{i,j} X^{i}(t) \dot{\gamma}^j(t) \Gamma_{ij}^k(\gamma(t)) = 0, \quad \forall k.
\end{align}
Given an initial value, the system of equations \eqref{eq: parallel cor} has a unique solution. Therefore, for any initial vector $v \in T_{\gamma(a)}\mathcal{M}$, there exists a unique parallel vector field $\vfX$ along $\gamma$ such that $\vfX(\gamma(a)) = v$. We refer to $w = \vfX(\gamma(b)) \in T_{\gamma(b)}\mathcal{M}$ as the result of the parallel transport of $v$ along $\gamma$, denoted by $w = \Gamma_{\gamma}(v)$. 

In this way, parallel transport on $C^{\infty}$ curves is thus defined. For a piecewise smooth curve $\gamma$, parallel transport is achieved by applying parallel transport sequentially to each $C^{\infty}$ segment of the curve. Here, we provide some properties of parallel transport on Riemannian manifolds.


\begin{proposition}[\cite{lee2018introduction}, Theorem 4.34]\label{thm:chap2-parallel-transport}
  Let $\gamma: [0, b] \rightarrow \M$ be a $C^{\infty}$ curve.
  \begin{itemize}
      \item[(i)] The parallel transport operator $\Gamma_{\gamma}$ preserves the inner product, i.e., for any $v, w \in T_{\gamma(0)}\M$, we have
      \begin{align*}
          \llangle v, w \rrangle= \llangle \Gamma_{\gamma}(v), \Gamma_{\gamma}(w) \rrangle.
      \end{align*}
      \item[(ii)] Let $-\gamma(t) := \gamma(b - t)$ be the reverse curve of $\gamma$, then $\Gamma_{\gamma}^{-1} = \Gamma_{-\gamma}$.
      \item[(iii)] Let $\gamma_t: [0, t] \rightarrow \M$ be the restriction of the curve $\gamma$ to the interval $[0, t]$. Then for any vector field $\vfX \in \X(\M)$, we have
      \begin{align*}
          \nabla_{\dot{\gamma}} \vfX = \lim_{t \to 0} \left(\frac{1}{t} \left( \Gamma_{\gamma_t}^{-1} \vfX(\gamma(t)) - \vfX(\gamma(0)) \right) \right).
      \end{align*}
  \end{itemize}
\end{proposition}
\subsection{Curvature Tensor}
The Levi-Civita connection $\nabla$ also enables us to construct the curvature tensor, which is one of the fundamental geometric features in Riemannian geometry. Understanding and studying curvature is a central topic in the field of Riemannian geometry.
\begin{definition}
  Let $(\mathcal{M}, g)$ be a Riemannian manifold with Levi-Civita connection $\nabla$. The curvature operator $\frR$ is defined by the map
  \begin{align*}
    \frR: \mathfrak{X}(\mathcal{M}) \times \mathfrak{X}(\mathcal{M}) \times \mathfrak{X}(\mathcal{M}) \rightarrow \mathfrak{X}(\mathcal{M})
  \end{align*}
  such that for any smooth vector fields $\vfX, \vfY, \vfZ \in \mathfrak{X}(\mathcal{M})$, the action of $\frR$ is given by
  \begin{align*}
  \frR(\vfX, \vfY)\vfZ = \nabla_{\vfX}\nabla_{\vfY}\vfZ - \nabla_{\vfY}\nabla_{\vfX}\vfZ - \nabla_{[\vfX, \vfY]}\vfZ
  \end{align*}
  where $[\vfX, \vfY]$ is the Lie bracket of the vector fields $\vfX$ and $\vfY$.
\end{definition}

We also denote the inner product $\llangle \frR(\vfX, \vfY)\vfZ, \vfW \rrangle$ as $\frR(\vfX, \vfY, \vfZ, \vfW)$. The curvature tensor $\frR$ measures the deviation of the Levi-Civita connection $\nabla$ apart from being flat. In particular, the curvature tensor $\frR$ vanishes if and only if the manifold is locally isometric to a Euclidean space.

The sectional curvature represents the curvature in a $2$-dimensional submanifold, and is defined as
\begin{align*}
  \frK(\vfX, \vfY) = \frac{\llangle \frR(\vfX, \vfY)\vfY, \vfX \rrangle}{\llangle \vfX, \vfX \rrangle \llangle \vfY, \vfY \rrangle - \llangle \vfX, \vfY \rrangle^2}.
\end{align*}
  
\begin{example}[Sectional Curvatures]\label{example:chap2-space-form} The sectional curvature of the Riemannian manifolds in Examples~\ref{ex:chap2-euclidean-space}-\ref{ex:chap2-sphere-riemannian} is as follows
  \begin{itemize}
      \item[(i)] The Euclidean space $\mathbb{R}^n$ with the standard metric $g_0$ has constant sectional curvature $0$.
      \item[(ii)] The Poincaré disk $\mathbb{D}^n$ with the Riemannian metric $ g_{-1}$ has constant sectional curvature  $-1$. In addition, for any $\kappa > 0$, the Poincaré disk $\mathbb{D}^n$ with the scaled Riemannian metric $\frac{1}{\kappa} g_{-1}$ has constant sectional curvature $-\kappa$.
      \item[(iii)] The  sphere $\mathbb{S}^n$ with the Riemannian metric $ g_1$ has constant sectional curvature $1$. In addition, for any $\kappa > 0$, the sphere $\mathbb{S}^n$ with the with the scaled Riemannian metric $\frac{1}{\kappa}  g_{-1}$  has constant sectional curvature $\kappa$.
  \end{itemize}
\end{example}

\begin{figure}[t]
  \centering 
      \centering
       \begin{tikzpicture}[scale=3] 
        \draw[thick] (0,0) circle [radius=1];
        
        \clip (0,0) circle [radius=1];
        
        \foreach \h in {-1.25,-1,-0.75,-0.5,0,0.5,0.75,1,1.25} {
            \pgfmathsetmacro{\k}{1.25}
            \pgfmathsetmacro{\r}{sqrt(\h*\h + 0.75*0.75)}
            \draw[blue,thick] (\h,\k) circle [radius=\r];
        }
        \draw[blue, thick] (0,-1) -- (0,1);

        \coordinate (P) at ( 0 , 0.5 ) ;
        \draw[fill = lightgray!50] (P) circle (0.5pt);
        \draw (P) node [xshift=0.1cm, yshift=-0.5cm] {$p$};
    \end{tikzpicture}
    \caption{Geodesics on the Poincar\'e disk through point $p$ do not intersect again.}
    \label{fig:chap2-poincare-geo}
\end{figure}
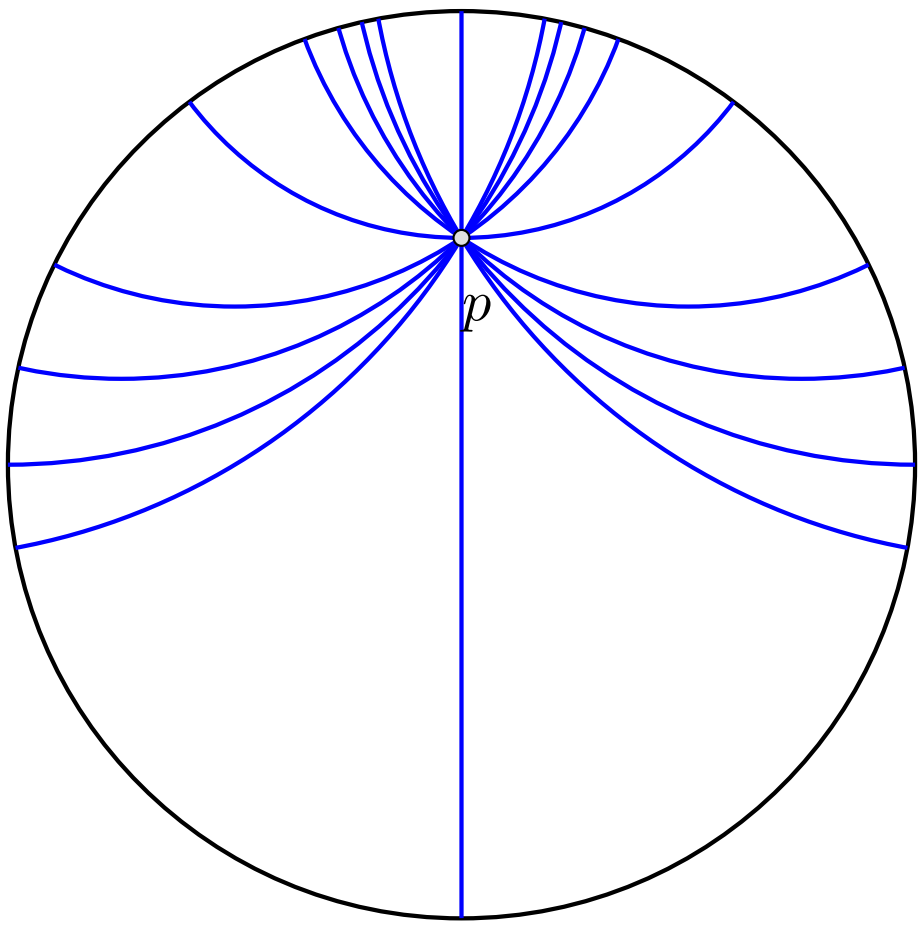

 The study of manifolds with constant sectional curvature has yielded many significant insights. As shown in Figure~\ref{fig:chap2-poincare-geo}, on the Poincaré disk, two geodesics emanating from the same point diverge as they extend, which intuitively demonstrates that geodesics on manifolds with negative sectional curvature will never intersect. This property is formally stated in the Cartan-Hadamard theorem.

\begin{theorem}[Cartan-Hadamard Theorem, \cite{lee2018introduction}, Theorem 12.8]\label{thm:chap2-cartan}
  Let $\mathcal{M}$ be a simply connected, complete Riemannian manifold whose sectional curvature is bounded above by $\ovka \leq 0$. Then, for any $p \in \mathcal{M}$, the exponential map $\exp_p: T_p\mathcal{M} \rightarrow \mathcal{M}$ is a diffeomorphism.
\end{theorem}

A simply connected, complete Riemannian manifold with non-positive sectional curvature is called a (Cartan-)Hadamard manifold, named after \'Elie Cartan and Jacques Hadamard. From Theorem \ref{thm:chap2-cartan}, we can deduce several properties of Hadamard manifolds.

\begin{corollary}
  On a Hadamard manifold, for any two points $p, q \in \mathcal{M}$, there exists a unique shortest geodesic $\gamma$ connecting $p$ and $q$. The inverse of the exponential map, $\exp_p^{-1}(q)$, is given by the initial tangent vector $\dot{\gamma}(p)$. Moreover, the distance between the two points is given by $d(p, q) = \|\exp_p^{-1}(q)\|$.
\end{corollary}

\begin{figure}[t]
  \centering
  \tdplotsetmaincoords{70}{110}
    \begin{tikzpicture}[tdplot_main_coords,scale=3]
    \pgfmathsetmacro{\phiV}{70}
    
    \shade[ball color=gray!50, opacity=0.5] (0,0,0) circle (1cm);
    
    \foreach \h in {-0.66,-0.33,0,0.33,0.66}{
        \draw[thin,dashed,color=gray] (0,0,\h) circle [radius=sqrt(1-\h*\h)];
    }
    \foreach \theta in {0,45,...,315} {
        \pgfmathsetmacro{\tVisibleStart}{0}
        \pgfmathsetmacro{\tVisibleEnd}{90+\phiV*sin(\phiV+\theta)}
        \pgfmathsetmacro{\tHiddenStart}{\tVisibleEnd}
        \pgfmathsetmacro{\tHiddenEnd}{180}
        
        \draw[thick,color=blue,domain=\tVisibleStart:\tVisibleEnd,samples=50,variable=\t]
            plot ({sin(\t)*cos(\theta)},{sin(\t)*sin(\theta)},{cos(\t)});
        
        \draw[thick,color=blue,dashed,domain=\tHiddenStart:\tHiddenEnd,samples=50,variable=\t]
            plot ({sin(\t)*cos(\theta)},{sin(\t)*sin(\theta)},{cos(\t)});

        \coordinate (P) at ( 0 , 0 , 1 ) ;
        \coordinate (Q) at ( 0 , 0 , -1 );
        \draw[fill = lightgray!50] (P) circle (0.5pt);
        \draw (P) node [xshift=0.1cm, yshift=-0.35cm] {$p$};
        \draw[fill = lightgray!50] (Q) circle (0.5pt);
        \draw (Q) node [xshift=0.1cm, yshift=-0.35cm] {$q$};
    }
  \end{tikzpicture}
  \caption{Geodesics on the sphere through points $p$ intersect at the antipodal point $q$.}
  \label{fig:chap2-sphere-geo}
\end{figure}
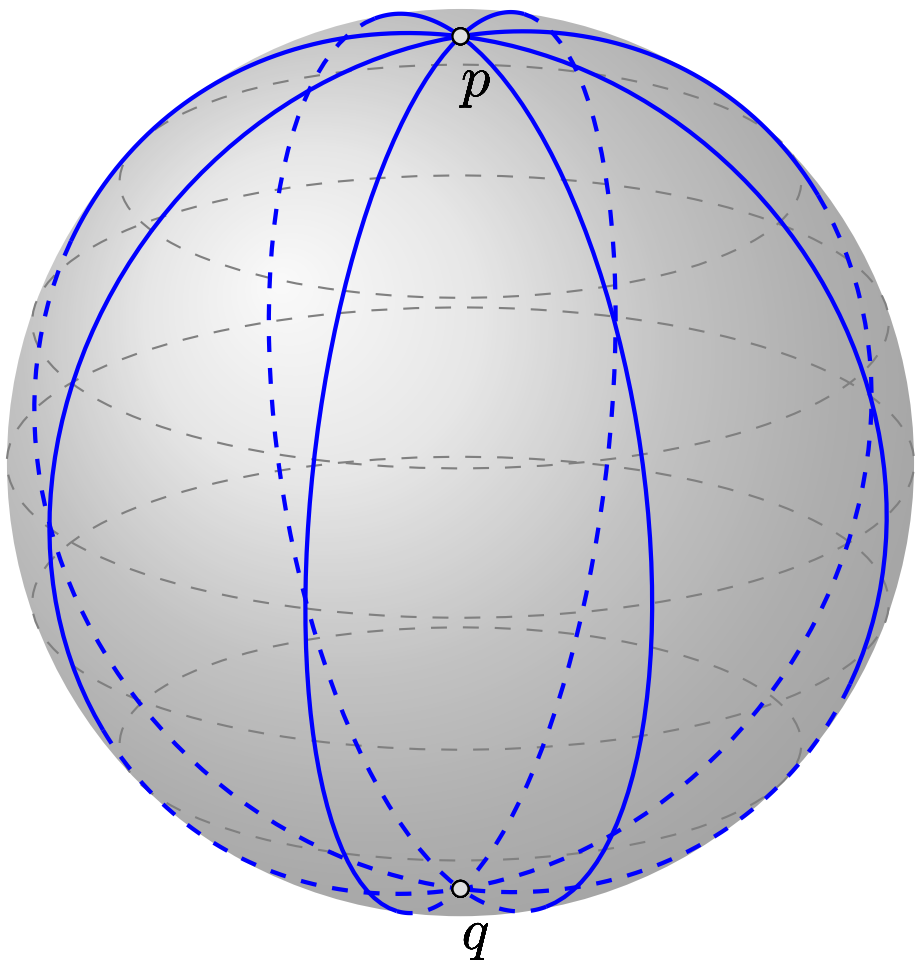

In contrast, as shown in Figure~\ref{fig:chap2-sphere-geo}, geodesics on a sphere tend to converge as they extend. This suggests that Riemannian manifolds with positive sectional curvature may exhibit compactness. This property is formally captured in the following Bonnet-Myers theorem.

\begin{theorem}[Bonnet-Myers Theorem, \cite{lee2018introduction}, Theorem 12.24]\label{thm:chap2-bonnet}
    Let $\mathcal{M}$ be a complete Riemannian manifold with sectional curvature bounded below by $\unka > 0$. Then, the diameter of the manifold is bounded by
    \begin{align*}
    d(\mathcal{M}) := \sup_{p,q \in \mathcal{M}} d(p, q) \leq \frac{\pi}{\sqrt{\unka}}.  
    \end{align*}
\end{theorem}

The compactness implies that geodesics on manifolds with positive sectional curvature may intersect and form closed loops. As a result, the inverse of the exponential map $\exp_p^{-1}(q)$ can only be defined locally.

Sectional curvature also plays a crucial role in the study of the length of varitonal curves. 

\begin{theorem}[Second Variation Formula, \cite{lee2018introduction}, Theorem 6.4]\label{thm:chap2-variation-second}
  Let $\bfH(s, t): [a, b] \times [c, d] \rightarrow \M$ be a family of variations of curve $\gamma$ with unit tangent vector $\|\dot \gamma\| = 1$. Denote the main vector field by $\vfT := \partial_t \bfH(s, t)$ and the variational vector field by $\vfS := \partial_s \bfH(s, t)$. Define the function $L(s)$ as the length of the main curve $\bfH_s(t)$. Then, we have
    \begin{align*}
     L^{\prime\prime}(0) = \int_{c}^d \left( \|\nabla_\vfT \vfS^{\perp}\|^2 - R(\vfS^{\perp},\vfT,\vfT,\vfS^{\perp}) \right) \, dt 
    \end{align*}
    where $ \vfS^\perp := \vfS - \llangle \vfS, \vfT \rrangle \vfT $ is the component of $ \vfS $ orthogonal to $ \vfT $.
\end{theorem}

\section{Geodesically Convex Analysis}

This section briefly introduces concepts related to geodesically convex sets and geodesically convex functions on manifolds. For further details, see \cite{allen2018Operator,lee2018introduction,vishnoi2018geodesic}.

\subsection{Riemannian Gradient}
Let $\bff$ be a $C^\infty$ function on a Riemannian manifold. Then,
\begin{align*}
  \phi_{\bff}: T_p\mathcal{M} &\rightarrow \R, \\ 
  \vfX_p &\mapsto \vfX_p(\bff)
\end{align*}
defines a $\R$-linear map on the tangent space $T_p\mathcal{M}$. From the knowledge in linear algebra, we know that there exists a tangent vector $\grad \bff \in T_p\mathcal{M}$ such that
\begin{align*}
  \llangle \grad \bff, \vfX_p \rrangle = \phi_{\bff}(\vfX_p)=\vfX_p(\bff), \quad \forall \vfX_p \in T_p\mathcal{M}.
\end{align*}
We call $\grad \bff$ the gradient of the function $\bff$. The Hessian $\hess \bff$ is defined as the connection of the gradient vector field $\grad \bff$, i.e.,
\begin{align*}
  \hess \bff[\vfX, \vfY] := \llangle \nabla_{\vfX} (\grad \bff), \vfY \rrangle = \vfY(\vfX(\bff)) - (\nabla_\vfX \vfY)(\bff).
\end{align*}
It is worth noting that the Hessian of a function $\bff$ is a symmetric $C^\infty(M)$-linear operator, which implies that the Hessian can be represented as a symmetric matrix in local charts.
\begin{proposition}[\cite{lee2018introduction}]
  For any $\bff, \bfg, \bfh \in C^\infty(\mathcal{M})$ and $\vfX, \vfY \in \mathfrak{X}(\mathcal{M})$, the following properties hold:
  \begin{itemize}
      \item[(i)] $\hess \bff[\vfX, \vfY] = \hess \bff[\vfY, \vfX]$;
      \item[(ii)] $\hess \bff( \bfg \vfX, \bfh \vfY) = \bfg \bfh \hess \bff[\vfX, \vfY]$.
  \end{itemize}
\end{proposition}

\subsection{Geodesically Convex Sets}

\begin{definition}[Geodesically Convex Set]
    A subset $\K$ of a Riemannian manifold is geodesically convex (gsc-convex) if, for any two points $p, q \in \K$, there exists a shortest geodesic connecting $p$ and $q$ that lies entirely within $\K$.
\end{definition}

\begin{definition}[Uniquely Geodesically Convex Set]
    A subset $\K$ of a Riemannian manifold is uniquely geodesically convex (uni-gsc-convex) if, for any two points $p, q \in \K$, there exists a unique shortest geodesic connecting $p$ and $q$ that lies entirely within $\K$.
\end{definition}

The concept of geodesic convexity extends the idea of convexity from Euclidean space to Riemannian manifolds. In Euclidean geometry, a convex set ensures that a straight line connecting any two points in the set lies entirely within the set. Similarly, in the context of Riemannian manifolds, a gsc-convex set guarantees that a geodesic, the generalization of a straight line, stays within the set.

When a set $\K$ is uni-gsc-convex, the shortest geodesic connecting any two points within the set is unique. Uni-gsc-convexity directly implies the gsc-convexity of the set. The question about when the converse holds true depends on the existence of conjugate points. 

\begin{definition}[\cite{lee2018introduction}]
    A pair of points $p$ and $q$ in a gsc-convex set $\K$ are said to be conjugate if the differential of the exponential map, $d\exp_p$, is not of full rank at $q$.
\end{definition}

 The absence of conjugate points in a gsc-convex set implies that every exponential map is invertible. Consequently, the shortest geodesic connecting any two points is unique, making the set uni-gsc-convex.

We now provide some results regarding conjugate points.

\begin{theorem}[\cite{lee2018introduction}, Theorem 11.12]\label{thm:chap2-conjugate}
  Suppose $\M$ is a Riemannian manifold with sectional curvature bounded above by $\ovka$. If $\ovka \le 0$, there are no conjugate points on $\M$. If $\ovka > 0$, there are no conjugate points at distances less than $\frac{\pi}{\sqrt{\ovka}}$.
\end{theorem}

Theorem~\ref{thm:chap2-conjugate} shows that all gsc-convex sets on Hadamard manifolds are uni-gsc-convex. Additionally, a gsc-convex set with an upper bound $\ovka$ on its sectional curvature is uni-gsc-convex if its diameter is less than $\frac{\pi}{\sqrt{\ovka}}$.

\subsection{Geodesically Convex Functions}

\begin{definition}[Geodesically Convex Function]  
  A $C^\infty$ function $\bff: \K \to \mathbb{R}$, defined on a uni-gsc-convex set $\K$, is termed to be geodesically convex (gsc-convex) if, for any geodesic $\gamma: [0,1] \to \K$
  \begin{align*}
    \bff(\gamma(t)) \leq (1 - t) \bff(\gamma(0)) + t \bff(\gamma(1)).
  \end{align*}
  \end{definition}
  There are several equivalent definitions of geodesic convexity. The first-order equivalent condition of geodesic convexity is
  \begin{align*}
    \bff(y) \geq \bff(x) + \llangle \grad \bff(x), \exp^{-1}_x(y) \rrangle, \quad \forall x, y \in \K,
  \end{align*}
  and the second-order equivalent condition is
  \begin{align*}
    \hess \bff[\vfX, \vfX] = \vfX(\vfX)(\bff) - (\nabla_{\vfX} \vfX)(\bff) \geq 0, \quad \forall \vfX \in \mathfrak{X}(\K).
  \end{align*}

  \begin{definition}[Strongly Geodesically Convex Function]  
    A $C^\infty$ function $\bff: \K \to \mathbb{R}$, defined on a uni-gsc-convex set $\K$, is termed to be $\mu$-strongly geodesically convex(strongly gsc-convex) if, for any $x, y \in \K$ 
    \begin{align}
      \bff\left(y\right) \ge \bff\left(x\right) + \llangle \grad \bff\left(x\right), \exp^{-1}_{x}\left(y\right) \rrangle + \frac{\mu}{2}d^2(x,y), \quad \forall x,y\in \K.
    \end{align}
    \end{definition}
    The strong geodesic convexity is equivalent to the following second-order condition
    \begin{align*}
      \hess \bff[\vfX, \vfX] = \vfX(\vfX)(\bff) - (\nabla_{\vfX} \vfX)(\bff) \geq \mu \|\vfX\|^2, \quad \forall \vfX \in \mathfrak{X}(\K).
    \end{align*}
    Similar to the strong convex functions in Euclidean space, strongly geodesically convex functions on Riemannian manifolds have a unique global minimizer $x^*$. For the minimizer $x^*$, there holds
    \begin{align}
      \llangle -\grad \bff\left(x\right), \expinv{x}{x^*} \rrangle \ge \frac{\mu}{2} d^2\left(x,x^*\right),\quad \forall x\in \K.
  \end{align}

  A function $\bff$ is geodesically concave if $-\bff$ is geodesically convex, and $\bff$ is strongly geodesically concave if $-\bff$ is strongly geodesically convex.

\subsection{Geodesically Lipschitz Functions}

  \begin{definition}[Geodesically Lipschitz Function]
    Let $ \bff: \K \to \mathbb{R} $ be a $C^\infty$  function defined on $\K$. If there exists a constant $ G > 0 $ such that for any $ x, y \in \K $, the following inequality holds
    \begin{align}
      \left| \bff(x) - \bff(y) \right| \leq G \cdot d(x, y),
    \end{align}
    then $ \bff $ is called a $G$-geodesically-Lipschitz ($G$-gsc-Lipschitz) function on $\K$.
  \end{definition}
  The geodesically Lipschitz property is equivalent to the following first-order condition
  \begin{align*}
    \| \grad \bff(x) \| \leq G, \quad \forall x \in \K.
  \end{align*}

  \begin{definition}[Geodesically Smooth Function]
    Let $ \bff: \K \to \mathbb{R} $ be a $C^\infty$ function defined on $\K$. If there exists a constant $ L > 0 $ such that for any $ x, y \in \K $
    \begin{align}
      \bff(y) \leq \bff(x) + \llangle \grad \bff(x), \expinv{x}{y} \rrangle + \frac{L}{2} d^2(x, y),
    \end{align}
    then $ \bff $ is called a  $ L $-geodesically-smooth ($L$-gsc-smooth) function on $\K$.
  \end{definition}
  The geodesic smoothness is equivalent to the following first-order condition
  \begin{align*}
    \| \grad \bff(x) - \Gamma_y^x \grad \bff(y) \| \leq L \cdot d(x, y), \quad \forall x, y \in \K
  \end{align*}
  and the second-order condition
  \begin{align*}
    \hess \bff[\vfX, \vfX]  \leq L  \|\vfX\|^2, \quad \forall \vfX \in \mathfrak{X}(\K).
  \end{align*}
\section{Riemannian Gradient Descent}
One of the fundamental algorithm for the Riemannian optimization problem
\begin{align*}
 \min_{x\in \K}   \bff (x)
\end{align*}
is the Riemannian (projected) gradient descent algorithm. 

\begin{mybox}{Riemannian Gradient Descent}

  {\bf Initialize} Manifolds $\mathcal{M}$, subset $\K$, step size $\eta$, and initial point $x_1 = \bar{x}_1 \in \K$.
  \medskip  

  For $k=1,2,\dots,K$ DO
  \begin{itemize}
  \item Update with the Riemannian gradient descent
        \begin{align*}
          x_{k+1} = \proj_\K \left( \exp_{x_k}\left(-\eta \cdot \grad \bff(x_k)\right) \right);
        \end{align*}
  \item Average the iterates through the geodesic
    \begin{align*}
      \bar{x}_{k+1} = \exp_{\bar{x}_{k}}\left( \frac{1}{k+1} \expinv{\bar{x}_{k}}{x_{k+1}} \right).
    \end{align*}
  \end{itemize}
  \tcblower
\end{mybox}

As a geodesic in Riemannian geometry is analogous to a straight line in Euclidean space, the exponential map $\exp_{x_k}\left(-\eta \grad \bff(x_k)\right)$, which moves $x_k$ along the geodesic in the direction of the tangent vector $-\grad \bff(x_k)$ with step size $\eta_k$, serves as the Riemannian counterpart to the Euclidean update $x_k - \eta_k \grad \bff(x_k)$. In this way, the Riemannian gradient descent algorithm generalizes the standard Euclidean projected gradient descent algorithm stated in the following
\begin{align*}
  \begin{cases}
    x_{k+1} = \proj_\K \left( x_k - \eta \grad \bff(x_k) \right), \\
    \bar{x}_{k+1} = \bar{x}_{k} + \frac{1}{k+1} (x_{k+1} - \bar{x}_{k}) = \frac{1}{k+1} \sum_{i=1}^{k+1} x_i.
  \end{cases}
\end{align*}

Now we turn to the convergence analysis of the Riemannian gradient descent algorithm. The convergence analysis of Euclidean gradient descent can be understood through the lens of Lyapunov analysis. Lyapunov analysis is a method used to study the convergence of dynamical systems by examining the decrease of a Lyapunov function, which serves as a measure of how close the system is to its optimal state. 

In the Euclidean gradient descent algorithm, the Lyapunov function is defined as
\begin{align*}
  \Phi_k = \frac{1}{2} \| x_k - x^* \|^2,
\end{align*}
where $x^*$ is the optimal solution of the problem. By assuming that the function $\bff$ is convex and $G$-Lipschitz, we can show that along the algorithm $\Phi_k$ satisfies
\begin{align}\label{eq:chap2-lya-desc-eu}
  \Phi_{k} - \Phi_{k+1} \geq \bff(x_k) - \bff(x^*) - \frac{\eta  G^2}{2}.
\end{align}
Summing~\eqref{eq:chap2-lya-desc-eu} over $k=1,2,\dots,K$ and dividing by $K$, we obtain
\[
  \bff(\bar x_K) - \bff(x^*) \le \frac{1}{K} \sum_{k=1}^{K} \left( \bff(x_k) - \bff(x^*) \right) \le \frac{1}{K} \Phi_1 + \frac{\eta G^2}{2}.
\]
This leads to
\[
  \bff(\bar x_K) - \bff(x^*) \le \frac{1}{2 \eta K} \| x_1 - x^* \|^2 + \frac{\eta G^2}{2}.
\]
Choosing the step size $\eta = \frac{D}{G\sqrt{K}}$, where $ \|x_1 - x^*\| \le D$, we obtain the convergence rate of the Euclidean gradient descent algorithm:
\[
  \bff(\bar x_K) - \bff(x^*) \le \frac{DG}{\sqrt{K}}.
\]

This Euclidean Lyapunov analysis suggests that a similar approach can be used for the Riemannian gradient descent algorithm, by defining Lyapunov functions on Riemannian manifolds as
\begin{align*}
  \Phi_k = \frac{1}{2\eta} d^2(x_k,x^*).
\end{align*}
However, the squared distance function $d^2(x,y)$ on Riemannian manifolds is more complex than its Euclidean origin, as it cannot be expressed as a simple vector norm. This requires a deeper understanding of distance functions on Riemannian manifolds for a proper convergence analysis.

\subsection{Squared Distance Functions}
  In this subsection, we present the first and second-order analysis for the square distance function $$
  \bfrho_y(x) = \frac{1}{2}d^2(x, y)
  $$ on a Riemannian manifold $\mathcal{M}$, where $y \in \mathcal{M}$ is a fixed point. By studying this simple yet important function, we can gain insights into how curvature affects the convergence of the Riemannian gradient descent algorithm.

  To begin with, we first present the gradient and Hessian estimate for the distance function 
  \begin{align*}
    \bfr(x) = d(x, y)
  \end{align*}
  in Lemma~\ref{lemma:chap2-grad-d} and Lemma~\ref {lemma:chap2-hessian-d}, respectively. 
  \begin{lemma}[Gradient of Distance Function, \cite{lee2018introduction}, Theorem 6.9]\label{lemma:chap2-grad-d}
    Let $\K$ be a uni-gsc-convex set of a Riemannian manifold $\M$, and let $y \in \K$. Then, the distance function $\bfr$ is differentiable on $\K \setminus \{y\}$ with the gradient given by
    \begin{align*}
      \grad \bfr(x) = -\frac{\expinv{x}{y}}{d(x, y)}.
    \end{align*}
  \end{lemma}
  
  \begin{proof}
    For any $x \in \K \setminus \{y\}$ and $\mathsf{V}_x \in T_x\M$, we define
    \begin{align*}
      \mathsf{R}_y = \frac{\expinv{y}{x}}{d(x, y)}.
    \end{align*}
    Let $\gamma$ be the arc-length parametrized geodesic connecting $y$ and $x$, i.e.,
    \begin{align*}
      \gamma: [0, \bfr(x)] \rightarrow \K, \quad t \mapsto \exp_y( t \mathsf{R}_y),
    \end{align*}
    and let $\xi(s) = \exp_x(s \mathsf{V}_x)$ for $s \in [0,1]$ be the geodesic starting from $x$ with the tangent vector $\mathsf{V}_x$. We define a variation $\bfH$ of the geodesic $\gamma$ as
    \[
      \bfH(s,t): [0,1] \times [0, \bfr(x)] \rightarrow \K, \quad (s,t) \mapsto \exp_{y}\left( t \expinv{y}{\xi(s)} \right).
    \]
    From the construction of the variation $\bfH$, we know that the variational vector field $\vfS = \partial_s \bfH(s, t)$ satisfies
    \begin{align}\label{eq:chap2-grad-distance-1}
        \vfS(s, 0) = 0, \quad
        \vfS(0, 1) = \mathsf{V}_x.
    \end{align}
    Additionally, since all main curves $\bfH_s(t)$ are geodesics connecting $y$ and $\xi(s)$, the main vector field $\vfT = \partial_t \bfH(s,t)$ satisfies
    \begin{align}\label{eq:chap2-grad-distance-2}
        \nabla_{\vfT} \vfT = 0, \quad \vfT(0, 1) = \Gamma_y^x \mathsf{R}_y = -\frac{\expinv{x}{y}}{d(x, y)}.
    \end{align}
    Due to the uni-gsc-convexity of $\K$, the length of the geodesic $\bfH_s(t)$ is given by $L(s) = d(y, \xi(s)) = \bfr(\xi(s))$, leading to
    \[
      \mathsf{V}_x(\bfr) = \frac{d}{ds} \bfr(\xi(s))\Big|_{s=0} = L^\prime(0).
    \]
    By applying Theorem~\ref{thm:chap2-variation-first}, we have
    \begin{align}\label{eq:chap2-grad-distance-3}
      L^\prime(0) = -\int_{0}^1 \llangle \vfS, \nabla_\vfT \vfT \rrangle dt - \llangle \vfS(0, 0), \vfT(0, 0) \rrangle + \llangle \vfS(0, 1), \vfT(0, 1) \rrangle.
    \end{align}
    Substituting \eqref{eq:chap2-grad-distance-1} and \eqref{eq:chap2-grad-distance-2} into \eqref{eq:chap2-grad-distance-3}, we obtain
    \[
      \mathsf{V}_x(\bfr) = L^\prime(0) = \llangle \mathsf{V}_x, -\frac{\expinv{x}{y}}{d(x, y)} \rrangle.
    \]
    Since $\mathsf{V}_x$ is arbitrary, we conclude that $\grad \bfr(x) = -\frac{\expinv{x}{y}}{d(x, y)}$.
  \end{proof}

  \begin{lemma}[Hessian Comparison Theorem, \cite{lee2018introduction}, Theorem 11.7]\label{lemma:chap2-hessian-d}
    Let $\K$ be a uni-gsc-convex set of a Riemannian manifold $\M$, and let $y \in \K$.  Denote $\mathbf{\bfr}(x) = d(x, y)$ as the distance function. Let
      \[
      \mathbf{c}(\kappa, t) =
      \begin{cases}
          \frac{1}{t}, & \quad \kappa = 0; \\
          \sqrt{\kappa} \cot \left(\sqrt{\kappa} t\right), & \quad \kappa > 0; \\
          \sqrt{-\kappa} \coth \left(\sqrt{-\kappa} t\right), & \quad \kappa < 0,
      \end{cases}
      \]
      and
      \begin{align}\label{eq:chap2-dk}
      \bfD(\kappa) =
      \begin{cases}
          \frac{\pi}{\sqrt{\kappa}}, & \quad \kappa > 0; \\
          \infty, & \quad \kappa \leq 0.
      \end{cases}
      \end{align}
      Then, the following statements hold.
      \begin{itemize}
          \item [(i)] $\hess\bfr(x)[\grad \bfr(x), \grad \bfr(x)] = 0$ for any $x \in \K$.
          \item [(ii)] If the sectional curvature of the manifold $\M$ has an upper bound $\ovka$, then for any $x \in \M$ and any $\vfX \in T_x\M$ such that $\vfX \perp \grad \bfr(x)$, we have
          \[
          \hess \bfr(x)[\vfX, \vfX] \ge \mathbf{c}(\ovka, \bfr(x))\|\vfX\|^2, \quad \forall \bfr(x) \leq \bfD(\ovka).
          \]
          \item [(iii)] If the sectional curvature of the manifold $\M$ has a lower bound $\unka$, then for any $x \in \M$ and any $\vfX \in T_x\M$ such that $\vfX \perp \grad \bfr(x)$, we have
          \[
          \hess \bfr(x)[\vfX, \vfX] \le \mathbf{c}(\unka, \bfr(x))\|\vfX\|^2.
          \]
  \end{itemize}

\end{lemma}

Next, we shift our focus to the function $\bfrho_y(x) = \frac{1}{2}d^2(x, y)$ on a manifold $\M$ with sectional curvature bounded by $\unka \leq \kappa \leq \ovka$. For any $x \in \M$ and any $\vfX \in T_x\M$, we have
\[
 \grad \bfrho_y(x) = \bfr(x) \grad \bfr(x) = - \expinv{x}{y},
\]
and
\[
\hess \bfrho_y(x)[\vfX, \vfX] = \bfr(x) \hess \bfr[\vfX, \vfX] + \llangle \grad \bfr, \vfX \rrangle^2.
\]
Applying Lemma~\ref{lemma:chap2-hessian-d}, we obtain 
\begin{align*}
  \begin{cases}
    \hess \bfrho_y(x)[\vfX, \vfX] = \|\vfX\|^2 \| \grad \bfr(x) \|^2 = \|\vfX\|^2, &  \vfX = \alpha \grad \bfr(x), \, \alpha \in \R; \\
    \hess \bfrho_y(x)[\vfX, \vfX] \leq \bfr(x) \mathbf{c}(\unka, \bfr(x)) \|\vfX\|^2, &  \vfX \perp \grad \bfr(x); \\
    \hess \bfrho_y(x)[\vfX, \vfX] \geq \bfr(x) \mathbf{c}(\ovka, \bfr(x)) \|\vfX\|^2, &\vfX \perp \grad \bfr(x), \bfr(x) \leq \bfD(\ovka).
  \end{cases}
\end{align*}

This implies that for a uni-gsc-convex set $\K$ with diameter $D < \bfD(\ovka)$, the squared distance function $\bfrho_y(x) = \frac{1}{2}d^2(x, y)$ is $\sigma(\ovka, D)$-strongly geodesically convex and $\zeta(\unka, D)$-gsc-smooth on $\K$ with

\begin{align}\label{eq:chap2-zeta}
  &\sigma(\kappa, D) = \min\left\{ 1, D \mathbf{c}(\kappa, D) \right\} =
  \begin{cases}
    1, & \ovka \leq 0, \\
    \sqrt{\kappa} D \cot\left(\sqrt{\kappa} D\right), & \ovka > 0,
  \end{cases} 
\end{align}
\begin{align}\label{eq:chap2-sigma}
  &\zeta(\kappa, D) = \max\left\{ 1, D \mathbf{c}(\kappa, D) \right\} =
  \begin{cases}
    1, & \unka \geq 0, \\
    \sqrt{-\kappa} D \coth\left(\sqrt{-\kappa} D\right), & \unka < 0.
  \end{cases}
\end{align}
The geodesic convexity and smoothness coefficients imply the following comparison inequalities.
\begin{theorem}[Comparison Inequality]\label{thm:chap2-comparison} Suppose that $\M$ is a Riemannian manifold with its sectional curvature bounded by $\unka \leq \kappa \leq \ovka$. Then, for any geodesic triangle $\Delta xyz$ with $x, y, z$ lying on a uni-gsc-convex set $\K$ with diameter $D < \bfD(\ovka)$, the following comparison inequalities hold
  \begin{align}
    &d^2(x,y) \le d^2(x,z) - 2 \llangle \expinv{z}{y}, \expinv{z}{x} \rrangle + \zeta(\unka, D) d^2(y,z), \\ 
    &d^2(x,y) \ge d^2(x,z) - 2 \llangle \expinv{z}{y}, \expinv{z}{x} \rrangle + \sigma(\ovka, D) d^2(y,z).
  \end{align}
\end{theorem}
\begin{proof}
  The proof follows from the strong geodesic convexity and smoothness of the squared distance function.
\end{proof}

\begin{remark}
These comparison inequalities reveal the following insights:
\begin{itemize}
 \item When $\M$ is flat (i.e., $\ovka = \unka = 0$), we have $\zeta(0, D) = \sigma(0, D) = 1$. In this case, the two comparison inequalities are merged into a single equality by
 \begin{align*}
   d^2(x,y) = d^2(x,z) - 2 \llangle z-y,z-x \rrangle + d^2(y,z),
  \end{align*}
  which is the well-known Euclidean law of cosines. In this way, we can see that the comparison inequalities generalize the law of cosines in Euclidean spaces to Riemannian manifolds.
 \item When the sectional curvature is non-zero,  the upper bound of the sectional curvature $\ovka$ controls the lower bound of the Hessian of the squared distance function, while the lower bound of the sectional curvature $\unka$ controls its upper bound. This inverse relationship between curvature bounds and function behavior will frequently appear in Riemannian optimization analysis. 
  \item The geodesic convexity and the smoothness coefficient of the squared distance function also depend on the diameter of the decision set, and they approach infinity as the diameter approaches the critical value $\bfD(\ovka)$ or $\bfD(\unka)$. This suggests that the diameter of the set should be carefully selected to avoid unbounded growth in  Riemannian optimization.
\end{itemize}
\end{remark}

There are also some variants of the comparison inequalities, we present a few of them will be used in this monograph.

\begin{theorem}[{\citealp[Lemma 5]{zhang2016first}}]\label{thm:chap2-zhang}
    Let $a,b,c$ be the side lengths of a geodesic triangle on a Riemannian manifold with sectional curvature lower bounded by $\kappa$. Let $A$ be the angle between sides $b$ and $c$. Then
	    \begin{align*}
	        a^2 \le \zeta(\kappa,c) b^2 + c^2 - 2bc\cos A.
	    \end{align*}
\end{theorem}
\begin{theorem}\label{thm:chap2-sigma-line}
    Suppose $\M$ is a Riemannian manifold with sectional curvature bounded above by $\ovka$. Let $x, y,$ and $z$ be three points on $\M$. If there exists a geodesic $\gamma: [0, 1] \rightarrow \M$ connecting $x$ and $y$ such that for every $t \in [0, 1]$ it holds $d(x, \gamma(t)) \le r < \bfD(\ovka)$, then the following inequality holds:
    \[
        d^2(x, y) \ge d^2(x, z) - 2\llangle \expinv{x}{y}, \expinv{x}{z} \rrangle + \sigma(\ovka, r) d^2(y, z).
    \]
\end{theorem}
\noindent\textit{Proof Sketch.}
Define $\bff(t) = d^2(x, \gamma(t))$. By the mean value theorem, there exists a point $\xi \in [0, 1]$ such that:
\[
  d^2(x, y) = d^2(x, z) - 2\llangle \expinv{x}{y}, \expinv{x}{z} \rrangle + \bff^{\prime\prime}(\xi) d^2(y, z).
\]
Applying the Hessian comparison theorem, we obtain $\bff^{\prime\prime}(\xi) \ge \sigma(\ovka, r)$. This completes the proof. \hfill $\square$
\begin{theorem}[\cite{alimisis2021momentum}]\label{thm:chap2-tau}
        Let $\M$ be a Riemannian manifold with sectional curvature in the range of $[\unka,\ovka]$. If a geodesic triangle $\triangle ABC$ has diameter $D\le \bfD(\ovka)$, then the following statement hold
        \begin{itemize}
            \item [(i)]  $ \| \expinv{A}{B} - \Gamma_C^A \expinv{C}{B} \| \le \zeta(\unka,D) \|\expinv{A}{C}\|$;
            \item [(ii)] there exists a point $p$ lying in the edge $AC$ such that
            \begin{align*}
                &\|  \expinv{A}{B} - \Gamma_C^A   \expinv{C}{B}- \expinv{A}{C}  \|  \\ 
                \le& \max\left\{ \zeta\big(\unka,d(C,p)\big)-1 , 1-\sigma\left(\ovka,d^2(C,p)\right)\right\}  \|\expinv{A}{C}\| \\ 
                \le &  d^2(C,p) \max\{|\unka|,|\ovka|\}  \|\expinv{A}{C}\|.
            \end{align*}
        \end{itemize}
\end{theorem}

\subsection{Convergence Analysis of Riemannian Gradient Descent}

With the first and second-order analysis of the squared distance function, we are now ready to analyze the convergence of the Riemannian gradient descent algorithm for gsc-convex functions on Hadamard manifolds.

\begin{lemma}[\cite{bacak2014convex}]\label{lemma:chap2-hada-proj}
   Let $\M$ be a Hadamard manifold. Let $\K$ be a closed convex set. Then the projection operator $\proj_\K$ is single-values and non-expansive, i.e., for any $x, y \in \M$,
  \begin{align*}
    d(\proj_\K(x), \proj_\K(y)) \leq d(x, y).
  \end{align*}
\end{lemma}

\begin{lemma}
  Let $\K$ be a uni-gsc-convex set of a Hadamard manifold $\M$ and let $\bff: \K \to \R$ be a gsc-convex function. Then, for the sequence $\{x_k\}$ and $\{\bar{x}_k\}$ generated by the Riemannian gradient descent algorithm. There holds
  \begin{align}\label{eq:chap2-geo-average}
    \bff(\bar{x}_k) \le \frac{1}{k} \sum_{i=1}^k \bff(x_i) , \quad \forall k \in [K].
  \end{align}
\end{lemma}
\begin{proof}
  We prove this lemma by induction.
  In the base case $k=1$, we have $\bff(\bar{x}_1) = \bff(x_1)$, thus~\eqref{eq:chap2-geo-average} holds trivially.
  Suppose~\eqref{eq:chap2-geo-average} holds for $k = k_0$, i.e.,
  \begin{align*}
    \bff(\bar{x}_{k_0}) \le \frac{1}{k_0} \sum_{i=1}^{k_0} \bff(x_i).
  \end{align*}
  For $k = k_0 + 1$, let $\gamma: [0,1] \to \K$ be a geodesic such that $\gamma(t) = \exp_{\bar{x}_{k_0}}(t \expinv{\bar{x}_{k_0}}{x_{k_0+1}})$, we have
  \begin{align*}
    \bff(\bar{x}_{k_0+1}) &= \bff(\gamma(\frac{1}{k_0+1})).
  \end{align*}
By gsc-convexity of $\bff$, we have
  \begin{align*}  
    \bff(\gamma(\frac{1}{k_0+1}))  \le \frac{k_0}{k_0+1} \bff(\gamma(0)) + \frac{1}{k_0+1} \bff(\gamma(1)).
  \end{align*}
  Substituting $\gamma(0) = \bar{x}_{k_0}$ and $\gamma(1) = x_{k_0+1}$, we have
  \begin{align*}
    \bff(\bar{x}_{k_0+1}) = \frac{k_0}{k_0+1} \bff(\bar{x}_{k_0}) + \frac{1}{k_0+1} \bff(x_{k_0+1}).
  \end{align*}
  Using the induction hypothesis for $\bff(\bar{x}_{k_0})$, we have
  \begin{align*}
    \bff(\bar{x}_{k_0+1}) &\le \frac{k_0}{k_0+1} \cdot \frac{1}{k_0} \sum_{i=1}^{k_0} \bff(x_i) + \frac{1}{k_0+1} \bff(x_{k_0+1}) \\
    & = \frac{1}{k_0+1} \sum_{i=1}^{k_0+1} \bff(x_i).
  \end{align*}
  Thus, the inequality~\eqref{eq:chap2-geo-average} holds for $k = k_0 + 1$. By induction, the inequality~\eqref{eq:chap2-geo-average} holds for all $k \in [K]$, which completes the proof.
\end{proof}

\begin{theorem} 
  Let $\K$ be a uni-gsc-convex set of a Hadamard manifold $\M$ with diameter $D \le \infty$, i.e., $d(x, y) \le D$ for any $x, y \in \K$. The sectional curvature of $\M$ is bounded by $\unka \leq \kappa \leq 0$. Let $\bff: \K \to \R$ be a gsc-convex and $G$-gsc-Lipschitz function on $\K$. Then, the Riemannian gradient descent algorithm with step size $\eta = \frac{D}{G\sqrt{\zeta(\unka, D) K}}$ satisfies
  \begin{align*}
    f(\bar{x}_K) - \min_{x \in \K} f(x) \leq DG \sqrt{\frac{\zeta(\unka, D)}{K}}.
  \end{align*}
\end{theorem}
\begin{proof}
  We consider the Lyapunov function as
  \begin{align*}
    \Phi_k = \frac{1}{2\eta} d^2(x_k, x^*),
  \end{align*}
  where $x^*$ is the optimal solution of the problem. Then, we can write
  \begin{align} \label{eq:chap2-lya-desc-1}
    \Phi_{k} - \Phi_{k+1} &= \frac{1}{2\eta} \left( d^2(x_k, x^*) - d^2(x_{k+1}, x^*) \right).
  \end{align}
  Denote $\tilde{x}_{k+1} = \exp_{x_k}\left(-\eta_k \grad \bff(x_k)\right)$. Substituting $x_{k+1} = \proj_\K(\tilde{x}_{k+1})$ into~\eqref{eq:chap2-lya-desc-1}, we have
  \begin{align}\label{eq:chap2-lya-desc-2}
    \nonumber \Phi_{k} - \Phi_{k+1} &= \frac{1}{2\eta} \left( d^2(x_k, x^*) - d^2(\proj_\K(\tilde{x}_{k+1}), x^*) \right) \\
    &\ge \frac{1}{2\eta} \left( d^2(x_k, x^*) - d^2(\tilde{x}_{k+1}, x^*) \right),
  \end{align}
  where the inequality follows from the non-expansiveness of the projection operator $\proj_\K$ on Hadamard manifolds (see Lemma~\ref{lemma:chap2-hada-proj}). 

  Next, applying the comparison inequality in Theorem~\ref{thm:chap2-zhang} to the geodesic triangle $\Delta x_k x^* \tilde{x}_{k+1}$, we obtain
  \begin{align}\label{eq:chap2-lya-desc-3}
    \nonumber & d^2(\tilde{x}_{k+1}, x^*) - d^2(x_k, x^*) \\
    \nonumber & \le - 2 \llangle \expinv{x_k}{\tilde{x}_{k+1}}, \expinv{x_k}{x^*} \rrangle + \zeta(\unka, d(x_k,x^*)) d^2(x_k, \tilde{x}_{k+1}) \\
    \nonumber & \le - 2 \llangle \expinv{x_k}{\tilde{x}_{k+1}}, \expinv{x_k}{x^*} \rrangle + \zeta(\unka, D) d^2(x_k, \tilde{x}_{k+1}) \\
    & = - 2 \llangle -\eta \grad \bff(x_k), \expinv{x_k}{x^*} \rrangle + \zeta(\unka, D) \eta^2 \|\grad \bff(x_k)\|^2.
  \end{align} 
  Plugging~\eqref{eq:chap2-lya-desc-3} into~\eqref{eq:chap2-lya-desc-2}, we obtain
  \begin{align*}
    & \Phi_{k} - \Phi_{k+1} \\ 
    \ge & \frac{1}{2\eta} \left( - 2 \eta \llangle \grad \bff(x_k), \expinv{x_k}{\tilde{x}_{k+1}} \rrangle - \zeta(\unka, D) \eta^2 \|\grad \bff(x_k)\|^2 \right) \\
    = & \llangle -\grad \bff(x_k), \expinv{x_k}{x^*} \rrangle - \frac{\zeta(\unka, D)}{2} \eta \|\grad \bff(x_k)\|^2.
  \end{align*}
  Using the gsc-convexity of of $\bff$, we have
  \begin{align*}
    \llangle -\grad \bff(x_k), \expinv{x_k}{x^*} \rrangle \ge \bff(x_k) - \bff(x^*).
  \end{align*}
  Also, the $G$-gsc-Lipschitz property of $\bff$ implies
  \begin{align*}
    \|\grad \bff(x_k)\|^2 \le G^2.
  \end{align*}
  Therefore, we have
  \begin{align}\label{eq:chap2-lya-desc-4}
    \Phi_{k} - \Phi_{k+1} \ge \bff(x_k) - \bff(x^*) - \frac{\zeta(\unka, D)}{2} \eta G^2.
  \end{align}
  Summing~\eqref{eq:chap2-lya-desc-4} over $k=1,2,\dots,K$ and dividing by $K$, we obtain
  \begin{align*}
    \bff(\bar{x}_K) - \bff(x^*) & \le \frac{1}{K} \sum_{k=1}^{K} \left( \bff(x_k) - \bff(x^*) \right) \\
    & \le \frac{1}{K} \sum_{k=1}^{K} \left( \Phi_k - \Phi_{k+1} + \frac{\zeta(\unka, D)}{2} \eta G^2\right)  \\
    & \le \frac{1}{K} \Phi_1 + \frac{\zeta(\unka, D)}{2} \eta G^2.
  \end{align*}
  By choosing the step size $\eta = \frac{D}{G\sqrt{\zeta(\unka, D) K}}$, we obtain
  \begin{align*}
    \bff(\bar{x}_K) - \bff(x^*) \le \frac{1}{2\eta K} d^2(x_1, x^*) + \frac{\zeta(\unka, D)}{2} \eta G^2
    \le DG \sqrt{\frac{\zeta(\unka, D)}{K}}, 
  \end{align*}
  which completes the proof.
\end{proof}

\begin{remark}
The convergence analysis of Riemannian Gradient Descent demonstrates that it achieves a convergence rate of $\calO\left(\sqrt{\frac{\zeta(\unka, D)}{K}}\right)$ for gsc-convex functions. This rate aligns with that of the Euclidean Gradient Descent method, with the addition of a geometric factor $\zeta(\unka, D)$. This indicates that Riemannian Gradient Descent achieves a comparable convergence rate to its Euclidean counterpart, while incorporating the influence of sectional curvature.

Numerous extensions of classical Euclidean algorithms have been developed over Riemannian manifolds, many of which exhibit comparable convergence properties to their Euclidean counterparts. The algorithms include Riemannian conjugate gradient descent algorithms~\citep{sato2015new,sato2022riemannian}, Riemannian proximal gradient algorithms~\citep{bento2017iteration,huang2022riemannian}, Riemannian accelerated algorithms~\citep{ahn2020nesterov,alimisis2021momentum,martinez2023accelerated}, Riemannian trust-region algorithms~\citep{huang2015riemannian,kasai2018inexact}and Riemannian Newton algorithms~\citep{absil2008optimization}. Additionally, stochastic variants of these algorithms have also been studied in~\cite{bonnabel2013stochastic,zhang2016fast,zhou2021faster}.

\end{remark}

\section{Euclidean Online Learning}
 Online learning in Euclidean spaces is described as a sequential game between a learner and an adversary over a time horizon $t\in[T]$. At each time $t$, the learner selects $x_t$ from a strategy set $\K \subset \R^n$, and concurrently an adversary (or the environment) generates a loss function $\bff_t: \K \to \R$. Then the learner experiences a loss of $\bff_t(x_t)$ and receives information about $\bff_t$, which is utilized to adjust the strategy for subsequent rounds.  The  regret of an online learning algorithm after $T$ iterations is defined  as:
\begin{equation}
\begin{aligned}
\Reg(T)
&:= \sum_{t=1}^{T} \bff_{t}({x}_t) - \min_{{x}\in\K}\sum_{t=1}^{T}  \bff_{t}(\mathbf{x}).
\label{c-regret}
\end{aligned}
\end{equation}
\subsection{Online gradient descent}
When the entire loss function is revealed to the learner at every iteration, the standard online gradient descent algorithm with suitable stepsizes provides an efficient online learning framework.

\begin{mybox}{Online Gradient Descent}

{\bf Initialize} convex set $\K\subseteq\reals^n$, $x_1 \in \K$, $\eta_1,\ldots,\eta_T > 0$.

\medskip

For $t=1,2,\dots,T$, the learner   DO
\begin{itemize}
\item Select $x_t$;
\item Receive  $\nabla \bff_t(x_t)$ and suffer loss $\bff_t (x_t)$;
\item Update $x_{t+1} = \proj_{\K} \left( x_{t} - \eta_t \nabla \bff_t(x_t) \right).$
\end{itemize}
\tcblower
\end{mybox}
\medskip

The Online Gradient Descent algorithm guarantees $\calO (\sqrt{T})$ regret bound for convex loss functions. 
\begin{theorem}(\cite{zinkevich2003online})\label{chap2-thm-ogd-cvx}
Let $\K$ be a non-empty closed convex set with diameter $D$, i.e., $\max_{x,y\in\K} \|x - y \| \leq D$. Let $\bff_1,\ldots,\bff_T$ be an arbitrary sequence of convex functions with bounded gradients, i.e., $\| \nabla \bff_t(x) \|_2 \leq G, \forall x\in\K$. Then, online gradient descent with step size $\eta_t = \frac{D}{G\sqrt{t}}$ guarantees 
$
\Reg(T) \leq \calO ( D G \sqrt{T} )
$  for all $T\geq 1$. 
\end{theorem}
\begin{proof}
Let $x^* = \argmin_{x\in\K} \sum_{t=1}^{T} \bff_t(x)$. By the convexity of $\bff_t$, we have
\begin{align*}
\bff_t(x_t) - \bff_t(x^*) \leq \llangle \nabla \bff_t(x_t), x_t - x^* \rrangle.
\end{align*}
Let $\tilde{x}_{t+1} = x_t - \eta_t \nabla \bff_t(x_t)$. Then
\begin{align*}
\bff_t(x_t) - \bff_t(x^*) & \leq \frac{1}{\eta_t}  \llangle x_t - \tilde{x}_{t+1}, x_t - x^* \rrangle \\
& = \frac{1}{2\eta_t} \left( \|x_t - x^*\|^2 - \| \tilde{x}_{t+1} - x^*\|^2 + \|x_t - \tilde{x}_{t+1}\|^2 \right) \\
& = \frac{1}{2\eta_t} \left( \|x_t - x^*\|^2 - \| \tilde{x}_{t+1} - x^*\|^2 +  \| \eta_t \nabla \bff_t(x_t) \|^2\right). 
\end{align*}
Given that $\| \nabla \bff_t(x_t) \| \leq G$, we have
\begin{align*}
\bff_t(x_t) - \bff_t(x^*) & \leq \frac{1}{2\eta_t} \left( \|x_t - x^*\|^2 - \| \tilde{x}_{t+1} - x^*\|^2 \right) + \frac{\eta_t G^2}{2}.
\end{align*}
By the non-expansiveness of $\proj_{\K}$, we have
\begin{align*}
  \| x_{t+1} - x^*\| = \| \proj_{\K}(\tilde{x}_{t+1}) - x^*\| \leq \| \tilde{x}_{t+1} - x^*\|.
\end{align*}
Therefore, we have
\begin{align}\label{eq:chap2-ogd-cvx-1}
\bff_t(x_t) - \bff_t(x^*) \leq \frac{1}{2\eta_t} \left( \|x_t - x^*\|^2 - \| x_{t+1} - x^*\|^2 \right) + \frac{\eta_t G^2}{2}.
\end{align}
Summing~\eqref{eq:chap2-ogd-cvx-1} over $t=1,2,\dots,T$, we obtain
\begin{align*}
  \Reg(T) &= \sum_{t=1}^{T} \left(\bff_t(x_t) - \bff_t(x^*)\right)  \\
          &\leq \sum_{t=1}^{T} \left( \frac{1}{2\eta_t} \|x_t - x^*\|^2 - \frac{1}{2\eta_t} \| x_{t+1} - x^*\|^2 \right) + \frac{G^2}{2} \sum_{t=1}^{T} \eta_t \\  
          & = \sum_{t=1}^{T} \left( (\frac{1}{2\eta_{t}} - \frac{1}{2\eta_{t-1}}) \|x_{t} - x^*\|^2 \right) + \frac{G^2}{2} \sum_{t=1}^{T} \eta_t.
\end{align*}
Since the set $\K$ has diameter $D$, we have $\|x_t - x^*\| \leq D$, which implies
\begin{align*}
  \Reg(T) &\leq D^2 \sum_{t=1}^{T} \left( \frac{1}{2\eta_{t}} - \frac{1}{2\eta_{t-1}} \right) + \frac{G^2}{2} \sum_{t=1}^{T} \eta_t \\
          & = \frac{D^2}{2\eta_T} + \frac{G^2}{2} \sum_{t=1}^{T} \eta_t.
\end{align*}
By setting $\eta_t = \frac{D}{G\sqrt{t}}$, we conclude
\begin{align*}
  \Reg(T) \leq \frac{D G}{2\sqrt{T}} + \frac{DG}{2} \sum_{t=1}^{T} \frac{1}{\sqrt{t}}.
\end{align*}
Since $\sum_{t=1}^{T} \frac{1}{\sqrt{t}} \leq 2\sqrt{T}$, we have
\begin{align*}
  \Reg(T) \leq \frac{D G}{2\sqrt{T}} + DG \sqrt{T} = \calO ( D G \sqrt{T} ).
\end{align*}
Thus, we complete the proof.
\end{proof}

For strongly convex functions,  online gradient descent can achieve a regret bound that is logarithmic in the time $T$.

\begin{theorem}(\cite{hazan2007logarithmic})\label{chap2-thm-ogd-scvx}
Let the conditions in Theorem~\ref{chap2-thm-ogd-cvx} hold. If the loss functions $\bff_1,\ldots,\bff_T$ are $\mu$-strongly convex, then the online gradient descent algorithm with step size $\eta_t = \frac{1}{\mu t}$ guarantees $\Reg(T) \leq \calO (\log(T))$ for all $T\geq 1$.
\end{theorem}
\begin{proof}
  Let $x^* = \argmin_{x\in\K} \sum_{t=1}^{T} \bff_t(x)$. By the strong convexity of $\bff_t$, we have
  \begin{align*}
    \bff_t(x_t) - \bff_t(x^*) \leq \llangle \nabla \bff_t(x_t), x_t - x^* \rrangle - \frac{\mu}{2} \|x_t - x^*\|^2.
  \end{align*}
  Following the same steps as in the proof of Theorem~\ref{chap2-thm-ogd-cvx}, we obtain
  \begin{align}\label{eq:chap2-ogd-scvx-1}
    \bff_t(x_t) - \bff_t(x^*) \leq \left( \frac{1}{2\eta_t} - \frac{\mu}{2} \right) \|x_t - x^*\|^2 - \frac{1}{2\eta_t} \| x_{t+1} - x^*\|^2 + \frac{ G^2}{2}\eta_t.
  \end{align}
  Summing~\eqref{eq:chap2-ogd-scvx-1} over $t=1,2,\dots,T$, we obtain
  \begin{align*}
    \Reg(T) &\leq D^2 \sum_{t=1}^{T} \left( \frac{1}{2\eta_{t}} - \frac{1}{2\eta_{t-1}} - \frac{\mu}{2} \right) + \frac{G^2}{2} \sum_{t=1}^{T} \eta_t.
  \end{align*}
  By setting $\eta_t = \frac{1}{\mu t}$, we conclude
  \begin{align*}
    \Reg(T) & \leq D^2 \sum_{t=1}^{T} \left( \frac{\mu t}{2} - \frac{\mu (t-1)}{2} - \frac{\mu}{2} \right) + \frac{G^2}{2} \sum_{t=1}^{T} \frac{1}{\mu t} \\
    & = \frac{G^2}{2} \sum_{t=1}^{T} \frac{1}{\mu t}.
  \end{align*}
  Since $\sum_{t=1}^{T} \frac{1}{t} \leq (1 + \log(T))$, we have
  \begin{align*}
    \Reg(T) \leq \frac{G^2}{2\mu} (1 + \log(T)) = \calO (\log(T)).
  \end{align*}
  Thus, we complete the proof.
\end{proof}

\subsection{Online bandit gradient descent}
Another important setting of Euclidean online learning is the case where the learner only observes the values of loss functions after each decision has been made. This is known as bandit feedback and direct gradient descent becomes impossible as the learner can no longer compute the gradient of the losses. The idea is then to build gradient estimators from points of function values. 
\begin{mybox}{Gradient Estimators}
Let $k>2$, and $u$  be a random vector drawn uniformly from the unit sphere $\mathbb{S}_1:=\{x\in \mathbb{R}^n:\|x\|_2=1\}$, and $\varepsilon$ be some positive constant.
\begin{itemize}
\item (\textit{One-point estimator})  
$
\mathbf{g}^{(1)}( x) = n \bff( x + \varepsilon  {u}) {u}/{\varepsilon};
$
\item  (\textit{Two-point estimator}) 
$
\mathbf{g}^{(2)}(x) =  \frac{n \left( \bff( x + \varepsilon  {u}) - \bff( x -\varepsilon  {u})  \right){u}}{{2 \varepsilon}}. 
$
\end{itemize} 
\tcblower
\end{mybox}

The following lemma establishes the effectiveness of the above gradient estimators, which shows that the mean of the estimators serves as an unbiased estimation for the gradient of a smoothed version of the function $\bff$ at point $x$. 
\begin{lemma}(\cite{flaxman-2004-one-point})\label{lem-multi-point} Define  $\tilde{\bff}(x) = \expect [\bff (x + \varepsilon {v})]$,
where ${v}$ is a random variable drawn uniformly from the unit ball $\mathbb{B}_1$. It holds
$\expect \big[  \mathbf{g}^{(i)}(x) \big] = \nabla \tilde{\bff}(x)$, for $i = 1,2$. 
\end{lemma}

Now, to replace the exact gradient information with the estimated gradient value in Online Gradient Descent, it is clear that the learner needs to play a randomized decision $x_t$ for each step $t$. The regret $\Reg(T)$   will then be evaluated by its expected value to account for the randomness in $x_t$. It turns out, the projection step will also need to be adjusted to control the error induced by the difference between the exact and estimated gradients, where the projections take place onto a shrunk version of $\K$ instead of   $\K$ itself.  
 
\begin{mybox}{Online Bandit Gradient Descent}
{\bf Initialize} convex set $\K\subseteq\reals^n$, $y_1 \in \K$, $\eta_1,\ldots,\eta_T > 0$, shrinkage coefficient $\pi$.

\medskip

For $t=1,2,\dots,T$, the learner   DO
\begin{itemize}
\item Select $x_t=y_t + \varepsilon  {u}_t$, where ${u}_t$ is drawn uniformly and independently  from the
unit sphere;
\item Play $x_t$ and  Suffer (and observe) loss $\bff_t (x_t)$;
\item  Construct $\mathbf{g}^{(1)}_t = n   \bff_t (x_t){u}_t/{\varepsilon}$;
\item Update $y_{t+1} = \proj_{(1-\pi)\K} \left( y_{t} - \eta_t \mathbf{g}^{(1)}_t\right).
$
\end{itemize}
\end{mybox}
\medskip

The following result shows that for the Online Bandit Gradient Descent with the one-point gradient estimator, sublinear regret bound can still be achieved at the order of $\calO (T^{3/4})$. Let $\mathbb{B}_a:=\{x\in \mathbb{R}^n:\|x\|_2\leq a\}$ be the ball with radius $a$. 
 
\begin{theorem}\label{chap2-thm-bandit-1} (\cite{flaxman-2004-one-point})
Assume that there exist $r,R$ such that $\mathbb{B}_r \subseteq \calX \subseteq \mathbb{B}_R$. Suppose $\bff_1,\ldots,\bff_T$ are convex functions that are bounded over $\K$ (\ie, $|\bff_i(x)| \in [-C,C]$, for all $x\in\K$ and $ i=1,\ldots,T$) and $G$-Lipschitz with respect to the Euclidean norm over $\K$.  Then, the Online Bandit Gradient Descent with one-point estimator  guarantees the following regret bound for sufficiently large $T$:
$$
\mathbb{E} (\Reg(T))\leq \calO (\sqrt{RdC(G+C/r)} T^{3/4})   
$$ 
  with step size $\eta_t = \frac{R}{C \sqrt{T}}$, exploration coefficient $\varepsilon = T^{-.25} \sqrt{\frac{R d C r}{3(G r + C)}}$ and shrinkage coefficient $\xi = \frac{\varepsilon}{r}$.
\end{theorem}

With two-point gradient estimators, the achievable regret bound for Online Bandit Gradient Descent is $\calO (\sqrt{T})$ which is of the same order as that of full information feedback, with an additional factor depending on the dimension of the Euclidean space $n$. It is also possible to construct $k$-point gradient estimators that further reduce the achievable regret (but still $\calO (\sqrt{T})$). Such extensions can be found in \cite{shamir-2017-JMLR,agarwal-2010-COLT}. 
\subsection{Online Optimistic Gradient Descent}

The online optimistic gradient descent algorithm is a powerful framework used in analyzing the dynamic regret 
\begin{align*}
  \dregret(u_1,u_2,\ldots,u_T) = \sum_{t=1}^{T} \left( \bff_t(x_t) - \bff_t(u_t) \right),
\end{align*}
for online optimization in non-stationary environments.
\begin{mybox}{Online Optimistic Gradient Descent}
{\bf Initialize} convex set $\K\subseteq\reals^n$, $x_1 = \hat{x}_1 \in \K$, $\eta_1,\ldots,\eta_T > 0$.
\medskip

For $t=1,\dots,T$, the learner  DO
\begin{itemize}
  \item Select $x_t$;
  \item Receive  $\nabla \bff_t(x_t)$ and suffer loss $\bff_t (x_t)$;
  \item Construct a optimistic vector $M_{t+1}$ from the past gradients or oracles;
  \item Update 
  \begin{align*}
    \begin{cases} 
      \hat{x}_{t+1} = \proj_{\K} \left( \hat{x}_{t} - \eta_t \nabla \bff_t(x_t)  \right) \\
      x_{t+1} = \proj_{\K} \left( \hat{x}_{t+1} - \eta_t M_{t+1} \right); 
    \end{cases}
  \end{align*}
\end{itemize}
\end{mybox}

The online optimistic gradient descent algorithm operates in two steps. First, the algorithm updates the decision $x_{t+1}$ based on the optimistic vector $M_{t+1}$, which provides an estimate for the future gradient. In the second step, the algorithm refines this update using the actual gradient $\nabla \bff_t(x_t)$. These two steps allow the algorithm to adjust in advance based on predictions and then fine-tune its decision based on actual feedback, enabling it to adapt quickly to changes.

The following theorem provides a dynamic regret bound for the online optimistic gradient descent algorithm, taking into account both the gradient variation
\[
V_T = \sum_{t=2}^{T} \sup_{x\in\K} \left\| \nabla \bff_t(x) - \nabla \bff_{t-1}(x) \right\|
\]
and the path length
\[
P_T = \sum_{t=2}^{T} d(x_t, x_{t-1}).
\]

\begin{theorem}(\cite{zhao2020dynamic})\label{chap2-thm-ogd-dynamic}
Let $\K$ be a non-empty, closed, convex set with diameter $D$, i.e., $\max_{x,y\in\K} \|x - y \| \leq D$. Let $\bff_1,\ldots,\bff_T$ be an arbitrary sequence of convex functions with bounded and Lipschitz continuous gradients, i.e., $\| \nabla \bff_t(x) \| \le G, \forall x\in\K$ and $\| \nabla \bff_t(x) - \nabla \bff_{t}(y) \| \le L \|x - y\|, \forall x,y\in\K$. Then, the Online Optimistic Gradient Descent Algorithm with step size $\eta_t \le \frac{1}{4L}$ and optimistic vector $M_t = \nabla \bff_{t-1}(x_{t-1})$ guarantees, for all comparator sequences $u_1,u_2,\ldots,u_T \in \K$,
\[
\dregret(u_1,u_2,\ldots,u_T) \le \eta(G^2 + 2 V_T) + \frac{1}{2\eta}(D^2 + 2 D P_T).
\]
\end{theorem}

There are several extensions of the online optimistic gradient descent algorithm that can achieve tighter dynamic regret bounds. For example, using an adaptive step size or incorporating a meta-expert framework to determine the optimal step size can improve performance. Such extensions are discussed in \cite{jadbabaie15online,zhao2020dynamic}.

\chapter{Riemannian Online Gradient Descent}\label{chap:chap3}
In this chapter, we introduce a simple yet fundamental algorithm, the Riemannian Online Gradient Descent (R-OGD), for online optimization over Riemannian manifolds in the full information feedback setting. The Riemannian Online Gradient Descent algorithm combines elements from the Euclidean Online Gradient Descent and Riemannian (offline) Gradient Descent methods. The pseudo-code for the algorithm is presented below.

\begin{mybox}{Riemannian Online Gradient Descent (R-OGD)}
{\bf Initialize} Riemannian manifold $\M$, convex set $\K\subseteq\M$, $x_0 \in \K$, step size $\eta_1,\ldots,\eta_t > 0$.

\medskip

For $t=1,\dots,T$, the learner  DO
\begin{itemize}
  \item The learner selects $x_t$;
  \item Receive  $\grad \bff_t(x_t)$ and suffer loss $\bff_t (x_t)$;
  \item Update intermediate point $\tilde{x}_{t+1} = \exp_{x_t}\left(-\eta_t \grad \bff_t(x_t)\right)$;
  \item Project $\tilde{x}_{t+1}$ onto $\K$: $x_{t+1} = \proj_{\K}(\tilde{x}_{t+1})$.
\end{itemize}
\end{mybox}

As discussed in Chapter~\ref{chap:prelim}, Hadamard manifolds (i.e., manifolds with non-positive sectional curvature) and non-Hadamard, general manifolds (i.e., manifolds with both negative and positive sectional curvature) exhibit significant differences in their geometric properties. Due to these differences, we analyze the regret bounds separately for Hadamard manifolds and general manifolds. The corresponding regret bounds are summarized in Table~\ref{table:chap3-rogd}.

\begin{table}[H]
  \centering

  \begin{tabular}{@{}lll@{}}
  \toprule
  {Symbol} &  {Definition} &  {Expression} \\ 
  \midrule
  $D$ & Diameter of $\K$ & -- \\ 
  $\zeta$ & Constant related to $\unka$ & $\zeta = \sqrt{| \unka |} D\coth( \sqrt{| \unka |} D)$ \\
  $\tilsigma$ &  Constant related to $\ovka$ & $\tilsigma = \max\{ 0, -\sqrt{\ovka}D\cot( 2\sqrt{\ovka} D) \}$ \\
  \bottomrule
  \end{tabular}
    \caption{Symbol definitions in Table~\ref{table:chap3-rogd}}
  \label{table:chap3-notation}
  \end{table}

\begin{table}[H]
\centering
\begin{tabular}{c|c|c|c}
\toprule
 {Curvature}& $[\unka,0]$, $(\unka < 0)$ & $[\unka,\ovka]$, $(\ovka > 0)$ & $\{0\}$  \\
 {Range} &  {(Hadamard)} &  {(General)} &  {(Flat)} \\
\midrule
\multirow{2}{*}{gsc-convex} 
& \multirow{2}{*}{$\calO(\sqrt{ \zeta T})$}  
& \multirow{2}{*} {$\calO\left(  ( \sqrt{ \zeta}  + \tilsigma) \sqrt{T} \right)$} 
& \multirow{2}{*}{$\calO(\sqrt{T})$} \\
& & \\
\hline 
Strongly & \multirow{2}{*}{$\calO\left( \zeta \log(T)\right)$} & \multirow{2}{*}{$\calO\left((\zeta +  \tilsigma) \log(T) \right)$} & \multirow{2}{*}{$\calO(\log T)$} \\
gsc-convex  & & \\
\hline 
Lower & \multirow{2}{*}{$\Omega(\sqrt{T})$} & \multirow{2}{*}{--} & \multirow{2}{*}{$\Omega(\sqrt{T})$} \\
Bound & & \\
\bottomrule
\end{tabular}
\caption{Regret bounds for the R-OGD and comparison with the Euclidean counterpart. Here, $T$ denotes the time horizon, and $D$, $\zeta$, $\tilsigma$ are parameters related to the geometry features, as defined in Table~\ref{table:chap3-notation}.}
\label{table:chap3-rogd}
\end{table}
To establish the regret bounds for the Riemannian Online Gradient Descent algorithm, we first introduce the following assumptions, which are adapted from those in Euclidean online learning and Riemannian (offline) optimization.

\begin{assumption}\label{asm:chap3-fea-sol}
	There exists   $x^* \in \K$ such that  $ x^* = \arg\min \sum_{t=1}^T \bff_t(x) $.
\end{assumption}

\begin{assumption}\label{asm:chap3-bdd}
	The set $\K$ is a uni-gsc-convex set   with a diameter $D$, i.e., there exists $D>0$ such that $d(x,y) \leq D$ for any $x,y \in \K$.
\end{assumption}

\begin{assumption}\label{asm:chap3-cvx}
  The functions $\bff_t$ are gsc-convex and $G$-gsc-Lipschitz on $\K$, i.e., there exists   $G>0$ such that $\|\grad \bff_t(x)\| \leq G$ for all $t\in [T]$ and $x\in \K$. 
\end{assumption}

\section{Achievable Regret on Hadamard Manifolds}
We now establish the regret bounds for the Riemannian Online Gradient Descent algorithm on Hadamard manifolds, with the following additional assumption.

\begin{assumption}\label{asm:chap3-hadamard}
  The Riemannian manifold $\M$ is complete and simply connected. The sectional curvature at every point of $\M$ lies within the interval $[\unka, 0]$, where $\unka < 0$.
\end{assumption}

\begin{theorem}[Geodesically Convex Case] \label{thm:chap3-cvx-hada}
  Suppose that Assumptions~\ref{asm:chap3-fea-sol}-~\ref{asm:chap3-hadamard} hold. Then the R-OGD algorithm with step size $\eta_t = \frac{D}{G\sqrt{\zeta(\unka,D)t}}$ guarantees the following regret bound for all $T\ge 1$,
  \[\Reg (T)  \le \frac{3}{2}DG\sqrt{\zeta(\unka , D) T}.\]
\end{theorem}
\begin{proof}
  By the gsc-convexity, we have 
	\begin{align}\label{eq:chap3-rogd-cvx}
	    \bff_t(x_t) - \bff_t(x^*) \le \llangle -\nabla \bff_t(x_t) , \expinv{x_t}{x^*} \rrangle. 
	\end{align}
	Recalling Theorem \ref{thm:chap2-zhang} in the geodesic triangle $\triangle x_t\tilde{x}_{t+1}x^*$ gives that 
	\begin{align*}
	     \llangle -\eta_t \nabla \bff_t(x_t) , \expinv{x_t}{x^*} \rrangle \le & \frac{1}{2}(d^2(x_t,x^*) - d^2(\tilde{x}_{t+1} , x^*)) \\ & + \frac{1}{2} \zeta(\unka,d(x_t,x^*))  \| \eta_t \nabla \bff_t(x_t) \|^2.
	\end{align*}
	Given the Lipschitz constant $G$, we obtain
	\begin{align}\label{eq:chap3-cvx-hada-sum}
		\nonumber     &\bff_t(x_t) - \bff_t(x^*) \\ 
    \nonumber \le &  \frac{1}{2\eta_t}(d^2(x_t,x^*) - d^2(\tilde{x}_{t+1} , x^*)) + \frac{1}{2} \zeta\big(\unka,d(x_t,x^*)\big) G^2 \eta_t \\
    \nonumber\le & \frac{1}{2\eta_t}\left(d^2(x_t,x^*) - d^2(x_{t+1} , x^*)\right) + \frac{1}{2} \zeta\big(\unka,d(x_t,x^*)\big) G^2 \eta_t \\ 
        & + \frac{1}{2 \eta_t} \left( d^2(x_{t+1},x^*) - d^2(\tilde{x}_{t+1} , x^*) \right).
	\end{align}
	Summing \eqref{eq:chap3-cvx-hada-sum} from $t=1$ to $T$, we obtain
		\begin{align*}
		&\Reg(T) \\ 
    =& \sum_{t=1}^{T} \bff_t(x_t) - \sum_{t=1}^{T}\bff_t(x^*) \\
		\le & \sum_{t=1}^{T} \frac{1}{2\eta_t} \big (d^2(x_t,x^*) - d^2(x_{t+1},x^*) \big)  + \sum_{t=1}^{T}  \frac{1}{2} \zeta\big(\unka,d(x_t,x^*)\big) G^2\eta_t\\
    & + \sum_{t=1}^{T} \frac{1}{2\eta_t} \big (d^2(x_{t+1},x^*) - d^2(\tilde{x}_{t+1},x^*) \big) \\
		  = & \sum_{t=2}^{T} d^2(x_t,x^*) (\frac{1}{2\eta_t} - \frac{1}{2\eta_{t-1}} ) +\frac{1}{2 \alpha_1} d^2(x_1,x^*)  \\ 
      & +\frac{1}{2} G^2\sum_{t=1}^{T} \zeta\big(\unka,d(x_t,x^*)\big) \eta_t + \sum_{t=1}^{T} \frac{1}{2\eta_t} \big (d^2(x_{t+1},x^*) - d^2(\tilde{x}_{t+1},x^*) \big).
    \end{align*}
    Since $x_{t+1} = \proj_\K(\exp_{x_t} (-\eta_t g_t)) =\proj_\K(\tilde{x}_{t+1})$, we apply Lemma \ref{lemma:chap2-hada-proj}, and have
    \begin{align*}
        d(x_{t+1},x^*) \le d(\tilde{x}_{t+1},x^*),
    \end{align*}
    which directly implies
    \begin{align}\label{eq:chap3-proj-error-hada}
        \sum_{t=1}^{T} \frac{1}{2\eta_t} \big (d^2(x_{t+1},x^*) - d^2(\tilde{x}_{t+1},x^*) \big) \le 0.
    \end{align}
  Additionally, because the set $\K$ has diameter $D$, we have
	\begin{align*}
	    \zeta\big(\unka,d(x_t,x^*)\big) \le \zeta(\unka,D), \quad \forall t \in [T],
	\end{align*}
	Therefore, we obtain
	\begin{align*}
		\Reg(T)  &\le  D^2 \sum_{t=2}^{T}  (\frac{1}{2\eta_t}- \frac{1}{2\eta_{t-1}}) + D^2 \frac{1}{2 \eta_1}+ \frac{1}{2}\zeta(\unka , D) G^2\sum_{t=1}^{T} \eta_t \\
		      &=  D^2 \frac{1}{2\eta_t} + \frac{1}{2}\zeta(\unka , D) G^2\sum_{t=1}^{T}   \eta_t.
	\end{align*}
    Setting $\eta_t = \frac{D}{G\sqrt{\zeta(\unka,D)t}} $, we get
	\begin{align*}
	    \Reg(T) & \le \frac{DG\sqrt{\zeta(\unka , D)}}{2}\sqrt{T} + \frac{1}{2}\zeta(\unka , D) G^2  \sum_{t=1}^{T}   \eta_t  \\
	    &\le  \frac{DG\sqrt{\zeta(\unka , D)}}{2}\sqrt{T} + \frac{1}{2}\zeta(\unka , D) G^2  \frac{2D}{G\sqrt{\zeta(\unka,D)}}\sqrt{T} \\
		& = \frac{3}{2}DG \sqrt{\zeta(\unka , D) T}.
	\end{align*}
	The second inequality is based on the inequality $\sum_{t=1}^T \frac{1}{\sqrt t } \le 2 \sqrt{T}$, and then we complete our proof for Theorem \ref{thm:chap3-cvx-hada}. 
\end{proof}

Moreover, similar to the case in Euclidean online optimization, the regret bound can be further improved to $\mathcal{O}(\log T)$ if the loss functions are strongly gsc-convex.

\begin{theorem}[Strongly Geodesically Convex Case] \label{thm:chap-scvx-hada}
  Suppose that Assumptions~\ref{asm:chap3-fea-sol}-~\ref{asm:chap3-hadamard} hold, and that $\bff_t$ is $\mu$-strongly gsc-convex for any $t \in [T]$. Then the R-OGD algorithm with step sizes $ \eta_t = \frac{1}{\mu t}$ guarantees the following regret bound for all $T\ge 1$:
  \[\Reg (T) \le \frac{G^2\zeta(\unka,D)}{2\mu}(1+\log T).\]
\end{theorem}
\begin{proof}
  By the strong gsc-convexity, we have 
	    \[ \bff_t(x_t) - \bff_t(x^*) \le \llangle -\nabla \bff_t(x_t) , \expinv{x_t}{x^*} \rrangle - \frac{\mu}{2} d^2(x_t,x^*).  \] 
	With similar arguments as in the proof of Theorem \ref{thm:chap3-cvx-hada}, we have
	\begin{align}
		\label{eq:chap3-scvx-hada-sum}
		\nonumber \bff_t(x_t) - \bff_t(x^*) \le & \frac{1}{2\eta_t}\big(d^2(x_t,x^*) - d^2(x_{t+1} , x^*)\big) \\
    \nonumber                               & + \frac{1}{2} \zeta\big(\unka,d(x_t,x^*)\big) G^2 \eta_t - \frac{\mu}{2} d^2(x_t,x^*) \\
                                            & + \frac{1}{2\eta_t} \big(d^2(x_{t+1},x^*) - d^2(\tilde{x}_{t+1} , x^*)\big).
	\end{align}
	Summing \eqref{eq:chap3-scvx-hada-sum} from $1$ to $T$, we obtain
	\begin{align*}
		 &\Reg(T) =\sum_{t=1}^{T} \bff_t(x_t) - \sum_{t=1}^{T}\bff_t(x^*) \\
		\le & \sum_{t=1}^{T} \frac{1}{2\eta_t} \big (d^2(x_t,x^*) - d^2(x_{t+1},x^*) \big) \\ 
        & +\sum_{t=1}^{T}  \frac{1}{2}  \zeta(\unka,d(x_t,x^*)) G^2\eta_t -  \sum_{t=1}^{T} \frac{\mu}{2} d^2(x_t,x^*)\\
        & + \sum_{t=1}^{T} \frac{1}{2\eta_t} \big (d^2(x_{t+1},x^*) - d^2(\tilde{x}_{t+1},x^*) \big) \\
     =  & \sum_{t=2}^{T} d^2(x_t,x^*) (\frac{1}{2\eta_t} - \frac{1}{2\eta_{t-1}} - \frac{\mu}{2} )  \\
        & + d^2(x_1,x^*) (\frac{1}{2\eta_1}  - \frac{\mu}{2})+\frac{1}{2} G^2\sum_{t=1}^{T} \zeta(\unka,d(x_t,x^*)) \eta_t \\
        & + \sum_{t=1}^{T} \frac{1}{2\eta_t} \big (d^2(x_{t+1},x^*) - d^2(\tilde{x}_{t+1},x^*) \big).
	\end{align*}
  Since we have
  \begin{align*}
    d(x_t,x^*) \le D, \quad \forall t \in [T]  \\
    \zeta\big(\unka,d(x_t,x^*)\big) \le \zeta(\unka,D), \quad \forall t \in [T] 
  \end{align*}
  and
  \begin{align*}
    \sum_{t=1}^{T} \frac{1}{2\eta_t} \big (d^2(x_{t+1},x^*) - d^2(\tilde{x}_{t+1},x^*) \big) \le 0,
  \end{align*}  
  we obtain
	\begin{align*}
		\Reg(T) & \le \sum_{t=2}^{T} D^2 (\frac{1}{2\eta_t} - \frac{1}{2\eta_{t-1}} - \frac{\mu}{2} ) - \frac{\mu}{2})+\frac{1}{2} G^2\sum_{t=1}^{T} \zeta(\unka,d(x_t,x^*)) \eta_t\\
		 & = \frac{1}{2}\zeta(\unka , D) G^2\sum_{t=1}^{T}   \eta_t.
	\end{align*}
    Setting $\eta_t = \frac{1}{\mu t} $, we get
	\begin{align*}
		\Reg(T) & \le\frac{1}{2}\zeta(\unka , D) G^2  \sum_{t=1}^{T}   \eta_t   \le \frac{\zeta(\unka , D) G^2}{2\mu}(1+\log T).
	\end{align*}
	Then we completed the proof of Theorem~\ref{thm:chap-scvx-hada}.
  \end{proof}

  \begin{remark}
    Theorems~\ref{thm:chap3-cvx-hada} and~\ref{thm:chap-scvx-hada} show that the Riemannian Online Gradient Descent algorithm achieves $\calO(\sqrt{\zeta(\unka,D) T})$ for gsc-convex loss functions and $\calO(\zeta(\unka,D) \log T)$ for strongly gsc-convex loss functions. These regret bounds are in the same order as those in the Euclidean Online Gradient Descent algorithm (Theorems~\ref{chap2-thm-ogd-cvx} and~\ref{chap2-thm-ogd-scvx}), with an additional factor depending on the sectional curvature, indicating that the R-OGD algorithm is a no-regert algorithm on Hadamard manifolds. 
    
    Furthermore, the factor $\zeta(\unka,D)$ reveals the effect of the sectional curvature on the regret performance.  Note that the term 
      \begin{align*}
        \zeta(\unka,D) = ( \sqrt{-\unka} D) \coth(\sqrt{-\unka} D) \le 1 + |\unka|^{\frac{1}{2}} D
      \end{align*}
      Therefore, the regret bounds in Theorems~\ref{thm:chap3-cvx-hada} and~\ref{thm:chap-scvx-hada} are of the order $$
      \calO \left( \sqrt{1 + |\unka|^{\frac{1}{2}} T} \right)$$ and $$\calO\left( (1 + |\unka|^{\frac{1}{2}}) \log T \right),$$ respectively. These results indicate that the regret increases as the lower bound of the sectional curvature, $|\unka|$, becomes larger. This is consistent with the intuition that higher curvature results in a more complex geometry of the manifold, making the optimization problem more challenging to solve.

        In addition, the optimal step size $\calO\left(\frac{1}{\sqrt{\zeta(\unka, D)t}}\right)$ for gsc-convex loss highlights the impact of curvature on the trade-off between exploration and exploitation. The increase of $\zeta$ with $|\unka|$ indicates that greater curvature encourages the algorithm to focus more on effective exploitation of past information.

      When $\unka = 0$, i.e., the manifold becomes flat, the Riemanian Online Gradient Descent is now equivalent to the Euclidean Online Gradient Descent. Meanwhile the regret bounds in Theorem~\ref{thm:chap3-cvx-hada} and Theorem~\ref{thm:chap-scvx-hada} reduce to $\calO(\sqrt{T})$ and $\calO(\log T)$, and the optimal step size reduce to $\calO(\frac{1}{\sqrt{t}})$ and $\calO(\frac{1}{t})$, respectively. This demonstrates that the Riemannian Online Gradient Descent algorithm  matches the regret bound of its Euclidean counterpart when the manifold is flat.

  \end{remark}

  Like Euclidean online optimization, we address the question of whether there exists an algorithm that can achieve a regret bound tighter than $\calO(\sqrt T)$ for gsc-convex functions. Theorem \ref{thm:chap3-hada-lower} provides a negative answer to this question.
  
  \begin{theorem}\label{thm:chap3-hada-lower}
     Suppose that Assumptions~\ref{asm:chap3-fea-sol}-~\ref{asm:chap3-hadamard} hold. Then, for any Hadamard manifold $\M$, the regret for Riemannian online convex optimization is at least $\Omega(DL\sqrt T)$ in the worst-case scenario, regardless of the chosen strategy.
  \end{theorem}
  
  Theorem~\ref{thm:chap3-hada-lower} demonstrates that, similar to the Euclidean setting, the regret of any Riemannian online convex optimization algorithm cannot be better than $\Omega(\sqrt T)$ in the worst case. Furthermore, Theorem \ref{thm:chap3-hada-lower} confirms that the regret bound of the R-OGD algorithm given in Theorem \ref{thm:chap3-cvx-hada} is tight, up to a constant factor.

  \subsection{Proof of Theorem \ref{thm:chap3-hada-lower}}
  To prove Theorem \ref{thm:chap3-hada-lower}, we first introduce a specific instance of Riemannian online convex optimization called Riemannian Online Busemann Optimization, denoted as $\mathtt{ROBO}(\M, p, \K, D, L, \gamma)$. We then prove Theorem \ref{thm:chap3-hada-lower} by analyzing the worst-case regret for the $\mathtt{ROBO}$.

  To begin, we introduce the definition of Busemann functions, as given by \citet{ballmann1995lectures}.

  \begin{definition}[\cite{ballmann1995lectures}]
    Let $\M$ be a Hadamard manifold and let $\gamma: [0,\infty) \to \M$ be a geodesic ray on $\M$ with $\|\dot\gamma(0)\| = 1$. The Busemann function associated with $\gamma$ is defined as
    \[
    \bff_\gamma(x) = \lim_{t \to \infty} \big(d(x, \gamma(t)) - t\big).
    \]
  \end{definition}

  We now state some important properties of Busemann functions.

  \begin{lemma}[\citealp{ballmann1995lectures}]\label{lemma:chap3-busemann}
    If $\bff_\gamma$ is a Busemann function, then the following properties hold.
    \begin{enumerate}
        \item[(i)] $\bff_\gamma$ is gsc-convex;
        \item[(ii)] $\nabla \bff_\gamma(\gamma(t)) = -\dot\gamma(t)$ for every $t \in [0, \infty)$;
        \item[(iii)] $\|\nabla \bff_\gamma(x)\| \le 1$ for every $x \in \M$.
    \end{enumerate}
  \end{lemma}

  Next, we introduce some notations. Let $D, L > 0$ be two constants. Let $\M$ be a Hadamard manifold, and let $p \in \M$ be a point. Define $\K = \{x \in \M \mid d(x, p) \le D\}$ as a geodesic ball centered at $p$ with radius $D$. Let $\gamma: \mathbb{R} \to \M$ be a geodesic with $\|\dot\gamma(0)\| = 1$ and $\gamma(0) = p$. The Busemann functions $\bff_+$ and $\bff_-$ correspond to the geodesic rays $\gamma_+(t) = \gamma(t)$ and $\gamma_-(t) = \gamma(-t)$, respectively. We now define the Riemannian Online Busemann Optimization problem $\mathtt{ROBO}(\M, p, \K, D, L, \gamma)$ as follows.

    \begin{definition}[Riemannian Online Busemann Optimization]
      The Riemannian Online Busemann Optimization problem, denoted as $$\mathtt{ROBO}(\M, p, \K, D, L, \gamma),$$ is defined as follows: At each round $t$, the learner selects a point $x_t \in \K$, receives a loss function $\bff_t$ that is randomly and uniformly chosen from the set $\{L \bff_+, L \bff_-\}$, and then incurs a loss $\bff_t(x_t)$. The regret of the \texttt{ROBO} problem is given by
      \[
      \Reg(T) = \sum_{t=1}^{T} \bff_t(x_t) - \min_{x \in \K} \sum_{t=1}^{T} \bff_t(x).
      \]
    \end{definition}

Lemma~\ref{lemma:chap3-busemann-min} concerns the minimum value of $\sum_{t=1}^T \bff_t(x)$.

\begin{lemma}\label{lemma:chap3-busemann-min}
   Consider the problem $\mathtt{ROBO}(\M, p, \K, D, L, \gamma)$. Suppose the loss function $L \bff_+$ is selected $a$ times and $L \bff_-$ is selected $b$ times, where $a, b \in \mathbb{N}$. Then the minimum of $\sum_{t=1}^T \bff_t(x)$ over the set $\K$ is given by:
   \[
   \min_{x \in \K} \sum_{t=1}^T \bff_t(x) = \min_{x \in \K} L (a \bff_+(x) + b \bff_-(x)) = -|a - b| DL.
   \]
\end{lemma}

	    \begin{proof}
    	   By the gsc-convexity of $\bff_+$ and $\bff_-$,  for any $x \in \K$, we have
    	        \[ a\bff_+(x)+b\bff_-(x) \ge a\bff_+(p)+b\bff_-(p)  + \llangle a \nabla \bff_+(p)+ b \nabla \bff_-(p), \expinv{p}{x} \rrangle. \] 
    	   Because $\nabla \bff_+(p) = \dot\gamma(0) $, $\nabla \bff_-(p) = -\dot\gamma(0) $ and $\bff_{\pm}(p) = 0$, we have 
    	        \[ a\bff_+(x)+b\bff_-(x) \ge \llangle -(a-b) \dot\gamma(0) , \expinv{p}{x} \rrangle, \forall x \in \K. \] 
    	   Moreover, since $\| \dot\gamma(0) \| = 1$ and $\|\expinv{p}{x} \| = d(x,p) \le D $, we have
    	        \begin{align}\label{eq:chap3-busemann-upper}
    	            \nonumber &\min_{x\in\K} L(a\bff_+(x)+b\bff_-(x))\\ 
                  \nonumber\ge & \min_{x\in\K} L\llangle-(a-b) \dot\gamma(0) , \expinv{p}{x} \rrangle\\
                  \ge & -|a-b|DL.
    	        \end{align}
    	   However, we see that 
         \begin{align*}
          &L\left(a\bff_+(\gamma(D))+b\bff_-(\gamma(D))\right) = (b-a)DL \\ 
          &L\left(a\bff_+(\gamma(-D))+b\bff_-(\gamma(-D))\right) = (a-b)DL,
         \end{align*}
         which implies 
    	        \begin{align}\label{eq:chap3-busemann-lower}
    	            \min_{x\in\K} L(a\bff_+(x)+b\bff_-(x)) \le \min \Big\{(b-a)DL , (a-b)DL \Big\} =  -|a-b|D.
    	        \end{align}
    	   Following from \eqref{eq:chap3-busemann-upper} and \eqref{eq:chap3-busemann-lower}, we complete our proof.
     \end{proof} 
  We now present the proof of Theorem \ref{thm:chap3-hada-lower}.

  \noindent \textit{Proof of Theorem \ref{thm:chap3-hada-lower}.}
        We begin our proof with an analysis of the worst-case regret of the problem $\mathtt{ROBO}(\M, p, \K, D, L, \gamma)$. In the \texttt{ROBO}, the expectation of the regret on loss functions $\{\bff_1,\bff_2,\dots,\bff_t\}$ is  
	        \begin{align}\label{eq:chap3-hada-lower-1}
	    	    \nonumber \E_{\bff_1,\dots,\bff_t} [\Reg(T)] = & \E_{\bff_1,\dots,\bff_t} [\sum_{t=1}^{T} \bff_t(x_t) - \min_{ x \in \K } \sum_{t=1}^{T}\bff_t(x) ] \\
		                              = & \E_{\bff_1,\dots,\bff_t} [\sum_{t=1}^{T} \bff_t(x_t)]-  \E_{\bff_1,\dots,\bff_t} [\min_{ x \in \K } \sum_{t=1}^{T}\bff_t(x)].
	        \end{align}

        Since $\bff_t$ is uniformly and independently chosen in $\{\bff_+,\bff_-\}$,  we can get 
	    \begin{align*}
			\nonumber \E_{\bff_1,\dots,\bff_t} [\sum_{t=1}^{T} \bff_t(x_t)] &= \sum_{t=1}^{T} \E_{\bff_t}[\bff_t(x_t)] \\
			\nonumber &= \sum_{t=1}^{T} \frac{1}{2} (L\bff_+(x_t) + L\bff_-(x_t))\\
			&\ge \frac{T}{2} \min_{ x \in \K } (L\bff_+(x) + L\bff_-(x)).
	    \end{align*}
	    Applying Lemma~\ref{lemma:chap3-busemann-min} with $a = b = 1$, we have
	    \begin{align}\label{eq:chap3-hada-lower-2}
			 \E_{\bff_1,\dots,\bff_t} [\sum_{t=1}^{T} \bff_t(x_t)] \ge \frac{T}{2} (1-1)DL = 0.
	    \end{align}    
        Putting \eqref{eq:chap3-hada-lower-2} into \eqref{eq:chap3-hada-lower-1}, we obtain 
            \[ \E_{\bff_1,\dots,\bff_t} [\Reg(T)] \ge - \E_{\bff_1,\dots,\bff_t} [\min_{ x \in \K } \sum_{t=1}^{T}\bff_t(x)]. \] 
      Applying Lemma~\ref{lemma:chap3-busemann-min} again with $a = \sum_{\bff_t = L \bff_+}1$ and $b = \sum_{\bff_t = L \bff_-}1$, we have 
		    \begin{align*}
		        \E_{\bff_1,\dots,\bff_t} [\Reg(T)] & \ge-\E_{\bff_1,\dots,\bff_t} [\min_{ x \in \K } \sum_{t=1}^{T}\bff_t(x)]\\
								 & = -\E_{\bff_1,\dots,\bff_t}\bigg[ -DL \big |\sum_{\bff_t = L \bff_+}1 - \sum_{\bff_t=L \bff_-}1\big| \bigg] \\
								 &= \E_{\epsilon_1,\dots,\epsilon_T}\bigg[ DL \big|\sum_{\epsilon_t=1}1 + \sum_{\epsilon_t=-1}-1\big | \bigg] \\
								 &= \E_{\epsilon_1,\dots,\epsilon_T}\bigg[ DL \big|\sum_{t=1}^T \epsilon_t \big|\bigg], 
	        \end{align*}
        where $\epsilon_t$ are i.i.d Rademacher variables $\epsilon_t = \pm1$ with probability 1/2. From the Khinchine’s inequality \citep{cesa2006prediction}, we finally get 
            \begin{align}\label{eq:chap3-hada-lower-3}
                \E_{\bff_1,\bff_2\dots,\bff_t} [\Reg(T)] \ge \frac{DL}{\sqrt{2}} \sqrt{T},
            \end{align}
        which indicates that no matter how we choose strategies in the \texttt{ROBO}, there is a sequence of functions $\{\bff_1,\bff_2,\dots,\bff_t\} \in \{L\bff_+,L\bff_-\}^T$ under which the regret is no less than $\frac{DL}{\sqrt{2}} \sqrt{T}$. Considering that the diameter of the set $\K$ is $2D$ and the Lipschitz constant of $\{L\bff_+,L\bff_-\}$ is $L$, we complete our proof.    $\hfill \square$

\section{Near-Contraction of Riemannian Projections}
In the remainder of this chapter, we present the regret analysis of the Riemannian Online Gradient Descent algorithm on general, non-Hadamard manifolds with both negative and positive curvature. To accommodate this setting, we relax Assumption~\ref{asm:chap3-hadamard} as follows.
\begin{assumption}\label{asm:chap3-non-hadamard}
  The Riemannian manifold $\M$ is complete and simply connected. There exist constants $\unka \le \ovka$ with $\ovka \ge 0$ such that the sectional curvature of $\M$ lies in $[\unka, \ovka]$.
  \end{assumption}
 
One of the most important differences between the Hadamard  and the non-Hadamard manifolds is the behavior of the Riemannian projection map. In the Hadamard manifold, the Riemannian projection map is a contraction, which is crucial for the regret analysis of the R-OGD. However, on manifolds with positive curvature, the Riemannian projection map is no longer a contraction. The following example illustrates this point.

\begin{example}~\label{example:chap3-non-contract}
  Suppose that $\M$ is a manifold with sectional curvature lies in $[0,\ovka]$, and $\gamma(s): \R \to \M$ is an arc-length parametrized geodesic. Let $\K$ be the set 
  \begin{align*}
      \K = \{ \gamma(t) \mid t \in [0, \frac{\pi}{4\sqrt{\ovka}}] \}.
  \end{align*}
  Let $\vfU(s)$ be a unit, parallel vector field along $\gamma$ that is normal to $\dot \gamma(s)$. We consider the following variation
  \begin{align*}
      \bfH(s,t) : [0,\frac{\pi}{4\sqrt{\ovka}}] \times [0,\frac{\pi}{4\sqrt{\ovka}}] &\rightarrow \M \\
                    (s,t)  & \rightarrow \exp_{\gamma(s)} (t U(s)).
  \end{align*}
  where we define $p_\delta = \bfH(0,\delta)$ and $q_\delta = \bfH(\frac{\pi}{4\sqrt{\ovka}}, \delta)$. Then there exists a sufficiently small $\delta_0$ such that
  \begin{align*}
      d(p_\delta,q_\delta) \le d(\proj_\K(p_\delta),\proj_\K(q_\delta)). \quad \forall \delta \le \delta_0,
  \end{align*}
  which indicates the non-expansiveness of the projection map $\proj_\K$ fails to hold. 
\end{example}

We can show this observation in two steps. 

\noindent{\em Step 1.} We first show that
\begin{align*}
    \proj_\K(p_\delta) = \gamma(0), \quad \proj_\K(q_\delta) = \gamma(\frac{\pi}{4\sqrt{\ovka}}), \quad \forall \delta \le \frac{\pi}{4\sqrt{\ovka}}.
\end{align*}
We begin with the cases of $p_\delta$. Denote $p = \gamma(0)$. For any point $x \in \K$ and any point $y = H(0,\delta'), \delta' \le \delta$, we have
$$d(x,y) \le d(x,p) + d(p,y) \le \frac{\pi}{2\sqrt{\ovka}}.$$

Therefore, we can apply Theorem~\ref{thm:chap2-sigma-line} to the point $x p_\delta p$ and obtain
\begin{align*}
    & d^2(p_{\delta} ,x) \\ 
    \ge&  d^2(p_{\delta}, p) - 2 \llangle \expinv{p}{p_\delta}, \expinv{p}{x} \rrangle + \sigma(\ovka,\frac{\pi}{2 \sqrt{\ovka}}) d^2(p,x).
\end{align*}
Since $\expinv{p}{p_\delta} = \delta U(0)$  is orthogonal to $\expinv{p}{x}$, and 
\begin{align*}
    \sigma(\ovka,\frac{\pi}{2 \sqrt{\ovka}}) = \frac{\pi}{2 \sqrt{\ovka}} \coth(\frac{\pi}{2}) = 0
\end{align*}
we have
\begin{align*}
    d^2(p_{\delta} ,x) \ge d^2(p_{\delta}, p),
\end{align*}
which indicates that $p$ is the projection of $p_\delta$ onto $\K$. The analysis for $q_{\delta}$ follows from the same procedure.

\medskip
\noindent{\em Step 2.} 
Next, we study the distance between $p_\delta$ and $q_\delta$ by defining $L(t) = d(p_t,q_t)$. Since $L(t)$ is the length of the variation curve of $\bfH(s,t)$, we use the first variation formula~(Theorem~\ref{thm:chap2-variation-first}) and the second variation formula~(Theorem~\ref{thm:chap2-variation-second}) to get
\begin{align*}
    L^\prime(0) & =\llangle U(b), \xi(b) \rrangle -  \llangle U(a), \xi(a) \rrangle = 0\\
    L^{\prime\prime}(0) & = \int_0^1 |\nabla_\gamma U  |^2 - R(U,\dot\xi,U,\dot\xi) ds = \int_0^1 - R(U,\dot\xi,U,\dot\xi) ds.
\end{align*}
Because the sectional curvature lies in $[0,\ovka]$, we found $L^{\prime\prime}(0)<0$, indicating that $L(0)$ is a local maximum. As a result, we can take a sufficiently small $0<\delta_0 \le \frac{\pi}{4\sqrt{\ovka}}$ such that 
\begin{align*}
   d(p_{\delta}, q_{\delta}) = L(\delta) \le L(0) = d(p,q), \quad \forall \delta \le \delta_0.
\end{align*}

Combining the results of Step 1 and Step 2, we have
\begin{align*}
    d(p_{\delta}, q_{\delta}) \le d(p,q) = d(\proj_\K(p_\delta), \proj_\K(q_\delta)), \quad \forall \delta \le \delta_0
\end{align*}
proving the the non-expansiveness of the projection map.  $\hfill \square$

The non-contractiveness of the Riemannian projection map in the manifold with positive curvature leads to a more complex analysis of the regret of the Riemannian Online Gradient Descent algorithm on non-Hadamard manifolds. In the Hadamard case, the analysis relies heavily on the contraction property, which helps control the projection error as shown in~\eqref{eq:chap3-proj-error-hada}
\[
    \sum_{t=1}^{T} \frac{1}{2\eta_t} \big(d^2(x_{t+1}, x^*) - d^2(\tilde{x}_{t+1}, x^*)\big) \le 0.
\]
However, in non-Hadamard cases, where the contraction property does not hold, handling the projection error becomes crucial. To address the projection error, we introduce the following assumption and a general result concerning the Riemannian projection map.
\begin{assumption}\label{asm:chap3-bound-positive}
  The diameter $D$ of the gsc-convex subset $\K$ is (strictly) less than $\frac{1}{2} \bfD(\ovka) = \frac{\pi}{2\sqrt{\ovka}}$.
\end{assumption}
From Theorem~\ref{thm:chap2-conjugate}, the above assumption ensures the uni-gsc-convexity of $\K$. Furthermore, this assumption implies the uniqueness of the projection within a neighborhood of $\K$.

\begin{lemma}[{\citealp{bridson2013metric}}]\label{lemma:chap2-non-hada-proj}
    Suppose that $\M$ is a Riemannian manifold with sectional curvature less than $\ovka>0$. Let $\K$ be a gsc-convex subset of $\M$. For any point $x\in\M$, If $d(y,\K): = \inf_{x\in\K}d(x,y) \le \bfD(\ovka)/2$, then there exists a unique point $\proj_{\K}(y) \in \K$ such that
\begin{itemize}
    \item [(i)] $d(y, \proj_{\K}(x)) = d(y, \K) = \inf_{x\in\K}d(x,y)$;
    \item [(ii)] $\llangle \expinv{\proj_\K(y)}{y} , \expinv{\proj_\K(y)}{x} \rrangle \le 0, \quad \forall x \in \K.$
\end{itemize}
\end{lemma}

The following theorem establishes the near-contractiveness of the Riemannian projection map and provides a bound on the projection error. For simplicity, we denote 
\begin{align}\label{eq:chap3-tilsigma}
    \tilsigma(\ovka,D) &= 
    \begin{cases}
      0, &  \quad \frac{\pi}{2\sqrt{\ovka}} < D \le \frac{\pi}{\sqrt{\ovka}} \text{ or } \ovka \le 0 \\
      -\sqrt{\ovka}D \cot(\sqrt{\ovka}D), &\quad D \le \frac{\pi}{2\sqrt{\ovka}} \text{ and } \ovka > 0
  \end{cases} \nonumber \\
  &= \max\{ 0 , \sigma(\ovka,D) \}. 
\end{align}

\begin{theorem}\label{thm:chap3-proj-error}
  Suppose Assumptions~\ref{asm:chap3-non-hadamard} and~\ref{asm:chap3-bound-positive} hold, and assume that the iteration proceeds as follows with $ \| \eta_t g_t \| \le D$,
  \begin{align*}
      \begin{cases}
          \tilde{x}_{t+1} = \exp_{x_t}(\eta_t g_t); \\
          x_{t+1} = \proj_\K(\tilde{x}_{t+1}).
      \end{cases}
  \end{align*}
  Then it holds that
  \begin{align*}
      d^2(x_{t+1}, x^*) - d^2(\tilde{x}_{t+1}, x^*) \le \tilsigma(\ovka, 2D) \eta_t^2 \| g_t \|^2.
  \end{align*}
  Consequently, 
  \begin{align*}
      \sum_{t=1}^{T} \frac{1}{2\eta_t} \big(d^2(x_{t+1}, x^*) - d^2(\tilde{x}_{t+1}, x^*)\big) \le \frac{1}{2}\tilsigma(\ovka, 2D) \sum_{t=1}^{T} \eta_t \| g_t \|^2.
  \end{align*}
\end{theorem}

\begin{proof}
  Since $d(\tilde x_{t+1},x_t) \le \|\eta_t g_t\|\le D \le \frac{\pi}{2\sqrt{\ovka}}$, $x_{t+1} = \proj_\K(\tilde{x}_{t+1}) \in \K$ is well-defined,  we have
  \begin{align}
      d(x_{t+1},x^*) \le D < \frac{\pi}{2\sqrt{\ovka}}.
  \end{align}
  Also, we have
  \begin{align}
      d(\tilde{x}_{t+1},x_{t+1}) = \|\eta_t g_t\| \le D <  \frac{\pi}{2\sqrt{\ovka}}.
  \end{align}
  According to Theorem~\ref{thm:chap2-conjugate}, there exists a unique geodesic $\gamma$ connecting $x_{t+1}$ and $\tilde{x}_{t+1}$. For any point $y\in \gamma$, we can find
  \begin{align*}
      d(x^*,y) & \le d(x^*, x_{t+1}) +  d(x_{t+1},y)\\
               & \le d(x^*, x_{t+1}) +  d(x_{t+1},\tilde{x}_{t+1})\\
               & \le 2D < \frac{D}{\sqrt{\ovka}}.
  \end{align*}
  Therefore, we can apply Theorem~\ref{thm:chap2-sigma-line} to the points $x^* x_{t+1} \tilde{x}_{t+1}$ and get 
  \begin{align*}
      d^2(x^*, \tilde{x}_{t+1}) \ge & d^2(x^*, x_{t+1}) - 2 \llangle \expinv{x_{t+1}}{x^*}, \expinv{x_{t+1}}{\tilde{x}_{t+1}} \rrangle \\
                                    & + \sigma(\ovka, 2D) \eta_t^2 \| g_t \|^2.
  \end{align*}
  Lemma \ref{lemma:chap2-non-hada-proj} yields
  \begin{align*}
    & \llangle \expinv{x_{t+1}}{x^*}, \expinv{x_{t+1}}{\tilde{x}_{t+1}} \rrangle \\ 
    = & \llangle \expinv{\proj_\K(\tilde{x}_{t+1})}{x^*}  , \expinv{\proj_\K(\tilde{x}_{t+1})}{\tilde{x}_{t+1}} \rrangle \le 0. 
  \end{align*}
  Hence,
    \begin{align*}
      d^2(x^*, x_{t+1}) - d^2(x^*, \tilde{x}_{t+1}) &\le -\sigma(\ovka, 2D) \eta_t^2 \| g_t \|^2  \\ 
                                                    &\le\tilsigma(\ovka, 2D) \eta_t^2 \| g_t \|^2.
    \end{align*}
  Dividing both sides by $2\eta_t$ and summing over $t$ we have 
  \begin{align*}
      \sum_{t=1}^{T} \frac{1}{2\eta_t} \big(d^2(x_{t+1}, x^*) - d^2(\tilde{x}_{t+1}, x^*)\big) \le \frac{1}{2}\tilsigma(\ovka, 2D) \sum_{t=1}^{T} \eta_t \| g_t \|^2.
  \end{align*}
  Then we complete the proof. 
\end{proof}

\section{Regret vs. Curvature on General Manifolds}
From Theorem~\ref{thm:chap3-proj-error}, we know that the projection error in the R-OGD is controlled as long as the step size $\eta_t$ is small enough to satisfy $\eta_t \| \nabla\bff_t(x_t) \| \le D < \frac{\pi}{2\sqrt{\ovka}}$. For gsc-convex loss functions, the chosen step size of R-OGD on Hadamard manifolds naturally satisfies $\| \eta_t \nabla\bff_t(x_t)\| \le D$ as
\[
  \| \eta_t \nabla \bff(x_t) \| \le \frac{D}{G\sqrt{\zeta(\unka, D) t}} G \le D.
\]
Additionally, with this step size, the projection error is controlled by $\sum_{t=1}^T \eta_t \|g_t\|^2 = \mathcal{O}\left(\sqrt{T}\right)$. As a result, we successfully establish the regret bound for the R-OGD algorithm on general manifolds, as stated in Theorem~\ref{thm:chap3-regsc-cvx-general}.
\begin{theorem}\label{thm:chap3-regsc-cvx-general}
  Suppose that Assumptions~\ref{asm:chap3-fea-sol},~\ref{asm:chap3-bdd},~\ref{asm:chap3-cvx},~\ref{asm:chap3-non-hadamard}, and~\ref{asm:chap3-bound-positive} hold. Then the R-OGD algorithm with step size $\eta_t = \frac{D}{G\sqrt{\zeta(\unka,D)t}} $ guarantees the following regret bound for all $T\ge 1$
  \[  \Reg\left(T\right) \le  \frac{1}{2} DG \left(3\sqrt{\zeta\left(\unka,D\right)} + \tilsigma(\ovka,2D) \right) \sqrt{T}.\]
\end{theorem}

On the other hand, for strongly gsc-convex loss functions, the step size $\eta_t = \frac{1}{\mu t}$ does not naturally satisfy the condition $\eta_t \| \nabla\bff_t(x_t) \| \le D $. To address the issue, we can set a sufficiently large constant $c_0$ for the step size $\eta_t$, and choose $\eta_t = \frac{1}{\mu\left(t+c_0\right)}$ to ensure that $\left\| \eta_t \nabla \bff_t \left(x_t\right) \right\|$ is sufficiently small. With this choice, Theorem~\ref{thm:chap3-regsc-scvx-general} guarantees that the R-OGD algorithm achieves no-regret performance for strongly gsc-convex loss functions.

\begin{theorem}\label{thm:chap3-regsc-scvx-general}
  Suppose that Assumptions~\ref{asm:chap3-fea-sol},~\ref{asm:chap3-bdd},~\ref{asm:chap3-cvx},~\ref{asm:chap3-non-hadamard}, and~\ref{asm:chap3-bound-positive} hold. Then the R-OGD algorithm with step size $ \eta_t = \frac{1}{\mu \left(t+c_0\right)}$ with $c_0 \ge \frac{G}{\mu D}$ guarantees the following regret bound for all $T\ge 1$
  \[ \Reg\left(T\right) \le \frac{D^2\mu c_0}{2} + \frac{1}{2\mu} \left(\zeta (\unka , D) + \tilsigma(\ovka,2D)\right) G^2\left(1+\log\left(T+c_0\right)\right). \]
\end{theorem}
\begin{remark}
  Theorems~\ref{thm:chap3-regsc-cvx-general} and~\ref{thm:chap3-regsc-scvx-general} extend the regret analysis of the R-OGD algorithm to general manifolds with both negative and positive curvature. Similar to the Hadamard case, the regret bounds of the R-OGD algorithm are $$\mathcal{O}\left( \big( \sqrt{\zeta\left(\unka,D\right)} + \tilsigma(\ovka, 2D) \big)\sqrt{T}\right) $$ for gsc-convex loss functions and $$
  \mathcal{O}\left( \left( \zeta(\unka,D) + \tilsigma(\ovka, 2D) \right) \log T\right)
  $$ for strongly gsc-convex loss functions. The results shows that the R-OGD algorithm remains no-regret over general manifolds.
  
  The additional term $\tilsigma(\ovka, 2D)$ highlights the effect of positive curvature on the regret bounds of the R-OGD algorithm. Since $\tilsigma(\ovka, 2D)$ increases monotonically with the upper curvature bound $\ovka$, the regret bound on general manifolds is higher than that on Hadamard manifolds. Similar to the effect of the lower bound $\unka$, a higher value of $\ovka > 0$ indicates a more complex manifold structure, resulting in a worse regret bound. Notably, when $\ovka \le 0$, we have $\tilsigma(\ovka, 2D) = 0$, which shows that the regret bound of the R-OGD algorithm on non-Hadamard manifolds matches the regret bounds in Hadamard and Euclidean cases.
  
  Additionally, the term $\tilsigma(\ovka, 2D)$ diverges to infinity as the diameter $D$ approaches $\frac{\pi}{2\sqrt{\ovka}}$. This implies that to ensure a finite regret bound, the diameter $D$ of the gsc-convex subset $\K$ must be strictly less than $\frac{\pi}{2\sqrt{\ovka}}$. The dependence of the diameter $D$ on the curvature upper bound $\ovka$ underscores the significant differences in the regret analysis of Riemannian online algorithms between Hadamard and non-Hadamard manifolds.
\end{remark}

\subsection{Proof of Theorems~\ref{thm:chap3-regsc-cvx-general} and \ref{thm:chap3-regsc-scvx-general}}
First, we prove the following two lemmas, which provide an analysis of the regret bound for (stochastic) online gradient descent in a more general setting. We then simplify the conditions to those described in Theorems~\ref{thm:chap3-regsc-cvx-general} and \ref{thm:chap3-regsc-scvx-general}. While this approach might seem a bit redundant, it will be beneficial for the proofs in the following chapters.

\begin{lemma}\label{lemma:chap3-edgsc-cvx}
Consider a sequence of loss functions $\{\bff_t\}_{t\in[T]}$ and the following iterative update rule:
\begin{align}\label{eq: update rule positive}
    x_{t+1} = \opH \left(\proj_\K \left(\exp_{x_t} \left(-\eta_t h_t\right)\right)\right),
\end{align}
for which the following conditions hold. 
\begin{itemize}
    \item[(i)] $\M$ is a Riemannian manifold with sectional curvature bounded in the interval $[\unka, \ovka]$; $\K$ is a uni-gsc-convex subset of $\M$ with diameter less $D$ than $ \frac{1}{2} \bfD(\ovka)$ as defined in~\eqref{eq:chap2-dk}; and $\mathcal S$ is a subset of $\K$.
    \item[(ii)] There exists a constant $\lambda_1$ such that for any $x, y \in \K$, the loss functions $\bff_t$ satisfy
    \begin{align}\label{eq:sub convex}
        \bff_t(y) - \bff_t(x) - \llangle \nabla \bff_t(x), \expinv{x}{y} \rrangle \ge - \lambda_1. 
    \end{align}
    \item[(iii)] The random vector $h_t$ satisfies $\E[h_t | x_t] = \nabla \bff_t(x_t)$ and $\|h_t\| \le \tilde G$.
    \item[(iv)] The step size $\eta_t$ satisfies $\| \eta_t h_t \| \le D$.
    \item[(v)] The mapping $\proj_{\K}$ is the projection operator onto $\K$.
    \item[(vi)] There exists a constant $\lambda_2$ such that the mapping $\opH: \K \rightarrow \mathcal S$ satisfies
    \begin{align}\label{eq: shrink}
        d^2(\opH(x), y) \le d^2(x, y) + \lambda_2, \quad \forall x \in \K, \forall y \in \mathcal S.
    \end{align}
\end{itemize}
Then for the iterative sequence defined in~\eqref{eq: update rule positive}, we have
\begin{align*}
   \sum_{t=1}^{T} \mathbb E\left[\bff_t(x_t)\right] - \min_{x\in\mathcal S}  \sum_{t=1}^T\bff_t(x) \le & \sum_{i=1}^T \frac{1}{2} \left(\zeta\left(\unka,D\right)+\tilsigma\left(\ovka,2D\right)\right) \eta_t \tilde G^2  \\
   & + \frac{D^2}{2\eta_T} + \lambda_1 T + \lambda_2 T .
\end{align*}
\end{lemma}
\begin{proof}
Let $x^* = \arg\min _{ x \in \mathcal S } \sum_{t=1}^{T}\bff_t\left(x\right) $. From~\eqref{eq:sub convex}, we have
		    \begin{align*}
		        \bff_t\left(x_t\right)-\bff_t\left(x^*\right) &\le \llangle -  \nabla \bff_t\left(x_t\right) , \expinv{x_t}{x^*} \rrangle + \lambda_1 \\
		                          &=   \llangle -\mathbb E\left[h_t|x_t\right], \expinv{x_t}{x^*}  \rrangle +\lambda_1 \\
		                          &=    \mathbb E\left[\llangle -h_t, \expinv{x_t}{x^*}  \rrangle |x_t\right] +\lambda_1.
		    \end{align*}
		    Taking the expectation on both sides, we have
		    \begin{align*}
		        \mathbb E\left[\bff_t\left(x_t\right)-\bff_t\left(x^*\right)\right] & \le \mathbb E\left[\llangle -h_t, \expinv{x_t}{x^*} \rrangle\right] +\lambda_1.
		    \end{align*}
        From the Theorem~\ref{thm:chap2-zhang}, we have
		    \begin{align*}
		      \nonumber \mathbb E\left[\bff_t\left(x_t\right)-\bff_t\left(x^*\right)\right]  &\le \mathbb E\left[\frac{1}{2\eta_t}\left(d^2\left(x_t,x^*\right) - d^2\left(\exp_{x_t} \left(- \eta_t h_t\right), x^*\right)\right) \right]  \\ & \quad + \mathbb E \left[ \frac{1}{2} \zeta\left(\unka,d\left(x_t,x^*\right)\right) \eta_t\|  h_t \|^2\right] + \lambda_1.
		    \end{align*}
        Taking $\tilde x_{t+1} =\exp_{x_t} \left(- \eta_t h_t\right)$, we rewrite the above inequality as
        \begin{align*}
		          & \mathbb E\left[\bff_t\left(x_t\right)-\bff_t\left(x^*\right)\right] \\
          \le & \mathbb E\left[\frac{1}{2\eta_t}\left(d^2\left(x_t,x^*\right) - d^2\left(x_{t+1}, x^*\right)\right) \right] \\
              & + \mathbb E\left[\frac{1}{2\eta_t}\left(d^2\left( \proj_{\K}\left(\tilde x_{t+1}\right),x^*\right) - d^2\left(\tilde x_{t+1}, x^*\right)\right) \right]  \\
              & + \mathbb E\left[\frac{1}{2\eta_t}\left(d^2\left(\opH\left(\proj_{\K}\left(\tilde x_{t+1}\right)\right) ,x^*\right) - d^2\left(\proj_{\K}\left(\tilde x_{t+1}\right), x^*\right)\right) \right] \\ 
              & + \mathbb E \left[ \frac{1}{2} \zeta\left(\unka,d\left(x_t,x^*\right)\right) \eta_t\|  h_t \|^2\right] + \lambda_1.
		    \end{align*}
        Putting~\eqref{eq: shrink} into the above inequality, we have
        \begin{align*}
		          & \mathbb E\left[\bff_t\left(x_t\right)-\bff_t\left(x^*\right)\right]  \\
          \le & \mathbb E\left[\frac{1}{2\eta_t}\left(d^2\left(x_t,x^*\right) - d^2\left(x_{t+1}, x^*\right)\right) \right] \\
              &  + \mathbb E\left[\frac{1}{2\eta_t}\left(d^2\left( \proj_{\K}\left(\tilde x_{t+1}\right),x^*\right) - d^2\left(\tilde x_{t+1}, x^*\right)\right) \right]  \\
              & + \mathbb E \left[ \frac{1}{2} \zeta\left(\unka,d\left(x_t,x^*\right)\right) \eta_t\|  h_t \|^2\right] + \lambda_1 + \lambda_2.
		    \end{align*}
        Given that $\mathbb E\left[\|h_t\|\right] \le \tilde G$ and $d\left(x_t,x^*\right) \le D$, we have
        \begin{align}\label{eq: egd single}
		      \nonumber     & \mathbb E\left[\bff_t\left(x_t\right)-\bff_t\left(x^*\right)\right]  \\
          \nonumber \le & \mathbb E\left[\frac{1}{2\eta_t}\left(d^2\left(x_t,x^*\right) - d^2\left(x_{t+1}, x^*\right)\right) \right] \\
          \nonumber     & + \mathbb E\left[\frac{1}{2\eta_t}\left(d^2\left( \proj_{\K}(\tilde x_{t+1}),x^*\right) - d^2(\tilde x_{t+1}, x^*)\right) \right]  \\
                        & + \frac{1}{2} \zeta\left(\unka,D\right) \eta_t \tilde G^2 + \lambda_1 + \lambda_2.
		  \end{align}
        Summing up the inequality~\eqref{eq: egd single} from $t=1$ to $T$, we have
         \begin{align}\label{eq: egd sum}
		        \nonumber     & \sum_{t=1}^{T} \mathbb E\left[\bff_t\left(x_t\right)-\bff_t\left(x^*\right)\right] \\
            \nonumber \le & \sum_{t=1}^{T} \mathbb E\left[\frac{1}{2\eta}\left(d^2\left(x_t,x^*\right) - d^2\left(x_{t+1} , x^*\right)\right) \right]\\ 
            \nonumber     & + \sum_{t=1}^{T}\mathbb E\left[\frac{1}{2\eta_t}\left(d^2\left( \proj_{\K}(\tilde x_{t+1}),x^*\right) - d^2(\tilde x_{t+1}, x^*)\right) \right] \\
            \nonumber     & + \sum_{i=1}^T\frac{1}{2} \zeta\left(\unka,D\right) \eta_t \tilde G^2  + \lambda_1 T +  \lambda_2 T \\
            \nonumber \le & \frac{D^2}{2\eta_T} +  \sum_{i=1}^T \frac{1}{2} \zeta\left(\unka,D\right) \eta_t \tilde G^2  + \lambda_1 T + \lambda_2 T \\
                &  + \sum_{t=1}^{T}\mathbb E\left[\frac{1}{2\eta_t}\left(d^2\left( \proj_{\K} \left(\tilde x_{t+1}\right),x^*\right) - d^2(\tilde x_{t+1}), x^*)\right) \right].
 	      \end{align}
        Due to the fact that $\|h_t\| \le \tilde G$, by Theorem~\ref{thm:chap3-proj-error}, we have
        \begin{align}\label{eq: projection error convex}
        \nonumber     & \sum_{t=1}^{T} \frac{1}{2\eta_t} \Bigg(d^2\left(\proj_\K(\tilde x_{t+1} ,x^*\right) - d^2(\tilde x_{t+1} , x^*)  \Bigg) \\ 
        \nonumber \le &\tilsigma\left(\ovka,2D\right) \sum_{t=1}^T \frac{1}{2} \eta_t \|h_t\|^2\\
                  \le &\frac{1}{2} \tilsigma\left(\ovka,2D\right) \tilde G^2 \sum_{t=1}^T  \eta_t .
        \end{align}
        Combining~\eqref{eq: egd sum} and~\eqref{eq: projection error convex}, we have
        \begin{align*}
		       \sum_{t=1}^{T} \mathbb E\left[\bff_t\left(x_t\right)-\bff_t\left(x^*\right)\right] & \le \sum_{i=1}^T \frac{1}{2} \left(\zeta\left(\unka,D\right)+\tilsigma\left(\ovka,2D\right)\right) \eta_t \tilde G^2  \\ 
            & +  \frac{D^2}{2\eta_T} +  \lambda_1 T + \lambda_2 T .
 	      \end{align*}
        Then we complete the proof.
\end{proof}

\begin{lemma}\label{lemma:chap3-egd-scvx}
For the loss functions $\{\bff_t\}_{t\in [T]}$, consider the following iterative sequence:
\begin{align}\label{eq: update rule positive strong}
    x_{t+1} = \opH\left(\proj_\K \left(\exp_{x_t} (-\eta_t h_t)\right)\right).
\end{align}
Let the notations in (\ref{eq: update rule positive strong}) satisfy the conditions in Lemma~\ref{lemma:chap3-edgsc-cvx}. Let the functions $\bff_t$ satisfy the following condition 
\[
    \bff_t(y) - \bff_t(x) - \llangle \nabla \bff_t(x), \expinv{x}{y} \rrangle - \frac{\mu}{2} d^2(x, y) \ge -\lambda_3, \quad \forall x, y \in \K.
\]
Given a constant $\nu \geq 1$ and $c_0 \geq \frac{\nu \tilde G}{\mu D}$, set the step size as $\eta_t = \frac{\nu}{\mu(t+c_0)}$. Then, it holds
\begin{align*}
         & \E\left[ \sum_{t=1}^T \bff_t(x_t) \right] - \min_{x \in \mathcal{S}} \sum_{t=1}^T \bff_t(x) \\
    \leq & \frac{D^2\mu c_0}{2} + \lambda_3 T + \lambda_2 T \\
         & + \frac{1}{2\mu} \left(\zeta\left(\unka, D\right) + S\left(\ovka, 2D\right)\right) \nu \tilde G^2 \left(1+\log\left(T+c_0\right)\right).
\end{align*}
\end{lemma}

\begin{proof}
  Similar to the proof of Lemma~\ref{lemma:chap3-edgsc-cvx}, we have     
  \begin{align*}
      \mathbb E\left[\bff_t (x_t)-\bff_t(x^*)\right] & \le \mathbb E\left[ \llangle -h_t, \expinv{x_t}{x^*}  \rrangle - \frac{\mu}{2} d^2\left(x_t,x^*\right)\right] +\lambda_3.
  \end{align*}
  Also denote $\tilde{x}_{t+1} = \exp_{x_t} \left(-\eta_t h_t \right)$, by Theorem~\ref{thm:chap2-zhang}, we have
  \begin{align}\label{eq: positive 2}
  \nonumber \llangle -\eta_t h_t , \expinv{x_t}{x^*} \rrangle \le & \frac{1}{2}\left(d^2 (x_t,x^*) - d^2(\tilde{x}_{t+1} , x^*)\right) \\ 
                                                                  & + \frac{1}{2} \zeta\left(\unka,d\left(x_t,x^*\right)\right)  \| \eta_t h_t\|^2.
  \end{align}
Thus, we have
\begin{align}\label{eq: convex to sum positive} 
    \nonumber     & \mathbb E\left[\bff_t(x_t)-\bff_t(x^*)\right] \\
    \nonumber \le & \frac{1}{2\eta_t}\left(d^2(x_t,x^*) - d^2\left(\tilde x_{t+1} , x^*\right)\right) + \frac{1}{2} \zeta\left(\unka,d(x_t,x^*)\right) \eta_t \| h_t \|^2 \\
    \nonumber     & + \frac{1}{2\eta_t}\left( d^2(\proj_\K(\tilde x_{t+1}),x^*) - d^2(\tilde x_{t+1} , x^*)\right) \\
                  &  + \frac{1}{2} \zeta\left(\unka,d\left(x_t,x^*\right)\right) \eta_t \tilde G^2 - \frac{\mu}{2} d^2\left(x_t,x^*\right) + \lambda_3 + \lambda_2.
\end{align}
Summing up the inequality~\eqref{eq: convex to sum positive} from $t=1$ to $T$, we have
\begin{align*}
      & \E\left[ \sum_{i=1}^T \bff_t(x_t)\right] -  \min_{x\in \mathcal S} \sum_{i=1}^T \bff_t\left(x\right) \\
  \le & \sum_{t=1}^{T} \left(d^2\left(x_t,x^*\right) \frac{1}{2\eta_t} - \frac{1}{2\eta_{t-1}}- \frac{\mu}{2}\right)  \\
      & + \sum_{t=1}^{T}  \frac{1}{2} \zeta\left(\unka,d\left(x_t,x^*\right)\right) \tilde G^2\eta_t  + \lambda_3 T + \lambda_2 T \\
      & +\sum_{t=1}^{T}  \frac{1}{2\eta_t}\left(d^2\left(\proj_\K\left(\tilde x_{t+1}\right),x^*\right) - d^2\left(\tilde x_{t+1} , x^*\right)\right) \\
  \le & \sum_{t=1}^{T} d^2\left(x_t,x^*\right) \left(\frac{1}{2\eta_t} - \frac{1}{2\eta_{t-1}}- \frac{\mu}{2}\right)+ \frac{1}{2}\zeta\left(\unka , D\right) \tilde G^2\sum_{t=1}^{T}  \eta_t  \\
      & + \sum_{t=1}^{T} \frac{1}{2\eta_t}\left(d^2\left(\proj_\K \left(\tilde x_{t+1}\right),x^*\right) - d^2\left(\tilde x_{t+1} , x^*\right)\right)  + \lambda_3 T + \lambda_2 T.
\end{align*}
Applying Theoerm~\ref{thm:chap3-proj-error}, we have
\begin{align*}
      & \sum_{t=1}^{T} \frac{1}{2\eta_t}\left(d^2\left(\proj_\K\left(\tilde x_{t+1}\right),x^*\right) - d^2\left(\tilde x_{t+1} , x^*\right)\right) \\ 
  \le & \tilsigma\left(\ovka,2D\right) \sum_{t=1}^T \frac{1}{2} \eta_t \|h_t\|^2\\
  \le & \frac{1}{2} \tilsigma\left(\ovka,2D\right) \tilde G^2 \sum_{t=1}^T  \eta_t.
\end{align*}
Thus we have
\begin{align*}
      & \E\left[ \sum_{i=1}^T \bff_t(x_t)\right] -  \min_{x\in \mathcal S} \sum_{i=1}^T \bff_t(x) \\
  \le & \sum_{t=1}^{T} \left(d^2(x_t,x^*) \left(\frac{1}{2\eta_t} - \frac{1}{2\eta_{t-1}}- \frac{\mu}{2}\right) \right) \\
      & + \frac{1}{2\mu} \left(\zeta(\unka , D) + \tilsigma(\ovka, 2D)\right) \tilde G^2\sum_{t=1}^{T}  \eta_t + \lambda_3 T + \lambda_2 T.
\end{align*}
We have completed the proof.
\end{proof}

\noindent {\it Proof of Theorem~\ref{thm:chap3-regsc-cvx-general}.} In the gsc-convex case, the iterations of R-OGD correspond to the update rule in Equation~\eqref{eq: update rule positive} with the following parameters
\[
\mathcal{S} = \K, \quad \tilde{G} = G, \quad h_t = \nabla \bff_t(x_t), \quad \opH = \mathrm{Id}, \quad \lambda_1 = \lambda_2 = 0.
\]
Thus, by directly applying Lemma~\ref{lemma:chap3-edgsc-cvx}, we have
\begin{align*}
  \Reg(T) & \le \sum_{i=1}^T \frac{1}{2} \Big(\zeta\left(\unka,D\right)+\tilsigma\left(\ovka,2D\right)\Big) \eta_t G^2 + \frac{D^2}{2\eta_T}.
\end{align*}
Setting $\eta_t = \frac{D}{G\sqrt{\zeta(\unka,D)t}}$, we have
        \begin{align*}
             \Reg(T) & \le \frac{3}{2} D\tilde G \sqrt{\zeta\left(\unka,D\right)T} + \frac{D\tilde G \tilsigma\left(\ovka,2D\right) }{2} \sqrt{T},
        \end{align*}
which completes the proof of Theorem~\ref{thm:chap3-regsc-cvx-general}.

\medskip

\noindent {\it Proof of Theorem~\ref{thm:chap3-regsc-scvx-general}.} In the strongly gsc-convex case, the iterations of R-OGD correspond to the update rule in Equation~\eqref{eq: update rule positive strong} with the following parameters
\[
\mathcal{S} = \K, \quad \tilde{G} = G, \quad h_t = \nabla \bff_t(x_t), \quad \opH = \mathrm{Id}, \quad \lambda_3 = \lambda_2 = 0.
\]
Thus, by directly applying Lemma~\ref{lemma:chap3-egd-scvx}, we have
\begin{align*}
  \Reg(T) \le & \sum_{t=1}^{T} \left(d^2(x_t,x^*) \left(\frac{1}{2\eta_t} - \frac{1}{2\eta_{t-1}}- \frac{\mu}{2}\right) \right) \\ 
              & + \frac{1}{2\mu} \Big(\zeta(\unka , D) + \tilsigma(\ovka, 2D)\Big) G^2\sum_{t=1}^{T}  \eta_t.
\end{align*}
Setting $\eta_t = \frac{\nu}{\mu(t+c_0)}$, we have
\[ \Reg (T) \le   \frac{D^2\mu c_0}{2} + \frac{1}{2\mu} \Big(\zeta\left(\unka , D\right) + \tilsigma(\ovka, 2D)\Big) G^2\left(1+\log\left(T+c_0\right)\right) ,\]
which completes the proof of Theorem~\ref{thm:chap3-regsc-scvx-general}.

\section{Dynamic Regret}
In this section, we analyze the dynamic regret of the R-OGD algorithm, i.e., 
\begin{align*}
    \dregret(u_1, u_2, \dots, u_T) = \sum_{t=1}^T \bff_t(x_t) - \sum_{t=1}^T \bff_t(u_t), \quad u_t \in \K.
\end{align*}
The following theorem provides a dynamic regret bound for the R-OGD algorithm on general manifolds.

\begin{theorem}\label{thm:chap3-dynamic-regret}
  Suppose that Assumptions~\ref{asm:chap3-fea-sol},~\ref{asm:chap3-bdd},~\ref{asm:chap3-cvx},~\ref{asm:chap3-non-hadamard}, and~\ref{asm:chap3-bound-positive} hold. Then the R-OGD algorithm with fixed step size $\eta_t = \eta$ guarantees the following dynamic regret bound for all $T\ge 1$
  \begin{align*}
    \dregret(u_1, u_2, \dots, u_T) \le \frac{D^2+2DP_T}{2\eta} + \frac{1}{2} \left(\zeta(\unka,D) + \tilsigma(\ovka, 2D)\right) \eta G^2 T.
  \end{align*}
\end{theorem}
  \begin{proof}
    We follow the proof of Theorem~\ref{thm:chap3-regsc-cvx-general}, by starting from the geodesic convexity and applying Theorem~\ref{thm:chap2-zhang} in the geodesic triangle $\triangle(x_t, u_t, \tilde x_{t+1})$, we have
    \begin{align}\label{eq:chap3-dynamic-regret-1}
      \nonumber    & \bff_t(x_t) - \bff_t(u_t)\\ 
      \nonumber\le & \frac{1}{2\eta} \left(d^2(x_t, u_t) - d^2(\tilde x_{t+1}, u_t)\right) + \frac{1}{2} \zeta(\unka, D) \eta G^2 \\ 
      \nonumber  = & \frac{1}{2\eta} \left(d^2(x_t, u_t) - d^2(x_{t+1}, u_t)\right) \\
      \nonumber    & + \frac{1}{2\eta} \left(d^2(x_{t+1}, u_t) - d^2(\tilde x_{t+1}, u_t)\right) + \frac{1}{2} \zeta(\unka, D) \eta G^2 \\
      \nonumber\le & \frac{1}{2\eta} \left(d^2(x_t, u_t) - d^2(x_{t+1}, u_{t+1}) + 2D d(x_{t+1}, u_{t+1})\right) \\ 
          & + \frac{1}{2\eta} \left(d^2(x_{t+1}, u_t) - d^2(\tilde x_{t+1}, u_t)\right) + \frac{1}{2} \zeta(\unka, D) \eta G^2.
    \end{align}
    Summing up the inequality~\eqref{eq:chap3-dynamic-regret-1} from $t=1$ to $T$, we have
    \begin{align*}
          & \dregret(u_1, u_2, \dots, u_T) \\
      \le & \frac{1}{2\eta} ( d^2(x_T,u_T) + 2DP_T) \\ 
          & + \frac{1}{2\eta} \left(d^2(x_{t+1}, u_t) - d^2(\tilde x_{t+1}, u_t)\right) + \frac{1}{2} \zeta(\unka, D) \eta G^2.
    \end{align*}
    Applying Theorem~\ref{thm:chap3-proj-error} and $d(x_t, u_t) \le D$, we have
    \begin{align*}
      \dregret(u_1, u_2, \dots, u_T) \le \frac{D^2+2DP_T}{2\eta} + \frac{1}{2} \left(\zeta(\unka,D) + \tilsigma(\ovka, 2D)\right) \eta G^2 T,
    \end{align*}
    which completes the proof.
    \end{proof}
    \begin{remark}
        Theorem~\ref{thm:chap3-dynamic-regret} establishes that the R-OGD algorithm achieves a general dynamic regret bound of $$ O\left(\frac{P_T + 1}{\eta} + \eta T\right)
        $$
        where $P_T$ is the path length of the problem as per in Subsection~\ref{subsec:chap1-dynamic-reg}. From the bound, it is evident that the optimal step size is $$ \eta = O\left(\sqrt{\frac{1 + P_T}{T}}\right),
        $$
        which minimizes the trade-off between the terms $ \frac{P_T + 1}{\eta} $ and $ \eta T $.
        
        However, the optimal choice of $ \eta $ requires prior knowledge of $ P_T $, which is typically unknown to the learner in online learning settings. Without this knowledge, sub-optimal choice for $ \eta $, such as $ \eta = \calO\left(\frac{1}{\sqrt{T}}\right) $, is often adopted. However, the $\calO\left(\frac{1}{\sqrt{T}} \right)$ step size results in a dynamic regret bound of $ O\left((1 + P_T) \sqrt{T}\right) $, leaving a gap compared to the optimal regret bound.
        
        To improve the dynamic bound and address the issue of unknown $ P_T $, some adaptive framework has been proposed. We will discuss them in Chapters~\ref{chap:chap5} and~\ref{chap:chap6}.
    \end{remark}

\section{Bibliographical Remarks}

Theorems~\ref{thm:chap3-cvx-hada}, \ref{thm:chap-scvx-hada}, and~\ref{thm:chap3-hada-lower}, which establish the upper and lower regret bounds for the Riemannian Online Gradient Descent algorithm over Hadamard manifolds, are collected from~\cite{wang2021noregret}. Theorems~\ref{thm:chap3-regsc-cvx-general} and~\ref{thm:chap3-regsc-scvx-general}, which provide regret bounds for R-OGD over general Riemannian manifolds, are collected from~\cite{wang2023online}. Theorem~\ref{thm:chap3-dynamic-regret} for dynamic regret of R-OGD is 
taken from~\cite{hu2023minimizing}. These results extend corresponding works in Euclidean spaces~\citep{zinkevich2003online, hazan2007logarithmic}. The regret bounds remain of the same order with respect to the time horizon $T$, with additional correction terms related to sectional curvature, highlighting the influence of geometry on regret bounds.

The study of Riemannian Online Gradient Descent follows the tradition of Riemannian (offline) gradient descent, which dates back to~\cite{gabay1982minimizing} and \cite{udriste1994convex}, where asymptotic convergence rates were established. In~\cite{zhang2016first}, iteration complexity bounds for Riemannian gradient descent were derived. Since then, numerous works have focused on gradient-based methods over Riemannian manifolds and their stochastic variants, such as~\cite{zhang2016Riemannian,weber2017frank,zhou2019faster,ahn2020nesterov,weber2023riemannian}. In addition to Riemannian Online Gradient Descent, Riemannian online learning under full-information feedback was also studied in \cite{becigneul2018Riemannian}, which extends the Euclidean ADAGRAD and ADAM algorithms to product manifolds, and \cite{hu2024riemannian}, which developed  Riemannian projection-free online gradient descent algorithms. 

Some recent research focuses on Riemannian online optimization on structure-specific manifolds. For instance, \cite{wang2022riemannian} studies proximal-gradient methods for online nonsmooth problems on the Stiefel manifold, and \cite{canyakmaz2023multiplicative,vasconcelos2025quadratic} extends follow-the-regularized-leader and optimistic online mirror descent to the manifold of symmetric positive-definite matrices, respectively. In comparison, the Riemannian Online Gradient Descent in this section not relies on any particular geometry and can apply to general manifolds.

\chapter{Riemannian Bandit Online Gradient Descent}

This chapter continues to explore Riemannian online optimization in the bandit setting, where only the value of the loss function is observable. Specifically, we consider two scenarios: 
\begin{itemize}
\item[(i)] One-point bandit feedback, where the learner selects a single point $x_t$ and observes the corresponding loss function value $\bff_t(x_t)$; 
\item[(ii)] Two-point bandit feedback, where the learner selects two points $x_{t,1}$ and $x_{t,2}$ in each round and observes the loss function values $\bff_t(x_{t,1})$ and $\bff_t(x_{t,2})$.
\end{itemize}

Under both one-point and two-point bandit feedback, the strategy often involves randomness, leading to a focus on the expected regret $\mathbb{E}\left[\Reg(T)\right]$. For the one-point bandit feedback, the expected regret is defined as
\[
\mathbb{E}\left[\Reg(T)\right] = \mathbb{E}\left[\sum_{t=1}^{T} \bff_t(x_t)\right] - \min_{x \in \K} \sum_{t=1}^{T} \bff_t(x).
\]
For the two-point bandit feedback, the expected regret is defined as
\[
\mathbb{E}\left[\Reg(T)\right] = \mathbb{E}\left[\sum_{t=1}^{T} \frac{1}{2}\left(\bff_t(x_{t,1}) + \bff_t(x_{t,2})\right)\right] - \min_{x \in \K} \sum_{t=1}^{T} \bff_t(x).
\]
A methodology to solve the bandit Riemannian online optimization is the Riemannian Bandit Online Gradient Descent framework, which is proposed as follow.

\begin{mybox}{Riemannian Bandit Online Gradient Descent}
\textbf{Initialize:} Riemannian manifold $\mathcal{M}$, convex set $\K \subseteq \mathcal{M}$, starting point $y_0 \in \K$, step size $\eta$.  \\
\textbf{Notation:} Set $\mathbf{x_t} = x_t$ for one-point bandit feedback, and $\mathbf{x_t} = (x_{t,1}, x_{t,2})$ for two-point bandit feedback.

\medskip

For $t = 1, \dots, T$ DO
\begin{itemize}
    \item Randomly select $\mathbf{x_t}$ according to distribution $\pi_t$ centered around $y_t$;
    \item Play $\mathbf{x_t}$ and observe the corresponding loss values $\bff_t(\mathbf{x_t})$;
    \item Construct an unbiased gradient estimator $\bfg_t(y_t)$ such that $\mathbb{E}[\bfg_t(y_t)] = \nabla \bff_t(y_t)$ by $\bff(\mathbf{x_t})$;
    \item Update the estimate $y_{t+1}$ as follows:
    \begin{align*}
        & \tilde{y}_{t+1} = \exp_{y_t}(-\eta \bfg_t(y_t)), \\
        & y_{t+1} = \opH\left(\proj_{\K}(\tilde{y}_{t+1})\right),
    \end{align*}
    where $\proj_{\K}$ is the projection operator onto $\K$, and $\opH$ is a mapping from $\K$ to a subset $\mathcal{S} \subseteq \K$, ensuring that the sample points $\mathbf{x_{t+1}} \in \K$ remain feasible.
\end{itemize}
\end{mybox}

The key idea behind the Riemannian Bandit Online Gradient Descent framework is to construct an unbiased gradient estimator, i.e., $\bfg_t(y_t)$, for the loss function $\bff_t$ at the current estimate $y_t$, using the bandit information. This unbiased gradient estimator is then employed to update the estimate $y_{t+1}$ following the Riemannian Online Gradient Descent update rule. Subsequently, the updated estimate $y_{t+1}$ is projected back to the subset $\mathcal{S} \subseteq \K$ via the operator $\opH$, ensuring that the sample points $x_{t+1} \in \K$ remain feasible.

In the rest of the chapter, we will present the construction of unbiased gradient estimators in the one-point and two-point bandit feedback settings. Based on these estimators, we show the design of the Riemannian One-point Bandit (R-1-BAN) algorithm and the Riemannian Two-point Bandit (R-2-BAN) algorithm. We also provide the regret analysis for both algorithms. The regret bounds are summarized in Table~\ref{table:chap4-regret}.

\begin{table}[tbp]
  \centering
  \begin{tabular}{c|c|c}
      \toprule
       {Curvature}&  $[\unka,\ovka]$,  & $\{0\}$  \\
          {Range} &  {(Riemannian)} &  {(Flat)} \\
      \hline
       One-point, &  \multirow{2}*{$\calO\left({\left(\zeta^{\frac{1}{2}}+\tilsigma+n^2\iota + \rho\right)T^{\frac{3}{4}}}\right)$} &  \multirow{2}*{{$\calO\left( T^{\frac{3}{4}}\right)$}}  \\
       gsc-convex & &  \\
       \hline
        One-point,& \multirow{3}*{ $\calO\left({ (\zeta + \tilsigma + |\unka'|\iota+ \rho) \log T^\frac{1}{3} T^\frac{2}{3} }\right)$} &  \multirow{3}*{$\calO\left( \log T^\frac{1}{3} T^\frac{2}{3} \right)$}\\
        strongly & & \\
        gsc-convex & & \\
        \hline
        Two-point, & \multirow{2}*{$\calO\left(\left(\zeta^{\frac{1}{2}}+\tilsigma+\iota+ \rho\right)\sqrt{T}\right)$} & \multirow{2}*{$\calO\left(  \sqrt{T}\right)$ } \\
        gsc-convex & & \\
        \hline
        Two-point, & \multirow{3}*{$\calO\left( \left(\zeta+\tilsigma+\iota+ \rho\right) \log T \right)$} & \multirow{3}*{$\calO\left(\log T \right) $} \\
        strongly & & \\
        gsc-convex & & \\
      \bottomrule
     \end{tabular}
     \caption{Regret bounds for the Riemannian bandit methods and comparison with the Euclidean counterpart. Here, $T$ denotes the time horizon, and $n$, $D$, $\zeta$, $\tilsigma$, $\mathbf{S}$, $\mathbf{s}$ and $\rho$ are parameters related to the geometry features, as defined in Table~\ref{table:chap4-notation}.}
     \label{table:chap4-regret}
\end{table}

\begin{table}[t]
  \centering

  \begin{tabular}{@{}lll@{}}
  \toprule
  {Symbol} &  {Definition} & {Expression} \\ 
  \midrule
  $D$ & Diameter of $\K$ & -- \\ 
  $\unka'$ &  min($\unka$, 0) & $\unka' = \min\{0, \unka\}$ \\
  $\zeta$ & Constant related to $\unka$ & $\zeta = \sqrt{| \unka |} D\coth( \sqrt{| \unka |} D)$ \\
  $\tilsigma$ & Constant related to $\ovka$ & $\tilsigma = \max\{ 0, -\sqrt{\ovka}D\cot( 2\sqrt{\ovka} D) \}$ \\
  $\mathbf{s_l}$ & Constant related to $\unka$ & $\mathbf{s_l} = \max\{ \frac{\sinh(2\sqrt{-\unka}D)}{2\sqrt{|\unka|}D}, 1\}  $ \\
  $\mathbf{s_u}$ & Constant related to $\ovka$ & $\mathbf{s_u} = \min\{ \frac{\sin(2\sqrt{\ovka}D)}{2\sqrt{|\ovka|}D}, 1\}  $ \\
  \multirow{2}*{$\iota$} & Constant related to  & \multirow{2}*{$\iota = \mathbf{s_l}/\mathbf{s_u}$} \\
  & the curvature$\unka,\ovka$ & \\
  \multirow{2}*{$\rho$} & Constant related to  & \multirow{2}*{As per in~\eqref{eq:chap4-rho}} \\
  & the homogeneity of $\M$& \\
  \bottomrule
  \end{tabular}
    \caption{Symbol definitions in Table~\ref{table:chap4-regret}}
  \label{table:chap4-notation}
  \end{table}

We impose the following assumptions adapted from the Euclidean bandit setting and Riemannian optimization.

\begin{assumption}\label{asm:chap4-curvature-bound}
  The Riemannian manifold $\M$ is complete and simply connected. There exist constants $\unka \le \ovka$ such that the sectional curvature of $\M$ lies in $[\unka, \ovka]$.
  \end{assumption}

\begin{assumption}\label{asm:chap4-fea-sol}
	There exists   $x^* \in \K$ such that  $ x^* = \arg\min \sum_{t=1}^T \bff_t(x) $.
\end{assumption}

\begin{assumption}\label{asm:chap4-bdd}
	There exists an interior point $p$ in $\K$ such that $\K$ contains a geodesic ball centered at $p$ with radius $r$ and is contained within a geodesic ball centered at $p$ with radius $D \leq \bfD(\ovka)$, i.e.,
    \[ \mathcal B_r(p) \subset \K \subset \mathcal B_D(p). \]
\end{assumption}

\begin{assumption}\label{asm:chap4-cvx}
  The functions $\bff_t$ are gsc-convex and $G$-gsc-Lipschitz on $\K$, i.e., there exists   $G>0$ such that $\|\grad \bff_t(x)\| \leq G$ for all $t\in [T]$ and $x\in \K$. 
\end{assumption}

\begin{assumption}\label{asm:chap4-value-bound}
  The loss functions $\bff_t$ are bounded, i.e., there exists   $C>0$ such that $|\bff_t(x)| \leq C$ for all $t\in [T]$ and $x\in \K$. 
\end{assumption}

\section{Gradient Estimation over Manifolds}
In Euclidean spaces $\mathbb{R}^n$, let $\calB_\delta(x)$ denote the ball centered at $x$ with radius $\delta$, and $\calS_\delta(x)$ the corresponding sphere. We define the smoothed variant of loss function $\bff_t$ as follows
\[
\hat{\bff}^E_t(x) = \mathbb{E}_{v} \left[\bff_t(v)\right],
\]
where $v$ is sampled uniformly from $\calB_\delta(x)$. 

The gradient of the smoothed loss function can be expressed as~\citep{flaxman-2004-one-point}
\[
\nabla \hat{\bff}^E_t(x) = \frac{n}{\delta} \mathbb{E}_{u} \left[\bff_t(u) \frac{u-x}{\|u-x\|}\right]
\]
where $u$ is sampled uniformly from the sphere $\calS_\delta(x)$.
The result shows that the sample $$
\frac{n}{\delta} \bff_t(x) \frac{u-x}{\|u-x\|}
$$ provides an unbiased gradient estimator of the smoothed loss function, which is crucial for analysis of the regret bounds, since the smoothed variant $\hat{\bff}^E_t$ serves as an smooth approximation of the original loss function $\bff_t$. In light of this, prior works such as \cite{flaxman-2004-one-point, agarwal-2010-COLT} have established regret bounds for both one-point and two-point bandit feedback settings.

We extend the idea to define the smoothed loss function on Riemannian manifolds. Before presenting the formal definition, we introduce some necessary notations.
The geodesic ball centered at $x$ with radius $\delta$ is defined as
\[
\mathcal{B}_\delta(x) = \{y \in \mathcal{M} \mid d(x, y) \leq \delta\},
\]
and the corresponding geodesic sphere is
\[
\mathcal{S}_\delta(x) = \{y \in \mathcal{M} \mid d(x, y) = \delta\}.
\]
We denote the volume of the geodesic ball as
\[
\mathbf{V}_\delta(x) := \text{Vol}(\mathcal{B}_\delta(x)) = \int_{\mathcal{B}_\delta(x)} 1 \cdot \omega,
\]
where $\omega$ represents the volume element on $\mathcal{M}$.
Similarly, the surface area of the geodesic sphere is denoted as
\[
\mathbf{S}_\delta(x) := \text{Vol}(\mathcal{S}_\delta(x)) = \int_{\mathcal{S}_\delta(x)} 1 
 \cdot\omega_{\mathcal{S}_\delta(x)},
\]
where $\omega_{\mathcal{S}_\delta(x)}$ is the volume element induced by $\omega$. For brevity, we omit the formal definitions of the volume element $\omega$ and its induced element $\omega_{\mathcal{S}_\delta(x)}$ but refer interested readers to~\cite{chen1999lectures} for a detailed discussion.

Now we define the smoothed variant of the loss function $\bff_t$ on the Riemannian manifold $\mathcal{M}$ as
\begin{align*}
    \hat{\bff}_t(x) = \mathbb{E}_{v\in \calB_\delta(x)} \left[\bff_t(v)\right] = \frac{1}{\bfV_\delta(x)} \int_{\calB_\delta(x)} \bff_t(v) \omega.
\end{align*}
Interestingly, we obtain a result similar to that in Euclidean spaces. The sample
\[\frac{\bfS_\delta(x)}{\bfV_\delta(x)} \bff_t(u) \frac{\expinv{x}{u}}{\|\expinv{x}{u}\|}\]
with $v$ uniformly chosen from the sphere $\calS_\delta(x)$, provides an unbiased gradient estimator of the smoothed loss function $\hat{\bff}_t$. To derive this result, it is necessary to introduce the homogeneity for $\M$.

\begin{definition}[Isometry]
Let $ \phi : (\M, g) \to (\N, h) $ be a diffeomorphism between two complete Riemannian manifolds. If the condition 
\[
d(\phi(p), \phi(q)) = d(p, q)
\]
holds for all $ p, q \in \M $, then $ \phi $ is called an isometry from $ \M $ to $ \N $. When $ \N = \M $, $ \phi $ is referred to as an isometry on $ \M $.
\end{definition}

\begin{lemma}[\cite{lee2018introduction}]
  The isometry on the Riemannian manifold $\M$ preserves the length, angle, surface area, and volume element.
\end{lemma}

\begin{definition}[Homogeneous manifold]\label{def:chap4-homo}
Let $ (\M, g) $ be a Riemannian manifold. If, for any two points $ p, q \in \M $, there exists an isometry $ \phi : \M \to \M $ such that $ \phi(p) = q $, then $ \M $ is called a homogeneous manifold.  
\end{definition}
Homogeneous manifolds are a key topic in Riemannian geometry. Most of the widely used manifolds in Riemannian optimization, such as the Euclidean space $ \mathbb{R}^n $, the hyperbolic space $ \mathbb{H}^n $, and the manifold of symmetric positive-definite matrices $ \mathrm{SPD}(n) $, are  homogeneous manifolds.

It is worth noting that on homogeneous manifolds, the volume and surface area of a ball depend only on its radius and not on the location of its center. For convenience, in the remainder of this chapter, we denote the volume of $ \mathcal{B}_\delta(x) $ as $ \mathbf{V}_\delta $ and the surface area of $ \mathcal{S}_\delta(x) $ as $ \mathbf{S}_\delta $, for all points $ x $ on the homogeneous manifold $ \M $.

With homogeneity, the following lemma establishes an unbiased gradient estimator for the smoothed loss function on homogeneous Riemannian manifolds using one-point bandit feedback.

\begin{lemma}\label{lemma:chap4-one-ban-est}
  Suppose $\M$ is a homogeneous manifold, $\bff:\M \to \R$ is a function with bound $C$, and $x\in\M$. Denote 
      \[ \bfg(u) =  \bff(u) \frac{\expinv{x}{u}}{\|\expinv{x}{u}\|}. \]
  Then for a fixed $\delta > 0$, the following statements hold.
  \begin{itemize}
      \item [(i)] If $u$ is uniformly chosen from $\calS_\delta(x)$, then $\frac{\bfS_\delta}{\bfV_\delta} \bfg(u)$ is an unbiased estimator of $\nabla \hat \bff(x)$, i.e., for any $x \in \M$, we have  
      \begin{align*}
           &\E_{u\in \calS_\delta(x) } \left[\frac{\bfS_\delta}{\bfV_\delta} \bfg(u) \Big|x  \right] \\ 
           = & \frac{1}{\bfV_\delta} \int_{\calS_\delta(x)} \bff(u) \frac{\expinv{x}{u}}{\|\expinv{x}{u}\|} \omega_{\calS_\delta(x)} = \nabla \hat{\bff}(x). 
      \end{align*}
      \item [(ii)] If the sectional curvature of $\M$ is bounded lower by $\unka$, then the estimator $\frac{\bfS_\delta}{\bfV_\delta} \bfg(u)$ is bounded, i.e.,
      \[ \E_{u\in \calS_\delta(x) } \left[ \left\| \frac{\bfS_\delta}{\bfV_\delta} \bfg \right\| \Big|x \right] \le \frac{\bfS_\delta}{\bfV_\delta} C \le (\frac{n}{\delta} + n|\unka^\prime|\delta) C, \] where $\unka^\prime = \min \{ \unka, 0 \}$.
  \end{itemize}
\end{lemma}
Lemma~\ref{lemma:chap4-one-ban-est} provides an unbiased, and bounded gradient estimator for the smoothed loss function on a homogeneous manifold, which is crucial for us to design the bandit gradient descent algorithms over Riemannian manifolds.

\subsection{Proof of Lemma~\ref{lemma:chap4-one-ban-est}}
To prove Lemma~\ref{lemma:chap4-one-ban-est}, we introduce some preliminary results on Jacobi vector fields, Killing vector fields, divergence theorem and the volume comparison theorem.

We first introduce Jacobi vector field and Killing vector field on Riemannian manifolds. Jacobi vector fields describe variations of geodesics on a Riemannian manifold. Let $\bfH(s,t) : [a,b] \times [c,d] \to \M$ be a smooth variation of geodesics, i.e, the main curve $\bfH_s(t)$ is a geodesic for each fixed $s$. The variation vector field $\vfJ = \frac{\partial \bfH}{\partial s}$ along the geodesics is called a Jacobi field.

Formally, a vector field $\vfJ$ along a geodesic $\gamma(t)$ is a Jacobi field if it satisfies the Jacobi equation
\begin{align}\label{eq:chap4-jacobi-eq}
\nabla_{\dot{\gamma}} \nabla_{\dot{\gamma}} \vfJ + \frR(\vfJ, \dot{\gamma})\dot{\gamma} = 0,
\end{align}
where $\nabla$ denotes the Levi-Civita connection, and $\frR$ is the Riemannian curvature tensor.  We provide some properties of Jacobi fields.
\begin{lemma}[Existence and Uniqueness of Jacobi Fields, \cite{lee2018introduction}, Proposition 10.2]\label{lemma:chap4-jacobi-uni}
    Let $\gamma(t) : [0,1] \to \M$ be a geodesic on a Riemannian manifold $\M$. For any pair of vectors $v, w \in T_{\gamma(0)}\M$, there exists a unique Jacobi field $ \vfJ(t) $ along $\gamma(t)$ such that
    \[
      \vfJ(0) = v \quad \text{and} \quad \dot{\vfJ}(0): = \nabla_{\dot{\gamma}} \vfJ(0) = w.
    \]
\end{lemma}

\begin{lemma}[Tangent Component of Jacobi Fields]\label{lemma:chap4-jacobi-tan}
    Let $\gamma(t) : [0,1] \to \M$ be a arc-length parametrized geodesic on a Riemannian manifold $\M$, and let $\vfJ$ be a Jacobi field along $\gamma(t)$. Then, the tangent component of $\vfJ$ satisfies
    \[
    \llangle \dot{\gamma}(t), \vfJ(t) \rrangle = \llangle \dot{\gamma}(0), \vfJ(0) \rrangle + t \llangle \dot{\gamma}(0), \nabla_{\dot{\gamma}} \vfJ(0) \rrangle, \quad \forall t \in [0,1].
    \]
\end{lemma}
\begin{proof}
According to Corollary 10.8 in~\cite{lee2018introduction}, every Jacobi field $\vfJ$ can be decomposed into two components: a Jacobi field $J^\perp$ normal to $\dot{\gamma}$ and a Jacobi field $J^\top$ tangent to $\dot{\gamma}$. Furthermore, Corollary 10.8 states that a tangent Jacobi field along a geodesic is always a linear combination of $\dot{\gamma}(t)$ and $t\dot{\gamma}(t)$. Consequently, the tangent component $J^\top$ can be expressed as  
\[
J^\top(t) = a_1\dot{\gamma}(t) + t a_2\dot{\gamma}(t),
\]
where $a_1, a_2 \in \mathbb{R}$. The constants $a_1$ and $a_2$ are determined as follows
\[
a_1 = \llangle \dot{\gamma}(0), \vfJ(0) \rrangle \quad \text{and} \quad a_2 = \llangle \dot{\gamma}(0), \nabla_{\dot{\gamma}} \vfJ(0) \rrangle.
\]  
Thus, the proof is complete.
\end{proof}

The sectional curvature also has a impact on the length of Jacobi fields, which is captured by the following Jacobi comparison theorem.

\begin{lemma}[Jacobi Comparison Theorem, \cite{lee2018introduction}, Theorem 11.9]\label{thm:chap4-jfc}
    Let $\M$ be a Riemannian manifold, $\gamma:[0,b] \to \M$ a geodesic with unit tangent vector, and $\vfJ$ a Jacobi field along $\gamma$ such that $\vfJ(0) = 0$. Then the following properties hold
    \begin{itemize}
        \item [(i)] If the sectional curvature of $\M$ is bounded above by $\ovka$, define
        \[
        \mathbf{S}(\kappa,t) = 
        \begin{cases}
            \frac{\sin(\sqrt{\kappa}t)}{\sqrt{\kappa}} & \text{if } \kappa > 0, \\
            t & \text{if } \kappa \leq 0.
        \end{cases}
        \]
        Then, for all $t \in [0, b_1]$, where $b_1 = \min\{b, \bfD(\ovka)\}$, it holds
        \[
        \|\vfJ(t)\| \geq \mathbf{S}(\ovka, t)\|\dot{\vfJ}(0)\|.
        \]
        
        \item [(ii)] If the sectional curvature of $\M$ is bounded below by $\unka$, define
        \[
        \mathbf{s}(\kappa, t) = 
        \begin{cases}
            \frac{\sinh(\sqrt{-\kappa}t)}{\sqrt{-\kappa}} & \text{if } \kappa < 0, \\
            t & \text{if } \kappa \geq 0.
        \end{cases}
        \]
        Then, for all $t \in \R $, it holds
        \[
        \|\vfJ(t)\| \leq \mathbf{s}(\unka, t)\|\dot{\vfJ}(0)\|,
        \]
    \end{itemize}
\end{lemma}
\begin{remark}
    Similar to the Hessian Comparison Theorem (Lemma~\ref{lemma:chap2-hessian-d}), the Jacobi Comparison Theorem provides both a lower bound on the length of Jacobi fields along geodesics, which is related to the upper bound of the sectional curvature, and an upper bound on the length of Jacobi fields, which is related to the lower bound of the sectional curvature. These bounds serve as fundamental tools for analyzing the behavior of Jacobi fields in Riemannian geometry.
\end{remark}

Now we shift to Killing vector fields, which are infinitesimal isometries on Riemannian manifolds. A family of diffeomorphism $\phi_t : \M \to \M$, $t \in \R$, is called a one-parameter group of diffeomorphism if satisfies
\begin{itemize}
  \item [(i)]  $\phi_0 = \text{Id}$.
  \item [(ii)] $\phi_t \circ \phi_s = \phi_{t+s}$ for all $t, s \in \R$.
\end{itemize}
  We now define the vector field $\vfK(p):= \frac{d}{dt} \phi_t(p)|_{t=0}$. The vector field $\vfK(p)$ is called the infinitesimal generator of the one-parameter group of diffeomorphism $\{ \phi_t \}$ and $\{ \phi_t \}$ is called the flow of $\vfK$.

Moreover, when the every $\phi_t$ in the one-parameter group of diffeomorphism is an isometry, the vector field $\vfK$ is called a Killing vector field. Killing vector fields have the following properties.

\begin{lemma}[Existence of Killing Vector Fields, \cite{berestovskii2020riemannian}, Theorem 4.1.4.]\label{lemma:chap4-killingsc-exist}
  Let $\left( \M, g \right)$ be a homogeneous Riemannian manifold. For any $p \in \M$ and any tangent vector $v \in T_p\M$, there exists a Killing vector field $\vfK$ such that $\vfK\left(p\right) = v$.
\end{lemma}
\begin{definition}[Divergence]
    The divergence ${\rm Div}(\vfX)$ of a vector field $\vfX$ is defined as the trace of the operator $\nabla \vfX(\vfY) := \nabla_\vfY \vfX$. In the local coordinate representation of tangent vectors $\left\{ \frac{\partial}{\partial x_i} \right\}$, the divergence can be expressed as
    \[
    {\rm Div}(\vfX) := \sum_{i} \llangle \nabla_{\frac{\partial}{\partial x_i}} \vfX, \frac{\partial}{\partial x_i} \rrangle.
    \]
\end{definition}

\begin{proposition}[\cite{kobayashi2012transformation}, Lemma 3.2.1., Theorem 3.1.7.] \label{lemma:chap4-killingsc-pro}
    If $\vfK$ is a Killing vector field, then it satisfies
    \begin{itemize}
        \item [(i)] For any $\vfX, \vfY \in \mathfrak{X}(\M)$, it holds that
        \[
        \llangle \nabla_{\vfX} \vfK, \vfY \rrangle + \llangle \nabla_{\vfY} \vfK, \vfX \rrangle = 0.
        \]
        \item [(ii)] ${\rm Div}(\vfK) = 0$.
        \item [(iii)] For any geodesic $\gamma$, $\vfK$ is a Jacobi field along $\gamma$.
    \end{itemize}
\end{proposition}

The following divergence theorem serve as an analogus of integration by parts over Riemannian manifolds. 

\begin{lemma}[Divergence Theorem, \cite{lee2018introduction}, Exerise 2-22]\label{lemma:chap4-div-thm}
    Let $\M$ be a Riemannian manifold equipped with a volume element $\omega$, and let $\K$ be a subset of $\M$ with boundary $\partial \K$. Denote $\vec{n}$ as the outward unit normal vector field on $\partial \K$. For any vector field $\vfX$ and any differentiable function $\bff$, the following holds:
    \[
    \int_{\K} \llangle \vfX , \nabla \bff \rrangle (u) \, \omega = \int_{\partial \K} \bff(u) \llangle \vfX, \vec{n} \rrangle \omega_{\partial \K} - \int_{\K} {\rm Div}(\vfX) \bff(u)  \omega,
    \]
    where $\omega_{\partial \K}$ is the volume element on $\partial \K$ induced by $\omega$. 
\end{lemma}

The final result we need is the volume comparison theorem, which provides a comparison between the volume of geodesic balls in a given Riemannian manifold and those in constant sectional curvature manifolds. Let $\bfV_{\kappa}(x,r)$ denote the volume of a geodesic ball of radius $r$, centered at $x$, in a constant sectional curvature space with curvature $\kappa$. The Riemannian manifolds with constant sectional curvature $\kappa$, as introduced in Example~\ref{example:chap2-space-form}, are the space form 
$$
\left(\mathbb{S}^n, \frac{1}{\kappa} g_{1}\right),\ \  \left(\mathbb{H}^n, \frac{1}{\kappa} g_{-1}\right),\ \  \left(\mathbb{R}^n, g_{0}\right)
$$
for $\kappa > 0$, $\kappa < 0$, and $\kappa = 0$, respectively. Due to the homogeneity of these space forms, we simplify the notation and represent the volume of a geodesic ball with radius $r$ in a constant curvature space as $\bfV_{\kappa,r}$. 

\begin{lemma}[Volume comparison theorem, {\citealp[Thm.~11.19]{lee2018introduction}}]\label{lemma:chap4-vol-comparion}
  Let $\M$ denote an $n$-dimensional Riemannian manifold with sectional curvature lower bounded by $\unka$. Then the function
     \[g(r) = \frac{\bfV_r}{\bfV_{\unka,r}} \le 1 \]
     for all $r > 0$ and is non-increasing.
\end{lemma}

The volume comparison theorem provide the surface area to volume ratio of geodesic balls over Riemannian manifolds with lower bounded sectional curvature. 

\begin{lemma}\label{lemma:chap4-sav}
  Suppose $\M$ is a homogeneous Riemannian manifold with sectional curvature lower bounded by $\unka$. Denote $\bfV_\delta$ and $\bfS_\delta$ as the volume and surface area of a geodesic ball with radius $\delta$, respectively.  Let $\unka' = \min\{ \unka, 0 \}$. Then the following inequality holds
\begin{align*}
   \frac{\bfS_\delta}{\bfV_\delta} \le \frac{n}{\delta} + n|\unka'|\delta. 
\end{align*}
\end{lemma}
\begin{proof}
  According to Lemma~\ref{lemma:chap4-vol-comparion}, the function $ g(r) = \frac{\bfV_r}{\bfV_{r,\unka'}} $ is non-increasing. Consequently, $\log g(r)$ is also non-increasing, implying
  \[\frac{d}{dr} \log(g(r)) = \frac{d}{dr} \log \bfV_r-   \frac{d}{dr} \log \bfV_{r,\unka'} \le 0. \]
  Since the derivative of the volume of a ball along its radius yields the surface area of the corresponding sphere, we can express
  \begin{align}\label{eq:chap-4-SAV}
      \frac{d}{dr} \log(g(r)) = \frac{\bfS_{r}}{\bfV_{r}} - \frac{\bfS_{r,\unka'}} {\bfV_{r,\unka'}} \le 0,
  \end{align}
  where $\bfS_r$ and $\bfS_{r,\unka'}$ denote the surface areas of the geodesic spheres in $\M$ and the corresponding constant curvature space, respectively.

Setting $r = \delta$ in \eqref{eq:chap-4-SAV}, we get 
\begin{align*}
\frac{\bfS_\delta}{\bfV_\delta} \le \frac{\bfS_{\delta,\unka'}} {\bfV_{\delta,\unka'}}.
\end{align*} 
Since $\unka' \le 0$, we discuss two cases: $\unka' = 0$ and $\unka' < 0$.

When $\unka' = 0$, the volume and surface area correspond to the Euclidean setting. In this case, the ratio of the surface area to the volume satisfies
\begin{align*}
  \frac{\bfS_\delta}{\bfV_\delta} \le \frac{\bfS_{\delta,0}}{\bfV_{\delta,0}} = \frac{n}{\delta},
\end{align*}
which completes the proof for the case $\unka \ge 0$. 

When $\unka' = \unka < 0$, the constant curvature space is the Poincaré Disk  $\mathbb{D}^n$ with Riemannian metric $\frac{1}{\unka}  g_{-1}$. The volume and surface area of  a geodesic ball in $\mathbb{D}^n$ are given by~\citep[Eq.~(III.4.1)-(III.4.2)]{chavel1995riemannian}
\begin{align*}
  &\bfS_{\delta,\unka} = \Omega_n \left(\frac{1}{\sqrt{\unka}}\right)^{n-1} \sinh^{n-1}(\sqrt{|\unka|}\delta), \\
  &\bfV_{\delta,\unka} = \Omega_n \left(\frac{1}{\sqrt{\unka}}\right)^{n-1} \int_0^\delta \sinh^{n-1}(\sqrt{|\unka|}r) dr,
\end{align*}
where $\Omega_n = \frac{\pi^{n/2}}{\Gamma(n/2+1)}$, and $\Gamma$ denotes the gamma function.

By making the substitution $u = \sinh r$, we rewrite the intergal as
\[ \int_0^\delta \sinh^{n-1}(\sqrt{|\unka|}r) dr = |\unka|^{-1/2} \int_0^{\sinh(\sqrt{|\unka|}\delta)} u^{n-1} (1+u^2)^{-1/2} du. \]
Using integration by parts, we find
\begin{align*}
      & \int_0^\delta \sinh^{n-1}(\sqrt{|\unka|}r) dr \\ 
  =   & \frac{\sinh^n(\sqrt{|\unka|}\delta)}{n \sqrt{|\unka|} \cosh(\sqrt{|\unka|}\delta)}  +|\unka|^{-1/2} \int_0^{\sinh{(\sqrt{|\unka|}\delta)}} \frac{1}{n} u^{n+1} (1+u^2)^{-3/2} du. \end{align*}
Since the second term is positive, we obtain the lower bound
\begin{align*}
  \int_0^\delta \sinh^{n-1}(\sqrt{|\unka|}r) dr \ge & \frac{\sinh^n(\sqrt{|\unka|}\delta)}{n \sqrt{|\unka|} \cosh(\sqrt{|\unka|}\delta)}.
\end{align*}
Using this result in the expression for $\frac{\bfS_{\delta,\unka}}{\bfV_{\delta,\unka}}$, we get
\[ \frac{\bfS_\delta}{\bfV_\delta} \le \frac{\bfS_{\delta,\unka}}{\bfV_{\delta,\unka}} \le n\sqrt{|\unka|}\coth(\sqrt{|\unka|}\delta).\]
Using the inequality $\coth(x)<x+1/x$, we have
\[ \frac{\bfS_\delta}{\bfV_\delta} \le \frac{n}{\delta} + n|\unka|\delta, \quad \forall \delta>0, \]
which proves the lemma for the case $\unka < 0$. Hence, the proof is completed.
\end{proof}

Now we are ready to prove Lemma~\ref{lemma:chap4-one-ban-est}.\\
\noindent \textit{Proof of Lemma~\ref{lemma:chap4-one-ban-est}.}
We start by examining (i). Let $\vfX \in T_x\M$ be an arbitrary vector. By Lemma \ref{lemma:chap4-killingsc-exist}, there exists a Killing vector field $\vfK$ on $\M$ such that $\vfK(x) = \vfX$. The flow of $\vfK$ forms a one-parameter group of isometries $\{\phi_t\}_{t \in \mathbb{R}}$ on $\M$. 

The directional derivative of $\hat{\bff}$ along $\vfX$ can then be expressed as
		\begin{align}\label{eq: directional derivative}
		    \vfX (\hat \bff(x))  =& \lim_{t \to 0} \frac{\hat{\bff}(\phi_t(x))- \hat \bff(x)}{t} \nonumber \\ 
                          =& \frac{1}{\bfV_\delta} \lim_{t \to 0} \frac{1}{t} \Big(\int_{\calB_\delta(\phi_t(x))} \bff(u)\omega - \int_{\calB_\delta(x)} \bff(u)\omega \Big).
		\end{align}
    Since $\phi_t$ is an isometry, it preserves distances and thus satisfies $$\phi_t(\calB_\delta(x)) = \calB_\delta(\phi_t(x)).$$ Using the substitution rule for integration \citep{chen1999lectures}, we have
	    \begin{align}\label{eq: intergration1}
	        \int_{\calB_\delta(\phi_t(x))} \bff(u) \omega  = \int_{\calB_\delta(x)} \bff(\phi_t(u)) \phi_t^*(\omega).
	    \end{align}
      As $\phi_t$ preserves the metric $g$, it also preserves the volume form, i.e., $\phi_t^*(\omega) = \omega$, which gives
		\begin{align}\label{eq: intergration}
	        \int_{\calB_\delta(\phi_t(x))} \bff(u) \omega  = \int_{\calB_\delta(x)} \bff(\phi_t(u)) \omega.
	    \end{align}
	    Combining equations \eqref{eq: directional derivative} and \eqref{eq: intergration} together, we obtain
	    \begin{align}\label{eq: re}
	        \nonumber \vfX (\hat \bff(x)) &= \frac{1}{\bfV_\delta}  \int_{\calB_\delta(x)} \lim_{t \to 0} \frac{\bff(\phi_t(u))-\bff(u)}{t} \omega \\
	        &= \frac{1}{\bfV_\delta} \int_{\calB_\delta(x)}  \frac{\partial \phi_t(p)}{\partial t} |_{t=0} (\bff)\omega.
	    \end{align}
	    By definition of the flow, we know that $\frac{\partial \phi_t(u)}{\partial t} |_{t=0} = \vfK(u)$. Hence, we can rewrite \eqref{eq: re} as
	        \[ \vfX( \hat \bff(x))    =\frac{1}{\bfV_\delta} \int_{\calB_\delta(x)}  \llangle \vfK, \nabla\bff \rrangle   \omega. \]
        According to Lemma \ref{lemma:chap4-div-thm}, we have
        \begin{align*}
            \vfX (\hat \bff(x)) = &\frac{1}{\bfV_\delta} \int_{\calS_\delta(x)} \bff(u) \llangle \vfK(u), \Vec{n}(u) \rrangle \omega_{\calS_\delta(x)} \\
            &- \frac{1}{\bfV_\delta} \int_{\calB_\delta(x)} {\rm Div}(\vfK)(u) \bff(u) \omega,
        \end{align*}
	    where $\omega_{\calS_\delta(x)}$ is the volume form of $\calS_\delta(x)$ induced by $\omega$ and $\Vec{n}$ is the (outer) unit normal vector field of $\calS_\delta(x)$.       
      From Lemma \ref{lemma:chap4-killingsc-pro}, we know that ${\rm Div}(\vfK) \equiv 0$. Therefore, we have
      \begin{align}\label{eq: commute}
      \vfX (\hat{\bff}(x)) = \frac{1}{\bfV_\delta} \int_{\calS_\delta(x)} \bff(u) \llangle \vfK(u), \Vec{n}(u) \rrangle \, \omega_{\calS_\delta(x)}.
      \end{align}
      To compute $ \llangle \vfK, \Vec{n} \rrangle $ for each point $ u \in \calS_\delta(x) $, let $\gamma_u$ denote the geodesic from $x$ to $u$, and let $\dot{\gamma}_u$ be the tangent vector of $\gamma_u$. By Lemma~\ref{lemma:chap2-grad-d}, the tangent vector $\dot{\gamma}_u(1)$ is the gradient of the distance function $\bfr(x) = \frac{1}{2} d^2(x,u)$ at $u$. Since the geodesic sphere $\calS_\delta(x)$ is a level set of the distance function $\bfr(x)$, the vector $\dot{\gamma}_u(1)$ is orthogonal to $\calS_\delta(x)$. Thus, the outer normal vector $\Vec{n}(u)$ can be expressed as
      \[
      \Vec{n}(u) = \frac{\dot{\gamma}_u(1)}{\|\dot{\gamma}_u(1)\|},
      \] 
      Consequently, we can write
	        \[ \llangle \vfK(u),  \Vec{n}(u)  \rrangle =  \frac{1}{\| \dot\gamma_u(1) \|} \llangle \vfK(\gamma_u(1)),  \dot\gamma_u(1) \rrangle. \] 
      Since $\vfK$ is a Killing vector field, Lemma~\ref{lemma:chap4-killingsc-pro} implies that $\vfK(\gamma_u(t))$ is a Jacobi field. Using Lemma~\ref{lemma:chap4-jacobi-tan}, we obtain
      \begin{align*}
          \llangle \vfK(u), \Vec{n}(u) \rrangle &=  \frac{1}{\| \dot\gamma_u(1) \|} \llangle \vfK(\gamma_u(1)),  \dot\gamma_u(1) \rrangle \\
            &= \frac{1}{\| \dot\gamma_u(1) \|}\Big(\llangle \vfK(\gamma_u(0)) , \dot\gamma_u(0) \rrangle + 1\llangle \nabla_{\dot\gamma_u} \vfK(\gamma_u(0)) , \dot\gamma_u(0) \rrangle\Big).
      \end{align*}
      Using Lemma~\ref{lemma:chap4-killingsc-pro} again, we have $\llangle \nabla_{\dot\gamma_u} \vfK(\gamma_u(0)) , \dot\gamma_u(0) \rrangle = 0$. Therefore, we can simplify the equation as
      \begin{align*}
          \llangle \vfK(u), \Vec{n}(u) \rrangle= \frac{1}{\| \dot\gamma_u(0) \|} \llangle \vfK(\gamma_u(0)) , \dot\gamma_u(0) \rrangle.
      \end{align*}
      Substituting $\vfK(\gamma_u(0)) = \vfK(x) = \vfX$ and $\dot{\gamma}_u(0) = \expinv{x}{u}$, we have
        \begin{align} \label{eq: product final} 
            \llangle \vfK(u), \Vec{n}(u) \rrangle = \frac{ \llangle \vfX ,  \expinv{x}{u} \rrangle}{\| \expinv{x}{u} \|}.
        \end{align}
        Plugging~\eqref{eq: product final} into~\eqref{eq: commute}, we get
        \[
          \vfX(\hat{\bff}(x)) = \frac{1}{\bfV_\delta} \int_{\calS_\delta(x)} \bff(u) \frac{\llangle \vfX, \expinv{x}{u} \rrangle}{\|\expinv{x}{u}\|} \omega_{\calS_\delta(x)}, 
        \]
        which can be rewritten as
        \[
        \vfX(\hat{\bff}(x)) = \llangle \frac{1}{\bfV_\delta} \int_{\calS_\delta(x)} \bff(u) \frac{\expinv{x}{u}}{\|\expinv{x}{u}\|} \omega_{\calS_\delta(x)}, \vfX \rrangle, \quad \forall \vfX \in T_x \mathcal{M}.
        \]
              
        By the definition of the gradient, we conclude that
        \begin{align*}
             \nabla \hat{\bff}(x) =& \frac{1}{V_\delta} \int_{\calS_\delta(x)} \bff(u) \frac{   \expinv{x}{u} }{\|  \expinv{x}{u} \|} \omega_{\calS_\delta(x)} \\
             =& \frac{S_\delta}{V_\delta } \E_{u\in \calS_\delta(x) }\left[ \bff(u) \frac{\expinv{x}{u}}{\|\expinv{x}{u}\|} \right], 
        \end{align*}
        which completes the proof of (i).
        
Next, we examine (ii). From (i), it is clear to see 
        \begin{align*}
            \E \left[ \left\| \frac{S_\delta}{V_\delta} \bfg \right\|  \right] \le \frac{S_\delta}{V_\delta} C.
        \end{align*}
        By Lemma \ref{lemma:chap4-vol-comparion}, we have
        \begin{align*}
            \frac{S_\delta}{V_\delta} \le \frac{n}{\delta} + n|\unka'|\delta.
        \end{align*}
        Combining the two inequalities, we obtain
        \begin{align*}
            \E \left[ \left\| \frac{S_\delta}{V_\delta} \bfg \right\|  \right] \le (\frac{n}{\delta} + n|\unka'|\delta) C,
        \end{align*}
        which completes the proof of (ii). \hfill$\square$

\section{One-point Bandit Feedback}
In this section, with the gradient estimator provided by Lemma~\ref{lemma:chap4-one-ban-est}, we present the Riemannian One-point Bandit (R-1-BAN) algorithm for online optimization on Riemannian manifolds. The R-1-BAN algorithm is detailed below.

For simplicity, for a point $p\in \K$, we denote the shrinkage set $(1-\tau)\K$ as
      \[
      (1-\tau)\K = \{ \exp_p((1-\tau)u) \mid u = \exp_p^{-1}(x), x \in \K\},
      \]
and the contraction operator to the shrinkage set $(1-\tau)\K$ is defined as
      \begin{align}\label{eq:chap4-contraction}
      \begin{cases}
      \lambda = \sup_{a \in [0,1]} \Big\{ \exp_p(a \cdot \expinv{p}{x}) \in (1-\tau)\K \Big\}, \\
      \opC_{(1-\tau)\K}(x) = \exp_p(\lambda \expinv{p}{x}).
      \end{cases}
      \end{align}

\begin{figure}[t]
\begin{mybox}{ Riemannian One-point Bandit  Algorithm (R-1-BAN)}
 {\bf Initialize} Riemannian manifold $\M$, number of iterations $T$, step size $\eta$, parameters $\delta, \tau$, center point $p \in \K$, initial point $y_1 \in \K$.
  
  \medskip
  
  For $t=1,2,\dots,T$, the learner   DO
  \begin{itemize}
  \item Sample a point $x_t$ uniformly at random from the geodesic ball $\mathcal{S}_\delta(y_t)$ centered at $y_t$;
  \item Play $x_t$ at step $t$ and observe the loss $\bff_t(x_t)$ from bandit feedback;
  \item Compute the update direction
      \[
       \bfg_t = \bff_t(x_t) \frac{\expinv{y_t}{x_t}}{\|\expinv{y_t}{x_t}\|};
       \]
  \item Update $y_{t+1}$ by
      \[
      \begin{cases}
          \tilde{y}_{t+1} = \exp_{y_t}(-\eta \bfg_t), \\
          y_{t+1} = \opC_{(1-\tau)\K} \left( \proj_{\K}(\tilde{y}_{t+1}) \right),
      \end{cases}
      \]
      where $proj_\K(x)$ denotes the Riemannian projection of $x$ onto $\K$, and $\opC_{(1-\tau)\K}$ is the contraction mapping defined in~\eqref{eq:chap4-contraction}.
  \end{itemize}
  \tcblower
\end{mybox}
\end{figure}
Similar to the Euclidean setting, the R-1-BAN algorithm must map the updated point $\tilde y_{t+1}$ back to the shrinkage set $(1-\tau)\K$ to ensure the feasibility of the updated point. However, unlike in the Euclidean case, a point $p \in (1-\tau)\K$, together with the assumption $\calB_r(p) \subset \K$ does not guarantee that the geodesic ball $\calB_{\tau r}(p)$ is fully contained within $\K$. Instead, the feasibility of the R-1-BAN algorithm is influenced by the curvature of the manifold, as established in the following lemma.

\begin{lemma} \label{lemma:chap4-feasibility}
Assume that the sectional curvature of the Riemannian manifold $\M$ lies in $[\unka, \ovka]$. Let the subset $\K \subseteq \M$ satisfy Assumption~\ref{asm:chap4-bdd}. Define 
\[\theta = \frac{\mathbf{S}(\ovka,D+r)}{\mathbf{s}(\unka,D+r)},\]
where the functions $\mathbf{S}$ and $\mathbf{s}$ are defined in Lemma~\ref{thm:chap4-jfc}. Then, for any $y \in (1-\tau)\K$, the geodesic ball $\calB_{\theta \cdot \tau r}(y)$ is entirely contained in $\K$.
\end{lemma}

\begin{proof}
Let $x \in \K$ and define $y = \exp_p((1-\tau)\exp_p^{-1}(x))$. For any unit tangent vector $v \in T_y\M$, consider $z = \exp_y(\theta \tau r \cdot v)$. It suffices to show that $z \in \K$.

Define $\xi(s)$ as the geodesic connecting $\xi(0) = y$ and $\xi(1) = z$. Based on this geodesic, we introduce the following variation map
\[
\bfH: [0,1] \times [0,1/\tau] \to \K, \quad (s,t) \mapsto \exp_x\left(t\exp^{-1}_x \xi(s)\right).
\]
Let $\vfV(s,t) = \partial_s \bfH(s,t)$ represent the varitonal vector field of the family of geodesics $\gamma_s(t) = \exp_x(t\exp_x^{-1} \xi(s))$. Then $\vfV(s,t)$ is a Jacobi field along $\gamma_s(t)$ with $\vfV(s,0) = 0$.

Since $\M$ has sectional curvature bounded above by $\ovka$, applying the Jacobi comparison theorem (Lemma~\ref{thm:chap4-jfc}) to $\vfV(s,t)$ at $t=1$ gives
\[
\theta \tau r = \|\vfV(s,1)\| \geq \mathbf{S}(\ovka, d(x, \xi(s))) \|\dot{\vfV}(s,0)\|.
\]
Similarly, as the sectional curvature of $\M$ is bounded below by $\unka$, applying the Jacobi comparison theorem to $\vfV(s,t)$ at $t=1/\tau$ yields
\[
\|\vfV(s,1/\tau)\| \leq \mathbf{s}(\unka, d(x, \xi(s))/\tau) \|\dot{\vfV}(s,0)\|.
\]
Combining these inequalities, we have
\[
\|\vfV(s,1/\tau)\| \leq \frac{\mathbf{s}(\unka, d(x, \xi(s))/\tau)}{\mathbf{S}(\ovka, d(x, \xi(s)))} \tau \theta r.
\]
Further, by the concavity of $\sin(x)$ in $[0, \pi]$, it follows that
\[
\sin(\sqrt{\ovka} d(x, \xi(s))) \geq \tau \sin(\sqrt{\ovka} d(x, \xi(s))/\tau),
\]
which implies
\[
\frac{1}{\tau} \mathbf{S}(\ovka, d(x, \xi(s))) \geq \mathbf{S}(\ovka, d(x, \xi(s))/\tau).
\]
Thus we obtain
\[
\|\vfV(s,1/\tau)\| \leq \frac{\mathbf{s}(\unka, d(x, \xi(s))/\tau)}{\mathbf{S}(\ovka, d(x, \xi(s))/\tau)} \theta r.
\]

Since $d(x, \xi(s)) \leq d(x, y) + d(y, z) \leq \tau(D+r)$, we find
\[
\|\vfV(s,1/\tau)\| \leq \frac{\mathbf{s}(\unka, D+r)}{\mathbf{S}(\ovka, D+r)} \theta r = r.
\]
Hence, the length of the transverse curve $c(s) = \bfH(s,1/\tau)$ satisfies
\[
l(c(s)) = \int_0^1 \|v(s,1/\tau)\| \, ds \leq \int_0^1 r \, ds = r.
\]

As $p = \bfH(0, 1/\tau)$ and $w = \bfH(1, 1/\tau)$, it follows that $d(p, w) \leq l(c(s)) = r$, implying 
\[w \in \mathcal{B}_r(p) \subset \K.\] 
Since both endpoints $p = \gamma_1(0)$ and $w = \gamma_1(1/\tau)$ lie in $\K$, the geodesic convexity of $\K$ ensures $z = \gamma_1(1) \in \K$, which completes the proof.
\end{proof} 

Moreover, unlike the Euclidean setting,  $(1-\tau)\K$ may not be gsc-convex, the R-1-BAN algorithm on Riemannian manifolds involves the projection operator $\proj_\K$ and the contraction operator $\opC_{(1-\tau)\K}$, instead of using the direct projection $\proj_{(1-\tau)\K}$. The property of the contraction operator $\opC_{(1-\tau)\K}$ is given in the following lemma.

\begin{lemma}\label{lemma:chap4-contraction}
  Let the subset $\K \subseteq \M$ satisfy Assumption~\ref{asm:chap4-bdd}. Then for any $x\in\K$ and $y \in (1-\tau)\K$, we have
  \begin{align*}
    \nonumber d^2(\opC_{(1-\tau)\K}(x)),y) - d^2(x,y) \le 2 \tau D^2.
    \end{align*}
\end{lemma}
\begin{proof}
  It follows that
  \begin{align*}
    \nonumber d^2(\opC_{(1-\tau)\K}(x)),y) - d^2(x,y) &\le  2D \cdot d(\opC_{(1-\tau)\K}(x),x) \\
    \nonumber &\le 2D \cdot d(\exp_{p}((1-\tau)\exp^{-1}_{p}(x)),x)\\
    &\le (2D)(\tau D) = 2 \tau D^2,
    \end{align*}
  which completes the proof.
\end{proof}

Next, we address the geodesic convexity of the smoothed loss function $\bff$ in the R-1-BAN algorithm. In the Euclidean setting, the convexity of the smoothed loss function holds trivially due to the linear structure of the space. However, in the Riemannian setting, geodesic convexity is replaced by the concept of sub-gsc-convexity.

\begin{definition}
A function $\bff: \K \subset \M \to \R$ is called
\begin{itemize}
  \item[(i)]$\lambda$-sub-gsc-convex if there exists a constant $\lambda \geq 0$ such that for any $x, y \in \M$,
   \[
   \bff(y) - \bff(x) - \langle \nabla \bff(x), \expinv{x}{y} \rangle \geq -\lambda;
   \]
  \item[(ii)]$\lambda$-sub $\mu$-strongly gsc-convex if there exists a constant $\lambda \geq 0$ such that for any $x, y \in \M$,
   \[
   \bff(y) - \bff(x) - \langle \nabla \bff(x), \expinv{x}{y} \rangle - \frac{\mu}{2} d^2(x, y) \geq -\lambda.
   \]
\end{itemize}
\end{definition}

\begin{lemma}\label{lemma:chap4-sub-covexity}
Let $\M$ be a Riemannian manifold with sectional curvature in $[\unka, \ovka]$. Let $\K$ be a geodesically convex subset of diameter $D$. Define $\unka' = \min\{\unka, 0\}$, and set
\[
\iota = 
\begin{cases}
0, & \ovka \leq 0, \\
\frac{2 \mathbf{s}(\unka', D)}{\mathbf{S}(\ovka, D)}, & \ovka > 0.
\end{cases} 
\]
Introduce
\begin{align}\label{eq:chap4-rho}
  \rho =  & \inf_{\phi}\sup_{x,y,u\in \K} \left|{\rm Div} \left( \exp^{-1}_u \phi(u) \right)\right|   \nonumber \\ 
        = & \inf_{\phi}\sup_{x,y,u\in \K} \left|\frac{1}{\sqrt{G}} \sum_{i=1}^n \frac{\partial{}}{\partial{x_i}}\left(\sqrt{G} \exp^{-1}_u \phi(u)\right)^i\right| \\ 
   & s.t. \quad \phi(x) = y, \quad \phi \text{ is isometry},       \nonumber 
\end{align}
where $G$ is the Riemannian metric matrix. Then the following assertions hold. 
\begin{itemize}
 \item[(i)] For any gsc-convex and $G$-gsc-Lipschitz function $\bff$, the smoothed function $\hat{\bff}$ is \[\left(2 \rho \delta G + (n + n |\unka^\prime| \delta^2) \pi^2 \iota G \delta \right)-\]sub-gsc-convex.
 \item[(ii)] For any $\mu$-strongly gsc-convex and $G$-gsc-Lipschitz function $\bff$, the smoothed function $\hat{\bff}$ is \[\left(2 \rho \delta G + 2 \mu D \delta + (n + n |\unka^\prime| \delta^2) \pi^2 \iota G \delta \right)-\]sub-$\mu$-strongly gsc-convex.
\end{itemize}
\end{lemma}
The proof of the Lemma~\ref{lemma:chap4-sub-covexity} is provided in Subsection~\ref{subsec:proof-sub-covexity}. As indicated in Lemma~\ref{lemma:chap4-sub-covexity}, the sub-gsc-convexity of the smoothed loss function $\hat{\bff}$ is determined by two constants that are only related to the geometric feature of the manifold $\M$: $\rho$ and $\iota$. Here, 
\begin{itemize}
\item The constant $\iota$ arises from the behavior of the Jacobi fields on the manifold, which play a crucial role in the convexity of the norm of Jacobi field $\|\vfJ(t)\|$ along a geodesic $\gamma(t)$.
\item The constant $\rho$ is associated with the divergence of the vector field $\exp^{-1}_u \phi(u)$ for every isometry $\phi$. Since a Killing vector field $\vfK$ satisfies ${\rm Div}(\vfK) = 0$, the constant $\rho$ quantifies the deviation of the vector field $\exp^{-1}_u \phi(u)$, which is a vector from one point to its image under the isometry $\phi$, from being a Killing vector field.
\end{itemize}

Finally, we carry out the regret analysis of the R-1-BAN algorithm for gsc-convex and strongly gsc-convex loss functions.
\begin{theorem}[Geodesically Convex Loss Functions]\label{thm:chap4-1-ban-cvx}
Suppose Assumptions~\ref{asm:chap4-curvature-bound}-\ref{asm:chap4-value-bound} hold and $\M$ is a homogeneous Riemannian manifold. Let $\zeta(\kappa,D)$, $\tilsigma(\kappa,D)$ be as defined in Table~\ref{table:chap4-notation}, $\unka^\prime = \min\{\unka,0\}$,
\begin{align*}
\iota = 
\begin{cases}
0, & \ovka \le 0; \\
\frac{2 \mathbf{s}(\unka^\prime, D)}{\mathbf{S}(\ovka, D)}, & \ovka > 0,
\end{cases}
\quad \text{and } \theta = \frac{\mathbf{S}(\ovka,D+r)}{\mathbf{s}(\unka,D+r)}.
\end{align*}
Setting the parameters $\tau = \frac{\delta}{r\theta}$, $\delta = T^{-1/4}$, and step size $\eta = \frac{D}{C\sqrt{\zeta(\unka, D)T}}$, the regret bound of the R-1-BAN algorithm is given by
\begin{align*}
\E[\Reg(T)] & \leq \bigg(n |\unka'| DC \Big(\sqrt{\zeta(\unka, D)} + \frac{\tilsigma(\ovka, 2D)}{2\sqrt{\zeta(\unka, D)}} \Big) + n |\unka'| \pi^2 \iota G \bigg) T^{1/4} \\
& \quad + \Bigg(n DC \Big(\sqrt{\zeta(\unka, D)} + \frac{\tilsigma(\ovka, 2D)}{2\sqrt{\zeta(\unka, D)}} \Big) + 3G \\
& \qquad \qquad \qquad \quad + \frac{DG + 2D^2}{r\theta} + 2\rho G + n \pi^2 \iota G \Bigg) T^{3/4}.
\end{align*}
\end{theorem}

\begin{theorem}[Strongly Geodesically-convex Loss Functions]\label{thm:chap4-1-ban-scvx}
Suppose Assumptions~\ref{asm:chap4-curvature-bound}-\ref{asm:chap4-value-bound} hold, $\M$ is a homogeneous Riemannian manifold. Moreover, suppose that $\bff_t$ are $\mu$-strongly gsc-convex functions for all $t\in [T]$. Let $\zeta(\kappa,D), \tilsigma(\kappa,D)$ be as defined in Table~\ref{table:chap4-notation}, $\unka' = \min\{\unka, 0\}$, $B = \frac{n}{\delta} + n |\unka'| \delta$, 
\begin{align*}
\iota = 
\begin{cases}
0, & \ovka \le 0; \\
\frac{2 \mathbf{s}(\unka', D)}{\mathbf{S}(\ovka, D)}, & \ovka > 0,
\end{cases}
\quad \text{and } \theta = \frac{\mathbf{S}(\ovka,D+r)}{\mathbf{s}(\unka,D+r)}.    
\end{align*}
Setting the constant $c_0 \geq \frac{BC}{\mu D}$, parameters $\tau = \frac{\delta}{r\theta}$, $\delta = \sqrt[3]{\frac{nC(1+\log (T+c_0))}{T}}$, and step size $\eta = \frac{B}{\mu(t+c_0)}$, the regret bound of the R-1-BAN algorithm is given by
\begin{align*}
 \E[\Reg(T)]
&\leq  \frac{D^2 \mu c_0}{2} + \frac{4(c_0+1)}{\mu} \Big(\zeta(\unka, D) + \tilsigma(\ovka, 2D)\Big) C^{8/3} n^{8/3} |\unka'|^{2} D \\
&  \ + \Bigg(\Big(\frac{\zeta(\unka, D) + \tilsigma(\ovka, 2D)}{\mu} + |\unka'| D^2 \pi^2 \iota\Big) n^{4/3} C^{4/3} \\
& \  + \Big(n \pi^2 \iota + 2\rho G + 3G   \\ 
&\   +\frac{DG + 2D^2}{r\theta} + 2\mu D\Big) n^{1/3} C^{1/3}\Bigg) (1+\log(T+c_0))^{1/3} T^{2/3}.
\end{align*}
\end{theorem}
\begin{remark}
        For the R-1-BAN algorithm, Theorems~\ref{thm:chap4-1-ban-cvx} and~\ref{thm:chap4-1-ban-scvx} establish $\mathcal{O}(T^{2/3})$ and $\mathcal{O}(T^{1/3}\log(T)^{2/3})$ regret bounds under gsc-convex and strongly gsc-convex loss functions, respectively. These regret bounds align with their counterparts in Euclidean spaces but contain additional geometric factors encoded in the parameters  $\zeta$, $\tilde{\sigma}$, $\unka'$, $\iota$, $\theta$, and $\rho$. Notably, these factors vanish (except for $\zeta = 1$) when $\M$ reduces to a Euclidean space, thereby illustrating that R-1-BAN serves as a generalization of its Euclidean counterpart.
\end{remark}

\subsection{Proof of Lemma~\ref{lemma:chap4-sub-covexity}}\label{subsec:proof-sub-covexity}
We begin with the proof of (i). Without loss of generality, we assume $\bff(x) = 0$. By the homogeneity of $\M$, there exists an isomorphism $\phi$ such that $\phi(x) = y$. Therefore, we have
\begin{align*}
\hat{\bff}(y) - \hat{\bff}(x) = & \frac{1}{\bfV_\delta} \left(\int_{\calB_\delta(y)} \bff(u)\omega - \int_{\calB_\delta(x)} \bff(u)\omega \right) \\
                              = & \frac{1}{\bfV_\delta} \left(\int_{\calB_\delta(\phi(x))} \bff(u)\omega - \int_{\calB_\delta(x)} \bff(u)\omega \right).
\end{align*}
Using the substitution rules in \eqref{eq: intergration1} and \eqref{eq: intergration}, we obtain
\[
\hat{\bff}(y) - \hat{\bff}(x) = \frac{1}{\bfV_\delta} \int_{\calB_\delta(x)} \left(\bff(\phi(u)) - \bff(u)\right) \omega.
\]
The geodesic convexity of $\bff$ yields,
\begin{align*}
   \hat{\bff}(y) - \hat{\bff}(x) \geq & \frac{1}{\bfV_\delta} \int_{\calB_\delta(x)} \llangle \nabla \bff(u), \expinv{u}{\phi(u)} \rrangle \omega \\ 
   = & \frac{1}{V_\delta} \int_{\calB_\delta(x)} \llangle \nabla \bff(u), \vfV(u) \rrangle \omega, 
\end{align*}
where $\vfV(u) := \expinv{u}{\phi(u)}$. Applying Lemma~\ref{lemma:chap4-div-thm}, we can write
\[
\int_{\calB_\delta(x)} \vfV(\bff(u)) \omega = \int_{\calS_\delta(x)} \bff(u) \langle \vfV(u), \Vec{n}(u) \rangle \omega_{\calS_\delta(x)} - \int_{\calB_\delta(x)} {\rm Div} (\vfV) \bff(u) \omega.
\]
Thus, we have
\begin{align}\label{eq:chap4-subcvx-1}
    & \hat{\bff}(y) - \hat{\bff}(x) \nonumber \\
    \geq & \frac{1}{\bfV_\delta} \left(\int_{\calS_\delta(x)} \bff(u) \llangle \vfV(u), \Vec{n}(u) \rrangle \omega_{\calS_\delta(x)} - \int_{\calB_\delta(x)} { \rm Div} (\vfV) \bff(u) \omega \right).
\end{align}
By Lemma~\ref{lemma:chap4-one-ban-est}, the term $\llangle \nabla \hat{\bff}(x), \expinv{x}{y} \rrangle$ can be expressed as:
\begin{align}\label{eq:chap4-subcvx-2}
\langle \nabla \hat{\bff}(x), \expinv{x}{y} \rangle = \llangle \frac{1}{\bfV_\delta} \int_{\calS_\delta(x)} \bff(u) \frac{\expinv{x}{u}}{\|\expinv{x}{u}\|} \omega_{\calS_\delta(x)}, \vfV(x) \rrangle.
\end{align}
Denoting $\Vec{m}(u) =\frac{\expinv{x}{u}}{\|\expinv{x}{u}\|}$ and combining~\eqref{eq:chap4-subcvx-1} and~\eqref{eq:chap4-subcvx-2}, we find
\begin{align*}
 & \hat{\bff}(y) - \hat{\bff}(x) - \llangle \nabla \hat{\bff}(x), \expinv{x}{y} \rrangle \\ 
 \geq & \frac{1}{\bfV_\delta} \left( \int_{\calS_\delta(x)} \bff(u) \left(\langle \vfV(u), \Vec{n}(u) \rangle - \langle \vfV(x), \Vec{m}(u) \rangle\right) \omega_{\calS_\delta(x)} \right) \\
 &- \frac{1}{\bfV_\delta} \int_{\calB_\delta(x)} {\rm Div(V)} \bff(u) \omega.
\end{align*}

Next, we claim the following inequality
\begin{align}\label{eq:chap4-to-be-claim}
\llangle \vfV(u), \Vec{n}(u) \rrangle - \llangle \vfV(x), \Vec{m}(u) \rrangle \leq \frac{1}{2} \pi^2 \iota \delta, \quad \forall u \in \calS_\delta(x).
\end{align}
The detailed proof of~\eqref{eq:chap4-to-be-claim} involves intricate geometric details and thus is provided in a separate proof following the conclusion of this lemma.

Using the above claim and with the geodesic Lipschitz condition $\bff$, i.e., $|\bff(u)| \leq \delta G$, we have
\[
\int_{\calS_\delta(x)} \bff(u) \big(\llangle \vfV(u), \Vec{n}(u) \rrangle - \llangle \vfV(x), \Vec{m}(u) \rrangle\big) \omega_{\calS_\delta(x)} \geq -\pi^2 \iota G \delta^2 \bfS_\delta.
\]
Moreover, we have
\begin{align*}
    & \hat{\bff}(y) - \hat{\bff}(x) - \langle \nabla \hat{\bff}(x), \expinv{x}{y} \rangle \\
    \geq & -2\delta G \sup_{u \in \calB_\delta(x)} |{\rm Div}(\vfV(u))| - \pi^2 \iota G \delta^2 S_\delta.
\end{align*}
By defining
\[
\rho = \sup_{(x,y,u) \in \K \times \K \times \K} |{\rm Div}(\bfV(u))| < \infty,
\]
we conclude that $\hat{\bff}$ is $\left(2 \rho \delta G + (n + n |\unka^\prime| \delta^2) \pi^2 \iota G \delta\right)$-sub gsc-convex, the-reby proving (i).

For (ii), starting from the strong gsc-convexity of $\bff$, it is suffice to show
\[
\frac{1}{V_\delta} \int_{\calB_\delta(x)} \frac{\mu}{2} d^2(u, \phi(u)) \omega \geq \frac{\mu}{2} d^2(x, y) - 2 \mu D.
\]
This follows directly from the inequality
\[
|d^2(u, \phi(u)) - d^2(x, y)| \leq 2D \cdot 2\delta = 4D\delta.
\]
Thus, $\hat{\bff}$ is $$\left(2 \rho \delta G + 2\mu D \delta + (n + n |\unka^\prime| \delta^2) \pi^2 \iota G \delta\right)-$$sub $\mu$-strongly gsc-convex, completing the proof.

\noindent\textit{Proof of~\eqref{eq:chap4-to-be-claim}.}
Let $ u \in \mathcal{S}_\delta(x) $, and consider the geodesic $\xi_u(s) = \exp_x(s \Vec{m}(u))$ starting at $x$ with initial tangent vector $\Vec{m}(u)$. Define the variation
\[
\bfH_u : [0, \delta] \times [0, 1] \to \mathcal{M}, \quad (s, t) \mapsto \exp_{\xi_u(s)}(t \vfV(\xi_u(s))),
\]
where we denote $\vfT(s, t) = \frac{\partial \bfH_u}{\partial t}$ as the main vector field and $\vfS(s, t) = \frac{\partial \bfH_u}{\partial s}$ as the variational field. For a fixed $t$, the variational curve $\gamma_t(s) = \bfH_u(s, t)$ has a length defined as
\[
L_u(t) = \int_0^\delta \sqrt{\langle \vfS(s, t), \vfS(s, t) \rangle} ds.
\]
Using the first variation formula (Theorem~\ref{thm:chap2-variation-first}), the first derivative of $L_u(t)$ is
\[
L_u'(0) = \llangle \vfT(0, \delta), \vfS(0, \delta) \rrangle - \llangle \vfT(0, 0), \vfS(0, 0) \rrangle.
\]
We note that $\vfT(0, \delta) = \vfV(u)$, $\vfT(0, 0) = \vfV(x)$, $\vfS(0, \delta) = \Vec{n}(u)$, and $\vfS(0, 0) = \Vec{m}(u)$. Thus, to prove the claim in~\eqref{eq:chap4-to-be-claim}, it suffices to show $L_u'(0) \leq \iota$.
To this end, we compute the second derivative of $L_u(t)$, which is
\[
L_u''(t) = \frac{d^2}{dt^2} \int_0^\delta \sqrt{\llangle \vfS(s, t), \vfS(s, t) \rrangle} ds = \int_0^\delta \frac{d^2}{dt^2} \sqrt{\llangle \vfS(s, t), \vfS(s, t) \rrangle} ds.
\]
Expanding further, we have
\begin{align*}
L_u''(t) = &\int_0^\delta \left[-\frac{1}{\|\vfS|^3} \llangle \nabla_\vfT \vfS, \vfS \rrangle^2 + \frac{1}{\|\vfS\|} \llangle \nabla_\vfT \vfS, \nabla_\vfT \vfS \rrangle ds \right] \\
& + \int_0^\delta \frac{1}{\|S\|} \llangle \nabla_\vfT \nabla_\vfT \vfS, \vfS \rrangle  ds.
\end{align*}

Since the main curve $\gamma_s(t)$ is a geodesic, $\vfS(s,t)$ is a Jacobi field along $\gamma_s(t)$. Substituting the Jacobi field equation~\eqref{eq:chap4-jacobi-eq}, we obtain
\[
L_u''(t) = \int_0^\delta -\frac{1}{\|\vfS\|^3} \llangle \nabla_\vfT \vfS, \vfS \rrangle^2 + \frac{1}{\|\vfS\|} \llangle \nabla_\vfT \vfS, \nabla_\vfT \vfS \rrangle - \frac{1}{\|\vfS\|} \mathfrak{R}(\vfT, \vfS, \vfS, \vfT) ds.
\]
Using the Cauchy-Schwarz inequality
\[
-\langle \nabla_\vfT \vfS, \vfS \rangle^2 \geq -\|\vfS\|^2 \|\nabla_\vfT \vfS\|^2,
\]
we obtain
\[
L_u''(t) \geq \int_0^\delta - \frR(\vfT, \vfS, \vfS, \vfT)  ds.
\]
For further analysis, we discuss in two cases on the sectional curvature upper bound $\ovka$. We first consider the case for $\ovka\le 0$. When the sectional curvature $\ovka \leq 0$, we have$-\frR(\vfT, \vfS, \vfS, \vfT) \geq 0$. Hence, we have
\[
L_u''(t) \geq 0.
\]
In this case, $L_u(t)$ is a convex function with respect to $t$. 

Since the variational curve $\gamma_s(0)$ corresponds to the geodesic $\xi(s)$, and $\gamma_s(1)$ corresponds to image $\phi(\xi(s))$ under the isometry $\phi$, we have
\[
L_u(0) = L_u(1).
\]
By convexity, it follows
\[
L_u'(0) \leq 0 = \frac{1}{2} \pi^2 \iota \delta,
\]
proving the case $\ovka \leq 0$.

Then we consider the case where $\ovka >0$. For $\ovka > 0$, the curvature term $-\frR(\vfT, \vfS, \vfS, \vfT)$ provides the following bound
\begin{align}\label{eq:chap4-claim-upper-bound}
    L_u''(t) \geq -\ovka \int_0^\delta \|\vfT\|^2 \|\vfS\|^2 ds \geq -\ovka D^2 \int_0^\delta \|\vfS\| \, ds.
\end{align}

Then we try to estimate the norm $\|\vfS(s,t)\|$ in $[0,\delta] \times [0,1]$. We separate the Jacobi field
	\begin{align*}
	    \vfS(s,t) = \vfS_0(s,t) + \vfS_1(s,t)
	\end{align*}
	over the geodesic $\gamma_s(t)$ for every $t\in [0,1]$, where $\vfS_i(s,t)$ is also a Jacobi field with condition $\vfS_i(s,i) = \vfS(s,i)$ and $S_i(s,1-i) = 0$. We estimate $\| \vfS_i(s,t)  \|$ with Jacobi comparison theorem~\eqref{thm:chap4-jfc}. W.l.o.g., we set $i=0$.
	
	Since all sectional curvature of $\M$ is bounded below by $\unka'$, we have
	\begin{align}\label{eq:chap4-claim-jfc-low}
	    \|\vfS_0(s,t)\| \le \mathbf s(\unka', t\|\vfT(s,t)\|) \| \dot \vfS_0(s,0)\|.
	\end{align}
	Also, since all sectional curvature of $\M$ is bounded above by $\ovka$, we have
	\begin{align}\label{eq:chap4-claim-jfc-up}
	    1 = \|\vfS_0(1,s)\| \ge \mathbf S(\ovka, \|\vfT(s,t)\|) \| \dot \vfS_0(s,0)\|.
	\end{align}
	Putting \eqref{eq:chap4-claim-jfc-low} and \eqref{eq:chap4-claim-jfc-up} together, we have
	\begin{align*}
	    \| \vfS_0(s,t) \| \le \frac{\mathbf s(\unka', t\|\vfT(s,t)\|) }{\mathbf S(\ovka, \|\vfT(s,t)\|)}.
	\end{align*}
	With the condition $t\|\vfT(s,t)\| \le \|\vfT(s,t)\| \le D$, we have
    \begin{align*}
         \| \vfS_0(s,t) \| \le \frac{\mathbf s(\unka',D) }{\mathbf S(\ovka,D)} = \frac{1}{2}\iota.
    \end{align*}
    Then we finally get
    \begin{align}\label{eq:chap4-claim-norm}
        \|\vfS(t,s)\| = \|\vfS_0(t,s)\| + \|\vfS_1(t,s)\| \le \frac{1}{2}\iota +\frac{1}{2}\iota = \iota.
    \end{align}

    Putting \eqref{eq:chap4-claim-norm} into \eqref{eq:chap4-claim-upper-bound}, we have
    \begin{align}
        L_u^{\prime\prime}(t) & \ge -\ovka D^2 \int_0^\delta \|\vfS\| ds \nonumber \\
                              & \ge -\ovka D^2 \iota \delta \nonumber \\
                              & \ge - \pi^2 \iota \delta.
    \end{align}
    Hence, by the mean value theorem there exists a $t \in (0,1)$ such that
    \begin{align}
        L_u(1)   & = L_u(0) + L_u^\prime(0) + \frac{1}{2} L_u^{\prime\prime}(t) \nonumber\\
                 & \ge L_u(0) + L_u^\prime(0) - \frac{1}{2} \pi^2 \iota \delta.
    \end{align}
    With $L_u(1) = L_u(0)$, we have
    \begin{align}
        L_u^\prime(0) \le \frac{1}{2} \pi^2 \iota \delta,
    \end{align}
    which complete our proof of~\eqref{eq:chap4-to-be-claim}. \hfill$\square$

\subsection{Proof of Theorems~\ref{thm:chap4-1-ban-cvx} and~\ref{thm:chap4-1-ban-scvx}}
Lemma~\ref{lemma:chap4-diff-hat} describes the proximity of the regret bound between the smoothed loss $\hat{\bff}_t(y_t)$ and the true loss $\bff_t(y_t)$.

\begin{lemma}\label{lemma:chap4-diff-hat}
  If the function $\bff_t$ is $G$-gsc-Lipschitz for any $t \in [T]$, then the expected regret of R-1-BAN satisfies:
  \begin{align*}
      \E[\Reg(T)] \le \E\Big[ \sum_{t=1}^{T} \hat{\bff}_t(y_t) \Big] - \min_{x \in (1-\tau)\K} \sum_{t=1}^{T} \hat{\bff}_t(x) + 3\delta G T + \tau D G T.
  \end{align*}
  \end{lemma}
  \begin{proof}
  Let $x_\tau^*$ denote the optimal strategy for the offline optimization problem in $(1-\tau)\K$, i.e., $ x_\tau^* = \min_{x \in (1-\tau)\K} \sum_{t=1}^T \bff_t(x) $. Then the expected regret can be rewritten as
  \begin{align*}
      \mathbb{E}[\Reg(T)] &= \sum_{t=1}^{T} \E\Big[ \bff_t(x_t) - \bff_t(x^*) \Big] \\
      &= \E\Big[ \sum_{t=1}^{T} (\bff_t(x_t) - \bff_t(y_t)) \Big] + \E\Big[ \sum_{t=1}^{T} (\bff_t(y_t) - \hat{\bff}_t(y_t)) \Big] \\
      &\quad + \E\Big[ \sum_{t=1}^{T} (\hat{\bff}_t(y_t) - \hat{\bff}_t(x_\tau^*)) \Big] + \E\Big[ \sum_{t=1}^{T} (\hat{\bff}_t(x_\tau^*) - \bff_t(x_\tau^*)) \Big] \\
      &\quad + \E\Big[ \sum_{t=1}^{T} (\bff_t(x_\tau^*) - \bff_t(x^*)) \Big].
  \end{align*}
  
  The $G$-gsc-Lipschitz condition of $\bff_t$ provides
  \begin{align*}
    \begin{cases}
      \bff_t(x_t) - \bff_t(y_t) \leq \delta G, \\
      \bff_t(y_t) - \hat{\bff}_t(y_t)\leq \delta G, \\
      \hat{\bff}_t(x_\tau^*) - \bff_t(x_\tau^*) \leq \delta G,
    \end{cases}
    \end{align*}
  so we obtain
  \begin{align}\label{eq:chap-prox-diff-1}
      \mathbb{E}[\Reg(T)] \leq \E\Big[ \sum_{t=1}^{T} (\hat{\bff}_t(y_t) - \hat{\bff}_t(x_\tau^*)) \Big] + \E\Big[ \sum_{t=1}^{T} (\bff_t(x_\tau^*) - \bff_t(x^*)) \Big] + 3\delta G T.
  \end{align}
  
  Using the definition of the shrinkage set $ (1-\tau)\K = \{ \exp_p((1-\tau)u) \mid u = \expinv{p}{x} \in \K \} $, we deduce
  \begin{align*}
      \min_{x \in (1-\tau)\K} \sum_{t=1}^T \bff_t(x) &= \min_{x \in \K} \sum_{t=1}^T \bff_t\left(\exp_p((1-\tau)\expinv{p}{x})\right) \\
      &\leq \min_{x \in \K} \Big( \sum_{t=1}^T \bff_t(x) + \tau D G T \Big) \\
      &\leq \tau D G T + \min_{x \in \K} \sum_{t=1}^T \bff_t(x).
  \end{align*}
  Thus, we have
  \begin{align}\label{eq:chap-prox-diff-2}
      \sum_{t=1}^{T} (\bff_t(x_\tau^*) - \bff_t(x^*)) \leq \tau D G T.
  \end{align}
  
  Combining \eqref{eq:chap-prox-diff-1} and \eqref{eq:chap-prox-diff-2}, we conclude
  \begin{align*}
      \mathbb{E}[\Reg(T)] \leq \E\Big[ \sum_{t=1}^{T} (\hat{\bff}_t(y_t) - \hat{\bff}_t(x_\tau^*)) \Big] + 3\delta G T + \tau D G T.
  \end{align*}
  This completes the proof of Lemma \ref{lemma:chap4-diff-hat}.
\end{proof}
\noindent\textit{Proof of Theorem~\ref{thm:chap4-1-ban-cvx}.}  
First,   the iteration rule for $ y_t $ gives
\begin{align*}
y_{t+1} &= \opC_{(1-\tau)\K} \circ \proj_\K \left( \exp_{y_t} (\eta_t \bfg_t) \right)\\
  &= \opC_{(1-\tau)\K} \circ \proj_\K \left( \exp_{y_t}\left(\frac{D}{C\sqrt{\zeta(\unka, D)T}} \bfg_t\right)\right)\\
  &= \opC_{(1-\tau)\K} \circ \proj_\K \left( \exp_{y_t}\left(\frac{D}{\frac{\bfS_\delta}{\bfV_\delta}C\sqrt{\zeta(\unka, D)T}} \left(\frac{\bfS_\delta}{\bfV_\delta} \bfg_t\right)\right)\right).
\end{align*}

From the definition of $ \bfg_t $, we know
\[
\bfg_t = \bff_t(x_t) \frac{\expinv{y_t}{x_t}}{\|\expinv{y_t}{x_t}\|}.
\]
According to Lemma \ref{lemma:chap4-one-ban-est}, we have
\[
\E\left[\frac{\bfS_\delta}{\bfV_\delta} \bfg_t \mid y_t\right] = \nabla \hat{\bff}_t(y_t), \quad \E\left[\left\|\frac{\bfS_\delta}{\bfV_\delta} \bfg_t \right\|\right] \leq \frac{\bfS_\delta}{\bfV_\delta} C.
\]
Next, from Lemma~\ref{lemma:chap4-sub-covexity}, the smoothed loss function $ \hat{\bff}_t $ is 
\[\left( 2 \rho \delta G + (n + n |\unka^\prime| \delta^2) \pi^2 \iota G \delta \right)-\]
-sub gsc-convex. Moreover, for any $ x \in \K $ and $ y \in (1-\tau)\K $, Lemma~\ref{lemma:chap4-contraction} gives
\[
d^2(\opC_{(1-\tau)\K}(x), y) - d^2(x, y) \leq 2 \tau D^2.
\]

Thus, the iteration rule for $ y_t $ corresponds to the case in~\eqref{eq: update rule positive} under the following settings
\[
\begin{cases}
\calS = (1-\tau)\K \\
\tilde{G} = C \frac{\bfS_\delta}{\bfV_\delta} \\
h_t = \frac{\bfS_\delta}{\bfV_\delta} \bfg_t \\
\opH = \opC_{(1-\tau)\K} \\
\lambda_1 = \left(2 \rho \delta G + (n + n |\unka^\prime| \delta^2) \pi^2 \iota G \delta\right) \\
\lambda_2 = 2 \tau D^2.
\end{cases}
\]
From Lemma \ref{lemma:chap3-edgsc-cvx}, we have
\begin{align*}
& \E\left[\sum_{t=1}^T \hat\bff_t(y_t)\right] - \min_{x \in (1-\tau)\K} \sum_{t=1}^T \hat\bff_t(x) \\ \leq & \frac{\bfS_\delta}{\bfV_\delta} DC \left( \sqrt{\zeta(\unka, D)T} + \frac{\tilsigma(\ovka, 2D)}{2\sqrt{\zeta(\unka, D)}} \sqrt{T} \right) \\
&+ \left( 2 \rho \delta G + (n + n |\unka^\prime| \delta^2) \pi^2 \iota G \delta \right) T + 2 \tau D^2 T.
\end{align*}

Using the condition $ \frac{\bfS_\delta}{\bfV_\delta} \leq \frac{n}{\delta} + n |\unka^\prime| \delta $ from Lemma \ref{lemma:chap4-sav}, we get
\begin{align*}
& \E\left[\sum_{t=1}^T \bff_t(y_t)\right] - \min_{x \in (1-\tau)\K} \sum_{t=1}^T \bff_t(x) \\ 
\leq & \frac{n}{\delta} DC \left( \sqrt{\zeta(\unka, D)T}  + \frac{\tilsigma(\ovka, 2D)}{2\sqrt{\zeta(\unka, D)}} \sqrt{T} \right) \\ 
&+ \left( 2 \rho \delta G + (n + n |\unka^\prime| \delta^2) \pi^2 \iota G \delta \right) T + 2 \tau D^2 T.
\end{align*}

Applying Lemma \ref{lemma:chap4-diff-hat} to the above inequality, we derive
\begin{align*}
& \E[\Reg(T)] \\ 
\leq & \frac{n}{\delta} DC \left( \sqrt{\zeta(\unka, D)T} + \frac{\tilsigma(\ovka, 2D)}{2\sqrt{\zeta(\unka, D)}} \sqrt{T} \right) \\
&+ 3\delta G T + \tau D G T + \left( 2 \rho \delta G + (n + n |\unka^\prime| \delta^2) \pi^2 \iota G \delta \right) T + 2 \tau D^2 T.
\end{align*}

Finally, substituting $ \tau = \frac{\delta}{r\theta} $ and $ \delta = T^{-1/4} $, we obtain
\begin{align*}
& \E[\Reg(T)] \\
\leq & \left(n |\unka^\prime| DC \left( \sqrt{\zeta(\unka, D)} + \frac{\tilsigma(\ovka, 2D)}{2\sqrt{\zeta(\unka, D)}}\right) + n |\unka^\prime| \pi^2 \iota G \right) T^{1/4} \\ 
& + \Bigg( nDC \left( \sqrt{\zeta(\unka, D)} + \frac{\tilsigma(\ovka, 2D)}{2\sqrt{\zeta(\unka, D)}} \right) \\
&\qquad \qquad \qquad + 3G + \frac{DG + 2D^2}{r\theta} + 2\rho G + n \pi^2 \iota G \Bigg) T^{3/4}.
\end{align*}

This completes the proof of Theorem \ref{thm:chap4-1-ban-cvx}. $\hfill \square$

\medskip

\noindent\textit{Proof of Theorem~\ref{thm:chap4-1-ban-scvx}.} 
Similar to the proof of Theorem~\ref{thm:chap4-1-ban-cvx}, the iteration rule for $ y_t $ corresponds to the case in~\eqref{eq: update rule positive strong} under the following settings
\begin{align*}
\begin{cases}
    \calS&=(1-\tau)\K\\
    \tilde G &=  C \frac{\bfS_\delta}{\bfV_\delta}\\
    \nu& = \frac{B \bfV_\delta}{\bfS_\delta}\\
    h_t&=\frac{\bfS_\delta}{\bfV_\delta}\bfg_t\\
    \opH&=\opC_{(1-\tau)\K}\\
    \lambda_3 &= \left(2 \rho \delta G + 2 D\mu\delta +(n + n |\unka^\prime| \delta^2) \pi^2 \iota G\delta \right)\\
    \lambda_2 &=  2 \tau D^2. 
\end{cases}
\end{align*}
From Lemma \ref{lemma:chap3-egd-scvx}, we have
\begin{align*}
    & \E\Big[ \sum_{t=1}^{T} (\hat{\bff}_t(y_t) - \hat{\bff}_t(x_\tau^*)) \Big] \\
    \leq & \frac{1}{2\mu} (\zeta(\unka, D) + \tilsigma(\ovka, 2D)) \frac{B \bfV_\delta}{\bfS_\delta} \left(\frac{\bfS_\delta}{\bfV_\delta}\right)^2 C^2 (1 + \log(T+c_0)) \\
    & + \frac{D^2 \mu c_0}{2} + 2\delta \rho G T + 2D\mu \delta T + 2\tau D^2 T + (n + n |\unka^\prime| \delta^2) \pi^2 \iota G \delta T.
\end{align*}
Using $ \frac{\bfS_\delta}{\bfV_\delta} \leq B $, it follows that
\begin{align*}
  &  \E\Big[ \sum_{t=1}^{T} (\hat{\bff}_t(y_t) - \hat{\bff}_t(x_\tau^*)) \Big]  \\
    & \leq  \frac{D^2 \mu c_0}{2} + \frac{1}{2\mu} (\zeta(\unka, D) + \tilsigma(\ovka, 2D)) B^2 C^2 (1 + \log(T+c_0)) \\
    & + 2\delta \rho G T + 2D\mu \delta T + 2\tau D^2 T + (n + n |\unka^\prime| \delta^2) \pi^2 \iota G \delta T.
\end{align*}
Using the inequality $ B^2 = \left(\frac{n}{\delta} + n |\unka^\prime| \delta \right)^2 \leq 2 \left( \frac{n^2}{\delta^2} + n^2 |\unka^\prime|^2 \delta^2 \right) $, we have
\begin{align*}
&      \E\Big[ \sum_{t=1}^{T} (\hat{\bff}_t(y_t) - \hat{\bff}_t(x_\tau^*)) \Big]   
\leq   \frac{D^2 \mu c_0}{2} + 2\tau D^2 T + 2\delta \rho G T + 2D\mu \delta T \\
     &\ \ \ + (n + n |\unka^\prime| \delta^2) \pi^2 \iota G \delta T \\
     & \ \ \ + \frac{1}{\mu} (\zeta(\unka, D) + \tilsigma(\ovka, 2D)) \left( \frac{n^2}{\delta^2} + n^2 \unka^{\prime2} \delta^2 \right) C^2 (1 + \log(T+c_0)).
\end{align*}
From Lemma~\ref{lemma:chap4-diff-hat}, we have
\begin{align}\label{eq:chap4-one-scvx-regsc-1}
&\E[\Reg(T)] 
\leq \frac{D^2 \mu c_0}{2} \nonumber  \\
&\ \ \ + \frac{1}{\mu} (\zeta(\unka, D) + \tilsigma(\ovka, 2D)) \left( \frac{n^2}{\delta^2} + n^2 \unka^{\prime2} \delta^2 \right) C^2 (1 + \log(T+c_0)) \nonumber \\ 
     & \ \ \ + 2\delta \rho G T + 2D\mu \delta T + (n + n |\unka^\prime| \delta^2) \pi^2 \iota G \delta T \nonumber \\
     &\ \ \  + 3\delta G T + \tau D G T + 2\tau D^2 T.
\end{align}
Substituting $ \tau = \frac{\delta}{r\theta} $ and $ \delta = \sqrt[3]{\frac{nC(1+\log(T+c_0))}{T}} $ into~\eqref{eq:chap4-one-scvx-regsc-1}, we have
\begin{align*}
&\E[\Reg(T)] \\
\leq & \frac{D^2 \mu c_0}{2} + \frac{1}{\mu} (\zeta(\unka, D) + \tilsigma(\ovka, 2D)) n^{\frac{4}{3}} C^{\frac{4}{3}} (1+\log(T+c_0))^{\frac{1}{3}} T^{\frac{2}{3}} \\
& + \frac{1}{\mu} (\zeta(\unka, D) + \tilsigma(\ovka, 2D)) C^{\frac{8}{3}} n^{\frac{8}{3}} \unka^{\prime2} D (1+\log(T+c_0))^{\frac{4}{3}} T^{-\frac{1}{3}} \\
& + \left(2 \rho G + 3G + \frac{DG}{r\theta} + \frac{2D^2}{r\theta} + 2D\mu \right) n^{\frac{1}{3}} C^{\frac{1}{3}} (1+\log(T+c_0))^{\frac{1}{3}} T^{\frac{2}{3}} \\
& + (n \pi^2 \iota G + n |\unka^\prime| \delta^2 \pi^2 \iota G) n^{\frac{1}{3}} C^{\frac{1}{3}} (1+\log(T+c_0))^{\frac{1}{3}} T^{\frac{2}{3}}.
\end{align*}

Using $ \delta < D $, $ \delta G < 2C $, and the inequality
\begin{align*}
&\max_{T \geq 1} \sqrt[3]{\frac{(1+\log(T+c_0))^4}{T}} \\ 
&=  \max_{T \geq 1} \sqrt[3]{\frac{(1+\log(T+c_0))^4}{T+c_0}} \frac{T+c_0}{T}\\
&\leq 4(c_0+1),
\end{align*}
we get
\begin{align*}
         & \E[\Reg(T)]  
    \leq   \frac{D^2 \mu c_0}{2} \\ 
        & \ \ \ + \frac{4(c_0+1)}{\mu} (\zeta(\unka, D) + \tilsigma(\ovka, 2D)) C^{\frac{8}{3}} n^{\frac{8}{3}} |\unka'|^{2} D \\
        &\ \ \  + \frac{1}{\mu} (\zeta(\unka, D) + \tilsigma(\ovka, 2D)) n^{\frac{4}{3}} C^{\frac{4}{3}} (1+\log(T+c_0))^{\frac{1}{3}} T^{\frac{2}{3}} \\
        &\ \ \  + \left(2 \rho G + 3G + \frac{DG}{r\theta} + \frac{2D^2}{r\theta} + 2D\mu \right) n^{\frac{1}{3}} C^{\frac{1}{3}} (1+\log(T+c_0))^{\frac{1}{3}} T^{\frac{2}{3}} \\
        &\ \ \  + \left(n^{\frac{4}{3}} C^{\frac{1}{3}} \pi^2 \iota G + 2n^{\frac{4}{3}} C^{\frac{4}{3}} |\unka^\prime| D^2 \pi^2 \iota \right) (1+\log(T+c_0))^{\frac{1}{3}} T^{\frac{2}{3}},
\end{align*}
which completes the proof. \hfill$\square$

\section{Two-point Bandit Feedback}
In this section, we consider Riemannian online optimization with two-point bandit feedback. It turns out that, the one-point gradient estimator can be extended to the two-point bandit case with tighter variance, provided that the manifold $\M$ is a symmetric manifold.

\begin{definition}
A Riemannian manifold $\M$ is called a symmetric manifold if, for any $x \in \M$, there exists a symmetry $s_x \in G$ such that $x$ is an isolated fixed point of $s_x$.  
\end{definition}
Now we introduce some properties of symmetric manifolds.
\begin{lemma}\label{lemma:chap4-symmerty-prop}
Suppose $\M$ is a complete, simply connected symmetric manifold. Then, we have
\begin{itemize}
    \item [(i)] $\M$ is a homogeneous manifold.
    \item [(ii)] The differential of $s_x$ in $T_x\M$ is $-\text{Id}$.
\end{itemize}
\end{lemma}

Lemma~\ref{lemma:chap4-symmerty-prop} implies that for any $\vfX \in T_x\M$, the differential of $s_x$ maps $\vfX$ to $-\vfX$. Since the isometry $s_x$ preserves geodesics, it maps $\exp_x(\vfX)$ to $\exp_x(-\vfX)$. This observation indicates that the {\em minus} map
\begin{align}
    \ominus x := \exp_y(-\expinv{y}{x})
\end{align}
defines an isometry on $\M$. The minus map serves as a key tool in developing the two-point bandit gradient estimator on Riemannian manifolds, as detailed in the following lemma.
\begin{lemma}\label{lemma:chap4-two-ban-est}
  Suppose $\M$ is a symmetric manifold, $\bff:\M \to \R$ is a function with bound $C$, and $x\in\M$. Denote 
      \[ \tilde\bfg(u) = \frac{1}{2}\left(\bff(u) - \bff(\ominus u)\right) \frac{\expinv{x}{u}}{\|\expinv{x}{u}\|}. \]
  Then for a fixed $\delta > 0$, the following statements hold.
  \begin{itemize}
      \item [(i)] If $u$ is uniformly chosen from $\calS_\delta(x)$, then $\frac{\bfS_\delta}{\bfV_\delta} \bfg(u)$ is an unbiased estimator of $\nabla \hat \bff(x)$, i.e., for any $x \in \M$, we have  \[ \E_{u\in \calS_\delta(x) } \left[\frac{\bfS_\delta}{\bfV_\delta} \tilde\bfg(u) \Big|x  \right]  = \nabla \hat{\bff}(x). \]
      \item [(ii)] If the sectional curvature of $\M$ is bounded lower by $\unka$, then the estimator $\frac{\bfS_\delta}{\bfV_\delta} \bfg(u)$ is bounded, i.e.,
      \[ \E_{u\in \calS_\delta(x) } \left[ \left\| \frac{\bfS_\delta}{\bfV_\delta} \bfg \right\| \Big|x \right] \le \frac{\bfS_\delta}{\bfV_\delta} C \le nG(1+|\unka^\prime| \delta^2), \] where $\unka^\prime = \min \{ \unka, 0 \}$.
  \end{itemize}
\end{lemma}
\begin{proof}
We first prove part (i). Since $\M$ is a homogeneous manifold, by Lemma \ref{lemma:chap4-one-ban-est}, we have
\begin{align}\label{eq:chap4-two-ban-positive}
  \nabla \hat{\bff}(x)  =& \frac{\bfS_\delta}{\bfV_\delta} \E_{u \in \calS_\delta(x)} \Big[\bff(u) \frac{\expinv{x}{u}}{\|\expinv{x}{u}\|} \Big] \nonumber \\
                        =& \frac{1}{\bfV_\delta} \int_{\calS_\delta(x)} \bff(u) \frac{\expinv{x}{u}}{\|\expinv{x}{u}\|} \omega_{\calS_\delta(x)}.  
\end{align}
Using the substitution rule for integration again and substituting $ u $ with the minus $ \ominus u $, we obtain
\begin{align*}
\nabla \hat{\bff}(x) = \frac{1}{\bfV_\delta} \int_{\calS_\delta(x)} \bff(\ominus u) \frac{-\expinv{x}{u}}{\|-\expinv{x}{u}\|} (\ominus u)^* \omega_{\calS_\delta(x)}.
\end{align*}
Since $ \ominus u $ defines an isometric isomorphism, as stated in Lemma~\ref{lemma:chap4-symmerty-prop}, we know that $ (\ominus u)^* \omega_{\calS_\delta(x)} = \omega_{\calS_\delta(x)} $. Hence, we have
\begin{align}\label{eq:chap4-two-ban-minus}
\nabla \hat{\bff}(x) =& \frac{1}{\bfV_\delta} \int_{\calS_\delta(x)} -\bff(\ominus u) \frac{\expinv{x}{u}}{\|\expinv{x}{u}\|} \omega_{\calS_\delta(x)} \nonumber \\
=& \frac{\bfS_\delta}{\bfV_\delta} \E_{u \in \calS_\delta(x)} \Big[-\bff(\ominus u) \frac{\expinv{x}{u}}{\|\expinv{x}{u}\|} \Big].
\end{align}
Combining~\eqref{eq:chap4-two-ban-positive} and~\eqref{eq:chap4-two-ban-minus}, we find
\begin{align*}
2 \nabla \hat{\bff}(x) = & \frac{\bfS_\delta}{\bfV_\delta} \E_{u \in \calS_\delta(x)} \Big[\bff(u) \frac{\expinv{x}{u}}{\|\expinv{x}{u}\|} \Big] \\ 
& + \frac{\bfS_\delta}{\bfV_\delta} \E_{u \in \calS_\delta(x)} \Big[-\bff(\ominus u) \frac{\expinv{x}{u}}{\|\expinv{x}{u}\|} \Big].
\end{align*}
Simplifying further, we conclude that
\begin{align*}
2 \nabla \hat{\bff}(x) = & \frac{\bfS_\delta}{\bfV_\delta} \E_{u \in \calS_\delta(x)} \Big[(\bff(u) - \bff(\ominus u)) \frac{\expinv{x}{u}}{\|\expinv{x}{u}\|} \Big] \\ 
= & 2\frac{\bfS_\delta}{\bfV_\delta} \E_{u \in \calS_\delta(x)} [\tilde{\bfg}(u)],
\end{align*}
which completes the proof of (i).

Next, we prove (ii). Note that
\[
\E_{u \in \calS_\delta(x)} \Big[\frac{\bfS_\delta}{\bfV_\delta} \|\tilde{\bfg}(u)\|\Big] \leq \frac{\bfS_\delta}{2\bfV_\delta} |\bff(u) - \bff(\ominus u)| \leq \frac{\bfS_\delta}{2\bfV_\delta}  2G\delta.
\]
With the inequality $\frac{\bfS_\delta}{\bfV_\delta} \leq \frac{n}{\delta} + n|\unka^\prime| \delta$ from Lemma~\ref{lemma:chap4-sav}, we get
\[
\E_{u \in \calS_\delta(x)} \Big[\frac{\bfS_\delta}{\bfV_\delta} \|\tilde{\bfg}(u)\|\Big] \leq \frac{1}{2} \Big(\frac{n}{\delta} + n|\unka^\prime| \delta\Big) \cdot 2G\delta = nG(1 + |\unka^\prime| \delta^2).
\]
This completes the proof of (ii), and thus we complete the proof of Lemma \ref{lemma:chap4-two-ban-est}. 
\end{proof}
With the two-point gradient estimator, we present the Riemannian two-point bandit algorithm (R-2-BAN) as follows.

\begin{mybox}{ Riemannian Two-point Bandit  Algorithm (R-2-BAN)}
 {\bf Initialize} Riemannian manifold $\M$, number of iterations $T$, step size $\eta$, parameters $\delta, \tau$, center point $p \in \K$, initial point $y_1 \in \K$.
  
  \medskip
  
  For $t=1,2,\dots,T$, the learner   DO
  \begin{itemize}
  \item Sample a point $x_{t,1}$ uniformly at random from the geodesic ball $\mathcal{S}_\delta(y_t)$ centered at $y_t$, and set $x_{t,2} = \ominus x_{t,1}$;
  \item Execute decision $x_{t,1}$ and $x_{t,2}$ and observe the loss $\bff_t(x_{t,1})$ and $\bff_t(x_{t,2})$ from bandit feedback;
  \item Compute the update direction
      \[
       \tilde\bfg_t =\frac{1}{2} \big( (\bff_t(x_{t,1})- (\bff_t(x_{t,2})\big) \frac{\expinv{y_t}{x_{t,1}}}{\|\expinv{y_t}{x_{t,1}}\|};
       \]
  \item Update $y_{t+1}$ as follows:
      \[
      \begin{cases}
          \tilde{y}_{t+1} = \exp_{y_t}(-\eta \tilde\bfg_t), \\
          y_{t+1} = \opC_{(1-\tau)\K} \left( \proj_{\K}(\tilde{y}_{t+1}) \right),
      \end{cases}
      \]
      where $\proj_\K(x)$ denotes the Riemannian projection of $x$ onto $\K$, and $\opC_{(1-\tau)\K}$ is the contraction mapping defined in~\eqref{eq:chap4-contraction}.
  \end{itemize}
  \tcblower
\end{mybox}
The regret bounds of the R-2-BAN is established in Theorem~\ref{thm:chap4-two-ban-reg} \begin{theorem}\label{thm:chap4-two-ban-reg}
        Suppose Assumptions~\ref{asm:chap4-curvature-bound}-\ref{asm:chap4-value-bound} hold and $\M$ is a homogeneous Riemannian manifold. Let $\zeta(\kappa,D), \tilsigma(\kappa,D)$ be as defined in Table~\ref{table:chap4-notation}, $\unka^\prime = \min\{\unka,0\}$, 
\begin{align*}
\iota = 
\begin{cases}
0, & \ovka \le 0; \\
\frac{2 \mathbf{s}(\unka^\prime, D)}{\mathbf{S}(\ovka, D)}, & \ovka > 0,
\end{cases}
\quad \text{and } \theta = \frac{\mathbf{S}(\ovka,D+r)}{\mathbf{s}(\unka,D+r)}.
\end{align*}
        \begin{itemize}
            \item [(i)]Setting $\tau = \frac{\delta}{r\theta}$, $\delta = T^{-\frac{1}{2}} $, and $ \eta = \frac{D}{\delta G \sqrt{\zeta(\unka,D)T}} $. the regret bound of the R-2-BAN algorithm is given by
            \begin{align*}
                & \E[{\Reg}(T)] \\
                \le & (\frac{1}{2}n|\unka^\prime| DG(\sqrt{(\zeta(\unka,D)} +  \frac{ \tilsigma(\ovka,2D)}{2\sqrt{\zeta(\unka,D)}}) + n |\unka^\prime| \pi^2 \iota G)T^{-\frac{1}{2}} \\
                & \quad + \Big (nDG(\sqrt{(\zeta(\unka,D)} +  \frac{ \tilsigma(\ovka,2D)}{2\sqrt{\zeta(\unka,D)}}) + 3G  \\ &  \qquad \qquad  + \frac{DG+2D^2}{r\theta} + 2\rho G + n \pi^2 \iota G \Big )\sqrt{T}.
            \end{align*}
            \item [(ii)] Suppose that $\bff_t$ are $\mu$-strongly gsc-convex functions for all $t\in [T]$. Setting $c_0 \ge \frac{B \delta G}{\mu D} $, {$\tau = \frac{\delta}{r\theta}$}, $\delta = \frac{1+\log (T+c_0)}{T}$, and step size $\eta = \frac{B}{\mu (t+c_0)} $ the regret bound of the R-2-BAN algorithm is given by
            \begin{align*}
                 & \E[\Reg(T)] \\ 
                 \le &  \frac{D^2\mu c_0}{2} + 3(c_0+1)n^2 |\unka'|^{2} G^2\frac{\zeta(\unka, D) + \tilsigma(\ovka,2D) }{2\mu} \\
                 &\ \ \ +\frac{3(c_0+1) n |\unka^\prime| \pi^2\iota G}{2}\\
                 & \ \ \ + \Bigg( \frac{\zeta(\unka, D) + \tilsigma(\ovka,2D) n^2 G^2 }{\mu} \\ 
                 &  \ \ \ + 3G +{  \frac{DG+2D^2}{r\theta} } + 2\rho G + 2\mu D \Bigg) (1+\log(T+c_0)). 
            \end{align*}
        \end{itemize}

\end{theorem}
    Theorem~\ref{thm:chap4-two-ban-reg} demonstrates that the R-2-BAN algorithm can achieve regret bounds of $\calO(\sqrt{T})$ and $\calO(\log T)$, improving upon the regret bounds of the Riemannian one-point bandit algorithm. Moreover, it matches the same order of time horizon as in the full-information setting. This improvement aligns with and generalizes the results of two-point bandit online optimization~\cite{agarwal-2010-COLT} in Euclidean spaces.
    
\subsection{Proof of Theorem~\ref{thm:chap4-two-ban-reg}}
We first prove (i). The iteration rule for $ y_t $ in the R-2-BAN algorithm corresponds to the case in~\eqref{eq: update rule positive} under the following settings
\begin{align*}
\begin{cases}
    \calS &= (1-\tau)\K \\
    \tilde{G} &= \delta G\frac{\bfS_\delta}{\bfV_\delta}  \\
    h_t &= \frac{\bfS_\delta}{\bfV_\delta}\tilde{\bfg}_t  \\
    \opH &= \opC_{(1-\tau)\K}  \\
    \lambda_1 &= 2 \rho \delta G + \big(n + n |\unka^\prime| \delta^2\big) \pi^2 \iota G\delta  \\
    \lambda_2 &= 2 \tau D^2.
\end{cases} 
\end{align*}

From Lemma \ref{lemma:chap3-edgsc-cvx}, we have
\begin{align}\label{eq: 2-bandit regret_1}
    &\nonumber \E\Big[\sum_{t=1}^{T} \bff_t(y_t)\Big] - \min_{x \in (1-\tau)\K} \sum_{t=1}^{T} \bff_t(x) \\
    \le &  \frac{\bfS_\delta}{\bfV_\delta} D\delta G \Big(\sqrt{\zeta(\unka,D)T} + \frac{\tilsigma(\ovka,2D)}{2\sqrt{\zeta(\unka,D)}} \sqrt{T}\Big) \nonumber  \\
    & + \Big(2 \rho \delta G + \big(n + n |\unka^\prime| \delta^2\big) \pi^2 \iota G\delta\Big) T + 2\tau D^2 T.
\end{align}
Applying Lemma~\ref{lemma:chap4-diff-hat} to~\eqref{eq: 2-bandit regret_1} gives us
\begin{align}\label{eq: 2-bandit regret_3}
    \nonumber \E[\Reg(T)] 
    \le &\Big(\frac{n}{\delta} + n|\unka^\prime|\delta\Big) D\delta G \Big(\sqrt{\zeta(\unka,D)T} + \frac{\tilsigma(\ovka,2D)}{2\sqrt{\zeta(\unka,D)}} \sqrt{T}\Big)\\
    & + 3\delta G T + \tau D G T \nonumber\\ 
    & + \Big(2 \rho \delta G + \big(n + n |\unka^\prime| \delta^2\big) \pi^2 \iota G\delta\Big) T + 2\tau D^2 T.
\end{align}
Substituting $ \tau = \frac{\delta}{r\theta} $ and $ \delta = T^{-\frac{1}{2}} $ into~\eqref{eq: 2-bandit regret_3}, we have
\begin{align*}
    \E[{\Reg}(T)]  
    \le &\Big(n|\unka^\prime| DG \Big(\sqrt{\zeta(\unka,D)} + \frac{\tilsigma(\ovka,2D)}{2\sqrt{\zeta(\unka,D)}}\Big) + n |\unka^\prime| \pi^2 \iota G\Big) T^{-\frac{1}{2}} \\
    & + \Big(nDG \Big(\sqrt{\zeta(\unka,D)} + \frac{\tilsigma(\ovka,2D)}{2\sqrt{\zeta(\unka,D)}}\Big) + 3G \\
    &\quad \quad \quad \quad \quad \quad \quad \quad + \frac{DG + 2D^2}{r\theta} + 2\rho G + n \pi^2 \iota G\Big) \sqrt{T}.
\end{align*}
Thus, the proof of (i) is complete.

Next, we consider (ii). For strongly gsc-convex loss functions, the iteration rule for $ y_t $ in the R-2-BAN algorithm corresponds to the case in~\eqref{eq: update rule positive} under the following settings:
\begin{align*}
\begin{cases}
    \calS &= (1-\tau)\K  \\
    \tilde{G} &= \delta G \frac{\bfS_\delta}{\bfV_\delta} \\
    \nu &= \frac{B \bfV_\delta}{\bfS_\delta}  \\
    h_t &= \frac{\bfS_\delta}{\bfV_\delta}\tilde{\bfg}_t  \\
    \opH &= \opC_{(1-\tau)\K} \\
    \lambda_1 &= 2 \rho \delta G + 2 D\mu\delta + \big(n + n |\unka^\prime| \delta^2\big) \pi^2 \iota G\delta  \\
    \lambda_2 &= 2 \tau D^2.
\end{cases}
\end{align*}

From Lemma \ref{lemma:chap3-egd-scvx}, we obtain
\begin{align}\label{eq:chap4-last}
    &\E[\Reg(T)] \\ 
    \nonumber 
    \le &   \E\Big[ \sum_{t=1}^{T}(\hat{\bff}_t(y_t) - \hat{\bff}_t(x_\tau^*))\Big] + 3 \delta G T + \tau D G T \nonumber  \\
    \le &\frac{D^2\mu c_0}{2} \nonumber  \\
    &+ \frac{1}{\mu} \big(\zeta(\unka, D) + \tilsigma(\ovka, 2D)\big)(n^2 + n^2|\unka'|^{2} \delta^4) G^2(1 + \log(T + c_0)) \nonumber \\
    &+ 3 \delta G T + \tau D G T + 2 \delta \rho G T + 2 D\mu \delta T \nonumber \\
    &+ 2\tau D^2 T + \big(n + n |\unka^\prime| \delta^2\big) \pi^2 \iota G\delta T.
\end{align}
Substituting $ \tau = \frac{\delta}{r\theta} $, $ \delta = \frac{1 + \log(T + c_0)}{T} $, and the inequalities
\begin{align*}
    \begin{cases}
        \max_{T \leq 1} \frac{(1 + \log(T + c_0))^5}{T^4} \leq \frac{3}{2}(c_0 + 1), \\
        \max_{T \leq 1} \frac{(1 + \log(T + c_0))^3}{T^2} \leq \frac{3}{2}(c_0 + 1),
    \end{cases}
\end{align*}
into~\eqref{eq:chap4-last}, we have
\begin{align*}
    \E[{\Reg}(T)] \
    &\le  \frac{D^2\mu c_0}{2} + n |\unka^\prime| \pi^2 \iota G \frac{(1 + \log(T + c_0))^3}{T^2} \\
    & \ \ + \frac{1}{\mu} \big(\zeta(\unka, D) + \tilsigma(\ovka, 2D)\big) n^2 \unka^{\prime2} G^2 \frac{(1 + \log(T + c_0))^5}{T^4} \\
    &\ \  + \Big( \frac{1}{\mu} \big(\zeta(\unka, D) + \tilsigma(\ovka, 2D)\big) n^2 G^2 \\ 
    & \ \ \ \  + 3G + \frac{2D^2 + DG}{r\theta} + 2 \rho G + 2 D\mu \Big)(1 + \log(T + c_0)) \\
    &\le \frac{D^2\mu c_0}{2} + \frac{3(c_0 + 1)n^2 \unka^{\prime2} G^2}{2\mu} \big(\zeta(\unka, D) + \tilsigma(\ovka, 2D)\big) \\
    &\ \  + \frac{3(c_0 + 1)n |\unka^\prime| \pi^2 \iota G}{2} \\
    & \ \ + \Big(\frac{1}{\mu} \big(\zeta(\unka, D) + \tilsigma(\ovka, 2D)\big) n^2 G^2 \\ 
    & \ \ \ \ + 3G + \frac{DG + 2D^2}{r\theta} + 2 \rho G + 2 D\mu\Big)(1 + \log(T + c_0)).
\end{align*}
Thus, we complete the proof of (ii), and then the theorem holds.
 
\section{Bibliographical Remarks}
Theorems~\ref{thm:chap4-1-ban-cvx}, \ref{thm:chap4-1-ban-scvx}, and~\ref{thm:chap4-two-ban-reg} are collected from~\cite{wang2023online}. These results extend the work in~\cite{flaxman-2004-one-point, agarwal-2010-COLT} to the Riemannian setting, maintaining the same order with respect to the time horizon $T$ while incorporating curvature-related correction terms.

Bandit optimization for Euclidean online learning was first introduced and studied in~\cite{flaxman-2004-one-point}, which provided a detailed analysis of a one-point bandit algorithm and established regret bounds for convex functions. Building on this, \cite{agarwal-2010-COLT} developed a multi-point bandit algorithm that achieved regret bounds comparable to those in the full-information setting. Further advancements in online bandit learning include the bandit follow-the-regularized-leader method and its variance-reduced variant~\citep{saha2011improved, dekel2015bandit, yang2016optimistic}, ellipsoid method-based algorithms~\citep{hazan2016optimal}, and kernel-based algorithms~\citep{bubeck2021kernel}.

More recently, \cite{maass2022track} studied a zeroth-order online optimization problem on both Euclidean spaces and Hadamard manifolds and provide dynamic regret bounds for strongly gsc-convex function under two-point bandit feedback. Despite this progress, Riemannian online bandit optimization still presents several open problems. For instance, it remains unclear how to construct optimal regret bounds in the Riemannian bandit setting comparable to those achieved in Euclidean space \citep{bubeck2021kernel}.

\chapter{Riemannian Online  Extra Gradient Descent}\label{chap:chap5}
Now, we turn our attention to the achievable dynamic regret for Riemannian online learning. Recall that the dynamic regret  
\begin{align*}
    \dregret(u_1, \dots, u_T) = \sum_{t=1}^T \bff_t(x_t) - \sum_{t=1}^T \bff_t(u_t)
\end{align*}
is mainly evaluated against the following quantities which capture the regularity of the environment:
\begin{itemize}
\item (Path length): $P_T := \sum_{t=2}^{T} d(u_t,u_{t-1})$,
\item (Gradient variation): $V_T:=\sum_{t=2}^{T}\sup_{x\in \K} \|\nabla \bff_t(x) - \nabla \bff_{t-1}(x)\|^2$,
\end{itemize}

In Chapter~\ref{chap:chap3}, we established an $$
\calO((1 + P_T)\sqrt{T})$$ dynamic regret bound for the Riemannian Online Gradient Descent algorithm. Even with prior knowledge of the path length $P_T$ (which is generally unavailable, as the comparator sequence is unknown and can be chosen arbitrarily), the regret bound can only be improved to $\calO(\sqrt{(1 + P_T)T})$.   This indicates that, even with the optimal regret bound, the dynamic regret still depends on $P_T$ and shows no sensitivity to the variance of the loss functions. Fundamentally, the vanilla R-OGD lacks the ability to adapt to benign environments, and the $\calO(\sqrt{T})$ bound is overly conservative in scenarios where the loss functions do not vary significantly. 
 
In this chapter, we present Riemannian online learning algorithms that can replace the dependence on $T$ with the gradient variation $V_T$ in achievable regret. The gradient variation $V_T$ is often much smaller in benign environments and can be empirically computed via the doubling trick~\citep{cesa1997how}. First, we introduce the Riemannian Online Corrected Extra Gradient Descent (R-OCEG) algorithm and analyze its dynamic regret bound on Riemannian manifolds with bounded sectional curvature. Then by employing the meta-expert framework, we present the Riemannian Online Adaptive Gradient Variation (R-OAGV) algorithm, where an almost optimal step size of R-OCEG can be achieved without requiring prior knowledge of $P_T$.  We summarize the regret bounds in Table~\ref{table:chap5-regret}.

\begin{table}[tbp]
  \centering
  \begin{tabular}{c c}
      \toprule
       {Algorithm} &  {Dynamic Regret} \\
      \hline
      R-OCEG & $\calO\left( \eta (\zeta_0+\tilsigma_0) V_T + \frac{D^2 + 2D P_T}{2 \eta} \right)$  \\ 
      Euclidean &  \multirow{2}*{$\calO\left( \eta V_T+ \frac{D^2+2D P_T}{\eta} \right)$} \\
      \citep{zhao2020dynamic}& \\
      \midrule
      R-OAGV & $\tilde\calO\left(\sqrt{(\zeta_0+\tilsigma_0)\big(\frac{1 + P_T}{\delta^2\sigma_0} + V_T\big)(1 + P_T)}\right)$ \\
      Euclidean &  \multirow{2}*{$\tilde\calO\left(\sqrt{\big(1 + P_T + V_T\big)(1 + P_T)}\right)$} \\
      \citep{zhao2020dynamic} & \\
      \bottomrule
     \end{tabular}
     \caption{Regret bounds for the R-OCEG and R-OAGV. $\zeta_0$, $\sigma_0$ and $\tilsigma_0$ are curvature related constants defined in~\eqref{eq:chap5-constant}. $\tilde{\calO}$ denotes the Big $\calO$ with omission of the $\calO(\log \log T)$ term.}
     \label{table:chap5-regret}
\end{table}
\section{The Algorithm: Riemannian Extra Gradient}
For a gsc-convex set $\K$, the Riemannian Online Corrected Extra Gradient Descent algorithm addresses the scenario where the strategy points $x_t$ are chosen within $$
\K_\delta := \{x:\  d(x, \K) \leq \delta\}
$$
where $d(x, \K) := \inf_{y \in \K} d(x, y)$, and the comparator $u_t$ lies in $\K$, as detailed below.

\begin{mybox}{Riemannian Online Corrected Extra Gradient Descent (R-OCEG)}
{\bf Initialize} Riemannian manifold $\M$, convex set $\K\subseteq\M$, initial point $y_0 \in \K$, step size $\eta> 0$, discrepancy $\delta$, bound $M>0$ such that $\|M_t\|\le M$,  for all $t \in [T]$.

\medskip

For $t=1,2,\dots,T$, the learner  DO
\begin{itemize}
    \item The learner updates with an optimism term $M_t$, and projects back to $\K_{\delta M}$
    \begin{align*}
    \begin{cases}
        x'_t = \exp_{\mathbf{y}_t}(-\eta M_t) \\ 
        x_t = \proj_{\K_{\delta M}}(x_t');
    \end{cases}
    \end{align*}
    \item The learner plays $x_t$, suffers loss $\bff_t (x_t)$ and receives the whole function $\bff_t$;
    \item Compute $\nabla \bff_t(x'_t)$ and update
    \[y_{t+1} =\proj_{\K} \left( \exp_{x_t'} \left( -\eta \nabla \bff_t(x'_t) + \expinv{x'_t}{y_t} \right) \right). \]
\end{itemize}
\end{mybox}
For the further analysis, we impose the following assumptions.
\begin{assumption}\label{asm:chap5-curvature-bound}
  The Riemannian manifold $\M$ is complete and simply connected. There exist constants $\unka \le \ovka$ such that the sectional curvature of $\M$ lies in $[\unka, \ovka]$.
  \end{assumption}

\begin{assumption}\label{asm:chap5-fea-sol}
	There exists $x^* \in \K$ such that  $ x^* = \arg\min \sum_{t=1}^T \bff_t(x) $.
\end{assumption}

\begin{assumption}\label{asm:chap5-bdd}
	The set $\K$ is  uni-gsc-convex  with a  diameter $D+2\delta M<\bfD(\ovka)$.
\end{assumption}

\begin{assumption}\label{asm:chap5-cvx}
  The functions $\bff_t$ are gsc-convex and $G$-gsc-Lipschitz on $\K_{\delta M}$, i.e., there exists  $G>0$ such that $\|\grad \bff_t(x)\| \leq G$ for all $t\in [T]$ and $x\in \K_{\delta M}$. 
\end{assumption}

\begin{assumption}\label{asm:chap5-smooth}
  The loss functions $\bff_t$ are $L$-gsc-smooth on $\M$, i.e., there exists  $L>0$ such that $\|\grad \bff_t(x) - \Gamma_y^x\nabla \bff_t(y)\| \leq Ld(x,y)$ for all $t\in [T]$ and $x,y\in \M$. 
\end{assumption}

\section{Dynamic Regret under Gradient Variation}
In this section, we perform a dynamic analysis of the R-OCEG algorithm. For simplicity, we define
\begin{align}\label{eq:chap5-constant}
    & \zeta_0 = \zeta(\unka, D + 2\delta M) \nonumber \\
    & \sigma_0 = \sigma(\ovka, D + 2\delta M) \nonumber \\
    & \tilsigma_0 = \tilsigma(\ovka, D + 2\delta M)
\end{align} 
where $\zeta,\sigma$ and $\tilsigma$ are defined as in~\eqref{eq:chap2-zeta},~\eqref{eq:chap2-sigma}, and~\eqref{eq:chap3-tilsigma}.

\begin{theorem}\label{thm:chap5-roceg}
    Suppose Assumptions~\ref{asm:chap5-curvature-bound}–\ref{asm:chap5-smooth} hold. Let $ M_t = \nabla\bff_{t-1}(y_t) $ and $M=G$. Then, the dynamic regret bound of the R-OCEG algorithm satisfies
    \begin{align*}
        \dregret(u_1, u_2, \dots, u_T) \leq \eta (\zeta_0+\tilsigma_0) V_T + \frac{D^2 + 2D P_T}{2 \eta},
    \end{align*}
    for any step size $\eta \leq \min \left\{\frac{\sigma_0 \delta }{1 + \sqrt{1+ 2 (\zeta_0+\tilsigma_0)\sigma_0 \delta^2  L^2}}, \frac{\bfD(\ovka)}{6G}\right\}$ and for any  comparator sequence $\{u_1, u_2, \dots, u_T\} \subset \K$.
\end{theorem}

\begin{remark}
    Theorem~\ref{thm:chap5-roceg} establishes a dynamic regret bound of $$
    \calO\left(\eta (\zeta_0 + \tilsigma_0) V_T + \frac{D^2 + 2D P_T}{2 \eta}\right)
    $$
    which is a gradient-variation bound independent of the time horizon $T$. When prior knowledge of $V_T$ is available, the dynamic regret bound can be refined to
    \begin{align*}
        \calO\left( \sqrt{(\zeta_0 + \tilsigma_0)V_T}(1 + P_T) + (1 + P_T)\frac{1}{\delta} \right).
    \end{align*}
    In the static setting, i.e., $P_T = 0$, the corresponding static regret bound becomes $\calO(\sqrt{V_T} + \frac{1}{\delta})$.
\end{remark}

\subsection{Proof of Theorem~\ref{thm:chap5-roceg}}
We first argue the well-definedness of the projection in the algorithm. Let $$
\tilde y_{t+1} = \exp_{x_t'} \left(-\eta \nabla \bff_t(x_t') + \expinv{x_t'}{y_t}\right).
$$
By Assumption~\ref{asm:chap5-bdd}, the diameter of $\K_{\delta M} = \K_{\delta G}$ is at most $D + 2\delta G \le \frac{1}{2}\bfD(\ovka)$. Thus by Theorem~\ref{thm:chap2-conjugate}, $\K_{\delta G}$ is uni-gsc-convex.
For $d(x_t', \K_{\delta G})$, we have
\[
d(x_t', \K_{\delta G}) \leq d(x_t', y_t) \leq \eta G \leq \frac{\bfD(\ovka)}{2},
\]
as $\eta \leq \frac{\bfD(\ovka)}{2(G + 2M)} = \frac{\bfD(\ovka)}{6G} $. Similarly, for $d(\tilde y_{t+1}, \K)$, we have
\begin{align*}
    d(\tilde y_{t+1}, \K) \leq & d(\tilde y_{t+1}, y_t) \leq d(\tilde y_{t+1}, x_t) + d(y_t, x_t) \\
    \leq & \|-\eta \nabla \bff_t(x_t') + \eta \Gamma_{y_t}^{x_t'} \nabla \bff_{t-1}(y_t) \| + \eta G \\
    \leq & 3\eta G \le \frac{\bfD(\ovka)}{2}.
\end{align*}
Therefore, the projection $\proj_{\K_{\delta M}}(x_t')$ and $\proj_{\K}(\tilde y_{t+1})$ is valid and unique.

Back on our analysis, we write
\[
\bff_t(x_t) - \bff_t(u_t) = \left(\bff_t(x_t) - \bff_t(x_t')\right) + \big(\bff_t(x_t') - \bff_t(u_t)\big).
\]
For the first term $\bff_t(x_t) - \bff_t(x_t')$, we have
\begin{align}\label{eq:chap5-bound-first-term}
   \bff_t(x_t) - \bff_t(x_t') = \begin{cases}
       0 \quad \text{if } x_t' \in \K_{\delta M} \\ 
       G d(x_t',x_t) \le Gd(x_t',y_t), \quad\text{otherwise}.
   \end{cases}
\end{align}
For the second term $\bff_t(x_t') - \bff_t(u_t)$, from the geodesic convexity, we have
    \begin{align*}
    \bff_t(x'_t) - \bff_t(u_t) & \leq - \llangle \expinv{x'_t}{u_t}, \nabla \bff_t(x'_t) \rrangle \\
    &= \frac{1}{\eta} \llangle \expinv{x'_t}{u_t}, \expinv{x'_t}{\tilde y_{t+1}} - \expinv{x_t'}{y_t} \rrangle.
    \end{align*}
    For the comparison inequality (Theorem~\ref{thm:chap2-comparison}), we have
    \begin{align*}
        & \llangle \expinv{x'_t}{u_t}, \expinv{x'_t}{\tilde y_{t+1}} \rrangle \\ 
        \le & \frac{1}{2\eta} \Big( \zeta_0 d^2(x_t', \tilde y_{t+1}) + d^2(x'_t, u_t) - d^2(\tilde y_{t+1}, u_t) \Big) 
    \end{align*}
    and 
    \begin{align*}
         \llangle \expinv{x_t'}{u_t}, \expinv{x_t'}{y_t} \rrangle \ge \frac{1}{2\eta} \Big(\sigma_0 d^2(x'_t, y_t) + d^2(x'_t, u_t) - d^2(y_t, u_t) \Big).
    \end{align*}
    The above two inequalities make that
    \begin{align*}
    &\bff_t(x'_t) - \bff_t(u_t) \\ 
    \le & \frac{1}{2\eta} \Big(\zeta_0 d^2(x_t', \tilde y_{t+1}) - \sigma_0 d^2(x'_t, y_t) + d^2(y_t, u_t) - d^2(\tilde y_{t+1}, u_t)   \Big) \\
    = & \frac{\zeta_0 }{2\eta} \| -\eta \nabla \bff_t(x'_t)  + \eta \Gamma^{x'_t}_{y_t} \nabla \bff_{t-1}(y_{t-1}) \|^2 \\ 
    & -\frac{1}{2\eta}\Big( \sigma_0 d^2(x'_t, y_t) + d^2(y_t, u_t) - d^2(\tilde y_{t+1}, u_t) \Big).
\end{align*}
Applying Theorem~\ref{thm:chap3-proj-error} to $\tilde y_{t+1} = \exp_{x_t'} \left(-\eta \nabla \bff_t(x_t') + \expinv{x_t'}{y_t}\right)$, we have
\begin{align*}
    d^2(y_{t+1}, u_t)- d^2(\tilde y_{t+1}, u_t) \le & \tilsigma_0 d^2(x_t', \tilde y_{t+1})\\
    =   &\tilsigma_0 \left\| -\eta \nabla \bff_t(x'_t)  + \eta \Gamma^{x'_t}_{y_t} \nabla \bff_{t-1}(y_{t-1}) \right\|^2,
\end{align*}
which implies
\begin{align}\label{eq:chap5-bound-sec-term-1}
    &\bff_t(x_t) - \bff_t(u_t) \nonumber \\ 
    \le & \frac{1}{2\eta} \Big( (\zeta_0+\tilsigma_0) \left\| -\eta \nabla \bff_t(x'_t)  + \eta \Gamma^{x'_t}_{y_t} \nabla \bff_{t-1}(y_{t-1}) \right\|^2\Big) \nonumber\\ 
    & -\frac{1}{2\eta}\Big( \sigma_0 d^2(x'_t, y_t) + d^2(y_t, u_t) - d^2( y_{t+1}, u_t) \Big).
\end{align}

Now we bound the term $\| - \nabla \bff_t(x'_t)  +  \Gamma^{x'_t}_{y_t} \nabla \bff_{t-1}(y_{t-1}) \|^2$ by considering
\begin{align*}
    & \| - \nabla \bff_t(x'_t)  +  \Gamma^{x'_t}_{y_t} \nabla \bff_{t-1}(y_{t-1}) \|^2 \\
    \le & \|- \nabla \bff_t(x'_t) + \Gamma^{x'_t}_{y_t} \nabla \bff_{t}(y_{t-1}) - \Gamma^{x'_t}_{y_t} \nabla \bff_{t}(y_{t-1}) + \Gamma^{x'_t}_{y_t} \nabla \bff_{t-1}(y_{t-1})\|^2 \\
    \le & 2 \|- \nabla \bff_t(x'_t) + \Gamma^{x'_t}_{y_t} \nabla \bff_{t}(y_{t-1})\|^2 + 2 \|- \nabla \bff_{t}(y_{t-1}) +  \nabla \bff_{t-1}(y_{t-1})\|^2.
\end{align*}
By $L$-gsc -smooth of $\bff_t$, we have
\begin{align}\label{eq:chap5-bound-sec-term-2}
    & \| - \nabla \bff_t(x'_t)  +  \Gamma^{x'_t}_{y_t} \nabla \bff_{t-1}(y_{t-1}) \|^2 \nonumber\\ 
    \le & 2L^2d^2(x_t',y_t) + 2 \| \nabla \bff_{t}(y_{t-1}) - \nabla \bff_{t-1}(y_{t-1})\|^2.
\end{align}
Combining~\eqref{eq:chap5-bound-first-term},~\eqref{eq:chap5-bound-sec-term-1} and~\eqref{eq:chap5-bound-sec-term-2}, and summing $t$ from $1$ to $T$, we have
\begin{align*}
    & \dregret(u_1,u_2,\dots,u_n) \\ 
    \le & \eta(\zeta_0+\tilsigma_0) \sum_{t=1}^T \| \nabla \bff_{t}(y_{t-1}) -  \nabla \bff_{t-1}(y_{t-1})\|^2 \\
    & + \frac{1}{2\eta}\sum_{t=1}^T \left( 2\eta( \bff_t(x_t) - \bff_t(x_t')) + (2\eta^2(\zeta_0+\tilsigma_0)L^2- \sigma_0) d^2(x'_t, y_t) \right) \\
    & + \frac{1}{2\eta}\sum_{t=1}^T \left( d^2(y_t, u_t) - d^2( y_{t+1}, u_t) \right)
\end{align*}

Now we analyze 
\begin{align*}
    \begin{cases}
        A : = \eta(\zeta_0+\tilsigma_0) \sum_{t=1}^T \| \nabla \bff_{t}(y_{t-1}) -  \nabla \bff_{t-1}(y_{t-1})\|^2 \\
        B : = \frac{1}{2\eta}\sum_{t=1}^T \left( 2\eta( \bff_t(x_t) - \bff_t(x_t'))\right) \\
        \ \ \ \ \ \ \ \ \ \ \ + \frac{1}{2\eta}\sum_{t=1}^T  \left( 2\eta^2(\zeta_0+\tilsigma_0)L^2- \sigma_0) d^2(x'_t, y_t) \right) \\ 
        C : =\frac{1}{2\eta}\sum_{t=1}^T \left( d^2(y_t, u_t) - d^2( y_{t+1}, u_t) \right)
    \end{cases}
\end{align*}
term by term. 
\begin{itemize}
\item[(i)] It is straightforward to note that 
\begin{align*}
    A \le \eta(\zeta_0+\tilsigma_0) V_T.
\end{align*}
\item[(ii)] For the term $C$, we have
\begin{align*}
   & \sum_{t=1}^T \frac{1}{2\eta} \big(d^2(y_t, u_t) - d^2(y_{t+1}, u_t)\big) \\
   &\le  \frac{d^2(y_1, u_1)}{2\eta} + \sum_{t=2}^T \frac{d^2(y_t, u_t) - d^2(y_t, u_{t-1})}{2\eta} \\
   &\le \frac{D^2}{2\eta} + 2D \sum_{t=2}^T \frac{d(u_t, u_{t-1})}{2\eta}\\
   &= \frac{D^2 + 2D P_T}{2\eta}.
\end{align*}
\item[(iii)]We discuss $B$ in two cases. 
\begin{enumerate}
    \item[(a)] If $x'_t \in \K_{\delta G}$, we have $\bff_t(x_t) - \bff_t(x_t') = 0$. Since 
\[\eta \leq \frac{\sigma_0 \delta }{1 + \sqrt{1+ 2 (\zeta_0+\tilsigma_0)\sigma_0 \delta^2  L^2}} \le \frac{1}{\sqrt{2(\zeta_0+\tilsigma_0)L^2}},\]
we have
\begin{align*}
    &  2\eta( \bff_t(x_t) - \bff_t(x_t')) + (2\eta^2(\zeta_0+\tilsigma_0)L^2- \sigma_0) d^2(x'_t, y_t)  \\
    = & (2\eta^2(\zeta_0+\tilsigma_0)L^2- \sigma_0) d^2(x'_t, y_t) \le 0.
\end{align*}
\item[(b)] If $x'_t \not \in \K_{\delta G}$, we have $d(x_t',y_t) \ge \delta G$ and
\begin{align*}
    &  2\eta( \bff_t(x_t) - \bff_t(x_t')) + (2\eta^2(\zeta_0+\tilsigma_0)L^2- \sigma_0) d^2(x'_t, y_t)  \\
    \le & \left(2\eta G + (2\eta^2(\zeta_0+\tilsigma_0)L^2- \sigma_0)d(x_t',y_t)\right)d(x_t',y_t).
\end{align*}
Since for any 
$\eta \leq \frac{\sigma_0 \delta }{1 + \sqrt{1+ 2 (\zeta_0+\tilsigma_0)\sigma_0 \delta^2  L^2}}$
the function
\begin{align*}
    h(\eta,\lambda):= 2\eta G+2\eta^2L^2(\zeta_0+\tilsigma_0)\lambda -\sigma_0\lambda \le 0
\end{align*}
for any $\lambda \ge \delta G$, we conclude that for all $t\in[T].$
\begin{align*}
     2\eta( \bff_t(x_t) - \bff_t(x_t')) + (2\eta^2(\zeta_0+\tilsigma_0)L^2- \sigma_0) d^2(x'_t, y_t)  \le 0, 
\end{align*}
\end{enumerate}
The cases (a) and (b) imply that $B \le 0.$
\end{itemize}

Combining the analysis of $A,B$ and $C$, we have
\begin{align*}
    \dregret(u_1, u_2, \dots, u_T) \leq \eta (\zeta_0+\tilsigma_0) V_T + \frac{D^2 + 2D P_T}{2 \eta},
\end{align*}
which completes the proof.

\section{Meta-Expert Adaptation}

From Theorem~\ref{thm:chap5-roceg}, the optimal step size is given by
\begin{align*}
    \eta = \sqrt{\frac{D^2 + 2DP_T}{(\zeta_0 + \tilsigma_0)V_T}}. 
\end{align*}
However, without knowledge of $P_T$, we must tune the optimal step size individually for each specific $P_T$, and a general optimal bound for all comparators cannot be guaranteed. To address this limitation, we introduce the Meta-Expert framework. In this framework, we construct a step size pool such that, for any possible sequence of comparators, there exists a step size in the pool that is nearly optimal. We then run multiple expert algorithms, each using a step size chosen from the pool. A meta-algorithm evaluates the performance of all expert algorithms and selects the best-performing expert.

\subsection{Tracking the best expert}
Tracking the best expert is a classical online learning problem in Euclidean space over $T$ rounds. In each round $t$, $N$ experts produce a loss vector $\bfl_t \in \R^N$, where $\ell_{t,i}$ represents the loss of the $i$-th expert. The strategy in each iteration is to choose a weight vector $\bfw_t \in \Delta_N := \{\bfw \in \R^N:\  w_i \ge 0, \sum_i w_i = 1\}$ to minimize the meta-regret
\begin{align*}
    \sum_{t=1}^T \llangle \bfl_t, \bfw_t \rrangle - \sum_{t=1}^T \ell_{t,i} = \sum_{t=1}^T \left(\sum_{j=1}^N \ell_{t,j} w_{t,j} - \ell_{t,i}\right), \quad \forall i \in [N].
\end{align*}

A solution to the above tracking expert problem is the Optimistic Hedge method first proposed in \cite{srygkanis2015fast}, which updates $\bfw_{t+1} \in \Delta_N$ by
\begin{align*}
    w_{t+1, i} \propto \exp\left( -\beta \left( \sum_{s=1}^t \ell_{s,i} + m_{t+1, i} \right) \right), \quad \forall i \in [N],
\end{align*}
where $\beta$ is the step size, and $\bfm_{t+1} \in \R^N$ is called the optimistic vector. The meta-regret of Optimistic Hedge is given by the following lemma.
\begin{lemma}\label{lemma:chap5-ohedge}(\cite{srygkanis2015fast}). The meta-regret of Optimistic Hedge is upper bounded by
\begin{align*}
    & \sum_{t=1}^T \langle \bfl_t, \bfw_t \rangle - \ell_{t,i} \\
    \le &\frac{2 + \log N}{\beta} + \beta \sum_{t=1}^T \|\bfl_t - \bfm_t\|_\infty^2 - \frac{1}{4\beta} \sum_{t=2}^T \|
\bfw_t - \bfw_{t-1}\|_1^2.
\end{align*}
\end{lemma}

\subsection{Riemannian Online Adaptive Gradient Variation Algorithm}
The meta-expert adaptation of the Riemannian Online Corrected Extra Gradient Descent, namely the Riemannian Online Adaptive Gradient Variation (R-OAGV) is presented as follows.
\begin{mybox}{R-OAGV: Meta Algorithm}
{\bf Initialize}  manifold $\M$, learning rate $\beta$, step size pool $\mathcal{H} = \{\eta_i\}_{i\in[N]}$, initial point $x_0$ and initial weights $w_{0,1}=w_{0,2}=\dots=w_{0,N} = 1/N$.
\medskip

For $t=1,2,\dots,T$, the learner  DO
\begin{itemize}
    \item Receive $x_{t,i}$ from $N$ expert algorithms with step size $\eta_i$;
    \item Set $\bar x_t = \arg\min_{x} \sum_{i=1}^N w_{t-1,i} d^2(x,x_{t,i})$;
    \item Update $w_{t,i} \propto e^{\big(-\beta(\sum_{s=1}^{t-1}\ell_{s,i} + m_{i,t})\big)}$ by
    \begin{align*}
        \begin{cases}
            \ell_{t,i} = \llangle  \nabla \bff_t(x_t) , \expinv{x_t}{x_{t,i}} \rrangle\\
            m_{t,i} = \llangle \nabla \bff_{t-1}(\bar x_t) , \expinv{\bar x_t}{x_{t,i}} \rrangle;\\
        \end{cases}
    \end{align*}
    \item Set $x_t = \arg\min_{x}\sum_{i=1}^N w_{t,i} d^2(x,x_{t,i})$.
\end{itemize}
\end{mybox}

\begin{mybox}{R-OAGV: Expert Algorithm}
{\bf Initialize} Manifold $\M$, feasible set $\K$ and step size $\eta_i$ from the pool $\mathcal{H}$.
\medskip

For $t=1,2,\dots,T$, the learner  DO
\begin{itemize}
    \item Send $x_{t,i}$ to the meta algorithm;
    \item Update $x_{t,i}$ with the rule in the R-OCEG with step size $\eta_i$. 
\end{itemize}
\end{mybox}

In the R-OAGV algorithm, the expert algorithms run $N$ instances of the R-OCEG algorithm, each with a different step size $\eta_i$. The meta-algorithm tracks the best-performing expert using the Optimistic Hedge method with specified loss and optimistic vector
\begin{align*}
    & \ell_{t,i} = \llangle \nabla \bff_t(x_t), \expinv{x_t}{x_{t,i}} \rrangle, \\
    & m_{t,i} = \llangle \nabla \bff_{t-1}(\bar{x}_t), \expinv{\bar{x}_t}{x_{t,i}} \rrangle.
\end{align*}
The final strategy is determined by the Fréchet mean
\[
x_t = \arg\min_{x} \sum_{i=1}^N w_{t,i} d^2(x, x_{t,i}),
\]
which represents the weighted centroid on the Riemannian manifold.

We now present the achievable dynamic regret of the R-OAGV algorithm.
\begin{theorem}\label{thm:chap5-roagv}
    Setting
    \begin{align*}
        & \beta = \min \left\{ \sqrt{\frac{2 + \log N}{3D^2 V_T}}, \sqrt{\frac{\sigma_0^2}{12(D^4 L^2 + D^2 G^2 \zeta_0^2)}} \right\}\\ 
        & N = \left\lceil \frac{1}{2} \log_2 \frac{8 \zeta_0 \sigma_0^2 \delta^2 G^2 T}{D^2(1 + (1 + 2 \zeta_0 \sigma_0 \delta^2 L^2)^{\frac{1}{2}})^2} \right\rceil + 1 \\
        & \mathcal{H} = \left\{ \eta_i = 2^{i-1} \sqrt{\frac{D^2}{8 (\zeta_0+\tilsigma_0) G^2 T}} \mid i \in [N] \right\}.
    \end{align*}
    Under Assumptions~\ref{asm:chap5-curvature-bound}–\ref{asm:chap5-smooth}, the regret of R-OAGV satisfies
\[
\dregret(u_1,u_2,\dots,u_T)= \tilde{\mathcal{O}} \left( \sqrt{(\zeta_0+\tilsigma_0) \left(V_T + \frac{1 + P_T}{\delta^2\sigma_0^2} \right) (1 + P_T)} \right).
\]
\end{theorem}

\subsection{Proof of Theorem~\ref{thm:chap5-roagv}}
In the R-OAGV algorithm, the dynamic regret can be upper bounded and decomposed as
\begin{align*}
        &\quad \sum_{t=1}^T \bff_t(x_t) - \bff_t(u_t) \\ 
        &= \underbrace{\sum_{t=1}^T \bff_t(x_t) - \bff_t(x_{t,i})}_{\mathtt{meta-regret}} +  \underbrace{\sum_{t=1}^T \bff_t(x_{t,i}) - \bff_t(u_t)}_{\mathtt {expert-regret}}.
\end{align*}
where the expert-regret is just the dynamic regret of R-OCEG with step size $\eta_i$, which has been analyzed in Theorem~\ref{thm:chap5-roceg}.

The following lemma provides an upper bound of the meta-regret.
\begin{lemma}\label{lemma:chap5-metareg}
    Under Assumptions~\ref{asm:chap5-curvature-bound}–\ref{asm:chap5-smooth}, the regret of the R-OAGV satisfies
\begin{align*}
   & \sum_{t=1}^T \bff_t(x_t) - \sum_{t=1}^T \bff_t(x_{t,i}) \\ 
   \leq & \frac{2 + \log N}{\beta} + 3D^2 \beta (V_T + G^2) \\
   & + \sum_{t=2}^T \left( \frac{3\beta}{\sigma_0^2 } (D^4 L^2+ D^2 G^2 \zeta_0^2) - \frac{1}{4\beta} \right) \|\mathbf{w}_t - \mathbf{w}_{t-1}\|_1^2. 
\end{align*}
\end{lemma}
\begin{proof}

From gsc-convexity, we have
\begin{align*}
    \bff_t(x_t) - \bff_t(x_{t,i}) \leq -\left\langle \nabla 
    \bff_t(x_t), \expinv{x_t}{x_{t,i}} \right\rangle.
\end{align*}
Since $x_t$ is the Fr\'echet mean
\[
x_t = \arg\min_{x} \sum_{j=1}^N w_{t,j} d^2(x, x_{t,j}),
\]
the gradient of $\sum_{j=1}^N 
w_{t,i} d^2(x, x_{t,i})$ vanishes at $x_t$, i.e.,
\begin{align*}
    \sum_{j=1}^N w_{t,j}\expinv{x_t}{x_{t,j}} = 0.
\end{align*}
This implies
\begin{align}\label{eq:chap5-metaregsc-1}
    & \bff_t(x_t) - \bff_t(x_{t,i}) \nonumber \\
    \le & \llangle \nabla \bff_t(x_t), \sum_{j=1}^N w_{t,j} \expinv{x_t}{x_{t,j}} \rrangle - \llangle \nabla \bff_t(x_t), \expinv{x_t}{x_{t,i}} \rrangle \nonumber \\
    =  & \sum_{j=1}^N w_{t,j} \ell_{t,j} - \ell_{t,i} = \llangle \mathbf{w}_t, \bfl_t \rrangle - \ell_{t,i}.
\end{align}
In this case, we apply Lemma~\ref{lemma:chap5-ohedge} to~\eqref{eq:chap5-metaregsc-1} and obtain
\begin{align}\label{eq:chap5-metaregsc-2}
    & \sum_{t=1}^T \bff_t(x_t) - \bff_t(x_{t,i}) \nonumber \\
    \le & \frac{2 + \log N}{\beta} + \beta \sum_{t=1}^T \|\bfl_t - \bfm_t\|_\infty^2 - \frac{1}{4\beta} \sum_{t=2}^T \|\bfw_t - \bfw_{t-1}\|_1^2.
\end{align}

Next we bound $\|\boldsymbol{\ell}_t - \mathbf{m}_t\|_\infty^2$ in terms of the gradient-variation $V_T$ and $\|\mathbf{w}_t - \mathbf{w}_{t-1}\|_1^2$. We have
\begin{align*}
    & \|\bfl_t - \bfm_t\|_\infty^2 \\ 
    = & \max_{j \in [N]} (\ell_{t,j} - m_{t,j})^2 \\
    = & \max_{j \in [N]} \left( \llangle \nabla \bff_t(x_t), \expinv{x_t}{x_{t,j}} \rrangle - \llangle \nabla \bff_{t-1}(\bar x_t), \expinv{\bar x_t}{x_{t,j}} \rrangle \right)^2 \\
    = & \max_{j \in [N]} \Big( \llangle \nabla \bff_t(x_t), \expinv{x_t}{x_{t,j}} \rrangle - \llangle \nabla \bff_{t-1}(x_t), \expinv{x_t}{x_{t,j}} \rrangle \\
    & \quad \quad \quad + \llangle \nabla \bff_{t-1}(x_t), \expinv{x_t}{x_{t,j}} \rrangle - \llangle \Gamma_{\bar x_t}^{x_t}  \nabla \bff_{t-1}(\bar x_t), \expinv{x_t}{x_{t,j}} \rrangle \\
    & \quad \quad \quad + \llangle \Gamma_{\bar x_t}^{x_t} \nabla \bff_{t-1}(\bar x_t), \expinv{x_t}{x_{t,j}} \rrangle - \llangle \nabla \bff_{t-1}(\bar x_t), \expinv{\bar x_t}{x_{t,j}} \rrangle \Big)^2.
\end{align*}
Due to the inequality of $(a+b+c)^2\le 3a^2+3b^2+3c^2$, we have
\begin{align*}
& \|\bfl_t - \bfm_t\|_\infty^2 \\ 
\le & 3 \max_{i \in [N]} \Big( \llangle \nabla \bff_t(x_t)- \nabla \bff_{t-1}(x_t), \expinv{x_t}{x_{t,j}} \rrangle ^2 \\
& \quad \quad \quad + \llangle \nabla \bff_{t-1}(x_t) - \Gamma_{\bar x_t}^{x_t}  \nabla \bff_{t-1}(\bar x_t), \expinv{x_t}{x_{t,j}} \rrangle^2\\
& \quad \quad \quad + \llangle \Gamma_{\bar x_t}^{x_t} \nabla \bff_{t-1}(\bar x_t), \expinv{x_t}{x_{t,j}} - \expinv{\bar x_t}{x_{t,j}} \rrangle^2 \Big).
\end{align*}
Following from the $L$-gsc-smoothness, we have
\begin{align}\label{eq:chap5-metaregsc-3}
    & \|\bfl_t - \bfm_t\|_\infty^2 \nonumber \\
    \leq & 3 D^2 \sup_{\mathbf{x} \in \mathcal{\K}} \|\nabla \bff_t(x) - \nabla \bff_{t-1}(x)\|^2 + 3 D^2 L^2 d(x_t, \bar{x}_t)^2 \nonumber \\
    & +3 G^2 \max_{j\in[N]}\|\expinv{x_t}{x_{t,j}} - \expinv{\bar x_t}{x_{t,j}}\|^2.
\end{align}
From Lemma~\ref{thm:chap2-tau}, we have
\begin{align}\label{eq:chap5-metaregsc-4}
    \|\expinv{x_t}{x_{t,j}} - \expinv{\bar x_t}{x_{t,j}}\| \le \zeta_0 d(x_t,\bar x_t).
\end{align}

Now we bound the distance $d(x_t,\bar x_t)$. We define the function $\mathbf{h}_t(x) = \sum_{j=1}^N w_{t,i} d^2(x, x_{t,i})$. From Lemma~\ref{lemma:chap2-hessian-d}, we know that $\mathbf{h}_t$ is $\sigma_0$-strongly gsc-convex over $\K$. Consequently, we have
\begin{align}\label{eq:chap5-metaregsc-5}
    d(x_t,\bar x_t) \le & \frac{1}{\sigma_0} \| \nabla \mathbf h_t(x_t) - \nabla \mathbf h_t(\bar x_t) \| \nonumber \\
    \le & \frac{1}{\sigma_0} \| \nabla \mathbf h_t(\bar x_t)\| \nonumber \\
    = & \frac{1}{\sigma_0} \|  \sum_{j=1}^N w_{t,j} \expinv{\bar x_t}{x_{t,j}} \|.
\end{align}
Since it holds \[\bar x_t = \arg\min_{x} \sum_{i=1}^N w_{t-1,i} d^2(x,x_{t,i}),\]
we have
\begin{align*}
     \sum_{j=1}^N w_{t-1,j}\expinv{\bar x_t}{x_{t,j}} = 0.
\end{align*}
Hence, we write~\eqref{eq:chap5-metaregsc-5} as
\begin{align}\label{eq:chap5-metaregsc-6}
    d(x_t,\bar x_t) \le & \frac{1}{\sigma_0}\| (w_{t,j}-w_{t-1,j}) \expinv{\bar x_t}{x_{t,j}}\| \nonumber \\
    & \le \frac{D}{\sigma_0}\|\bfw_t - \bfw_{t-1}\|_1.
\end{align}
Combining~\eqref{eq:chap5-metaregsc-2}-\eqref{eq:chap5-metaregsc-5}, we finally get 
\begin{align*}
    & \sum_{t=1}^T \bff_t(x_t) - \sum_{t=1}^T \bff_t(x_{t,i}) \\ 
   \leq & \frac{2 + \log N}{\beta} + 3D^2 \beta (V_T + G^2) \\
   & + \sum_{t=2}^T \left( \frac{3\beta}{\sigma_0^2 } (D^4 L^2+ D^2 G^2 \zeta_0^2) - \frac{1}{4\beta} \right) \|\mathbf{w}_t - \mathbf{w}_{t-1}\|_1^2,
\end{align*}
which completes the proof. \hfill$\square$
\medskip

We are now in a place to complete the proof of Theorem~\ref{thm:chap5-roagv}.

\noindent\textit{Proof of Theorem~\ref{thm:chap5-roagv}.} 
The optimal step size of R-OCEG is
\[
\eta^* = \min \left\{ \frac{\sigma_0\delta}{1 + (1 + 2(\zeta_0+\tilsigma_0)\sigma_0 \delta^2 L^2)^{\frac{1}{2}}}, \sqrt{\frac{D^2 + 2D P_T}{2(\zeta_0+\tilsigma_0) V_T}} \right\}.
\]

Based on Assumption~\ref{asm:chap5-cvx}, we know $V_T$ has an upper bound as $$V_T = \sum_{t=2}^T \sup_{x \in \K} \|\nabla \bff_t(x) - \nabla \bff_{t-1}(x)\|^2 \leq 4G^2 T.$$ Therefore, $\eta^*$ can be bounded by
\[
\sqrt{\frac{D^2}{8(\zeta_0+\tilsigma_0) G^2 T}} \leq \eta^* \le \frac{\sigma_0\delta}{1 + (1 + 2(\zeta_0+\tilsigma_0)\sigma_0 \delta^2 L^2)^{\frac{1}{2}}}.
\]

According to the construction of $\mathcal{H}$, it holds
\begin{align*}
   &  \min \mathcal{H} = \sqrt{\frac{D^2}{8(\zeta_0+\tilsigma_0) G^2 T}} \\
   & \max \mathcal{H} \geq \frac{\sigma_0\delta}{1 + (1 + 2(\zeta_0+\tilsigma_0)\sigma_0 \delta^2 L^2)^{\frac{1}{2}}}.
\end{align*}
Therefore, there always exists $i^* \in [N]$ such that $\eta_{i^*} \leq \eta^\star \leq 2\eta_{i^*} $. We can bound the regret of the $i^*$-th expert by
\begin{align*}
    & \sum_{t=1}^T \bff_t(x_t) - \sum_{t=1}^T \bff_t(u_t) \\ 
    \le & \eta_{i^*} (\zeta_0+\tilsigma_0) V_T + \frac{D^2 + 2D P_T}{2\eta_{i^*}} \\ 
    \le & \eta^*\zeta V_T + \frac{D^2 + 2D P_T}{\eta^*}.
\end{align*}
Thus, we have
\begin{align}\label{eq:chap5-raogv-1}
    & \sum_{t=1}^T \bff_t(x_t) - \sum_{t=1}^T \bff_t(u_t) \nonumber \\ 
    \leq & \sqrt{\frac{D^2 + 2D P_T}{2(\zeta_0+\tilsigma_0) V_T}} (\zeta_0+\tilsigma_0) V_T \nonumber \\ 
    & + (D^2 + 2D P_T)\left\{ \sqrt{\frac{2(\zeta_0+\tilsigma_0) V_T}{D^2 + 2D P_T}}+\frac{1 + (1 + 2(\zeta_0+\tilsigma_0) \sigma_0 \delta^2 L^2)^{\frac{1}{2}}}{\delta\sigma_0} \right\} \nonumber \\
    = & \frac{3}{2} \sqrt{(D^2 + 2D P_T) (\zeta_0+\tilsigma_0) V_T} \nonumber \\
      & + (D^2 + 2D P_T) \frac{1 + (1 + 2(\zeta_0+\tilsigma_0) \sigma_0 \delta^2 L^2)^{\frac{1}{2}}}{\delta\sigma_0}. 
\end{align}

Since the dynamic regret can be decomposed as the sum of the meta-regret and the expert-regret, we obtain
\begin{align*}
    & \sum_{t=1}^T \bff_t(x_t) - \sum_{t=1}^T \bff_t(u_t) \\
    = & \sum_{t=1}^T \bff_t(x_t) - \sum_{t=1}^T \bff_t(x_{t,i^*}) + \sum_{t=1}^T \bff_t(x_{t,i^*}) - \sum_{t=1}^T \bff_t(u_t).
\end{align*}
Applying Lemma~\ref{lemma:chap5-metareg} with $\beta \leq \sqrt{\frac{\sigma_0^2}{12(D^4 L^2 + D^2 G^2 \zeta_0^2)}}$, we have
\[
\left( \frac{3\beta}{\sigma_0} (D^4 L^2 + D^2 G^2 \zeta_0^2) - \frac{1}{4\beta} \right) \leq 0,
\]
and
\[
\sum_{t=1}^T f_t(\mathbf{x}_t) - \sum_{t=1}^T f_t(\mathbf{x}_{t,i}) \leq \frac{2 + \log N}{\beta} + 3\beta D^2 (V_T + G^2).
\]

We need to consider two cases based on the value of $\beta$.  
If $$\sqrt{\frac{2 + \log N}{3D^2 (V_T + G^2)}} \leq \sqrt{\frac{\sigma_0^2}{12(D^4 L^2 + D^2 G^2 \zeta_0^2)}},$$ then
\[
\sum_{t=1}^T f_t(\mathbf{x}_t) - \sum_{t=1}^T f_t(\mathbf{x}_{t,i}) \leq 2\sqrt{3D^2 (V_T + G^2)(2 + \log N)}.
\]
Otherwise, we have
\[
\sum_{t=1}^T f_t(\mathbf{x}_t) - \sum_{t=1}^T f_t(\mathbf{x}_{t,i}) \leq \frac{2(2 + \log N)}{\sigma_0} \sqrt{12(D^4 L^2 + D^2 G^2 \zeta_0^2)}.
\]
In sum, we have
\begin{align}\label{eq:chap5-raogv-2}
    & \sum_{t=1}^T f_t(\mathbf{x}_t) - \sum_{t=1}^T f_t(\mathbf{x}_{t,i}) \nonumber\\
    \le & \max \Bigg\{ 2\sqrt{3D^2 (V_T + G^2)(2 + \log N)},  \nonumber \\
     &\ \ \ \ \ \ \ \ 2(2 + \log N) \sqrt{12(D^4 L^2 + D^2 G^2 \zeta^2)}  \Bigg\}  \nonumber \\
    = & \tilde\calO(\sqrt{1+V_T}).
\end{align}
The last equality follows from $N = \calO(\log T)$, which implies $\log N = \calO(\log \log T) = \tilde{\calO}(1)$.

Combining~\eqref{eq:chap5-raogv-1} and~\eqref{eq:chap5-raogv-2}, we have
\begin{align*}
    & \sum_{t=1}^T f_t(\mathbf{x}_t) - \sum_{t=1}^T f_t(\mathbf{u}_t) \\
    \le & \tilde\calO(\sqrt{1+V_T}) + \frac{3}{2} \sqrt{2(D^2 + 2D P_T) (\zeta_0+\tilsigma_0) V_T} \\ 
    &+ (D^2 + 2D P_T) \frac{1 + (1 + 2(\zeta_0+\tilsigma_0)\sigma_0 \delta^2 L^2)^{\frac{1}{2}}}{\delta\sigma_0} \\
    = &  \tilde\calO(\sqrt{1+V_T})  + \mathcal{O} \left( \sqrt{(\zeta_0+\tilsigma_0) (V_T + \frac{1 + P_T}{\sigma_0^2\delta^2})(1 + P_T)} \right) \\
    = & \tilde\calO \left( \sqrt{(\zeta_0+\tilsigma_0) (V_T + \frac{1 + P_T}{\sigma_0^2\delta^2})(1 + P_T)} \right),
\end{align*}
which completes the proof.
\end{proof}

\section{Bibliographical Remarks}

Theorems~\ref{thm:chap5-roceg} and~\ref{thm:chap5-roagv} are collected from~\cite{hu2023minimizing}. These results extend the online extragradient framework from Euclidean spaces to Riemannian manifolds, maintaining the same dependency order on $V_T$ and $P_T$. The key distinction is that the Riemannian OCEG algorithm requires a discrepancy $\delta$ and set $\K_\delta$ for the projection. This study of dynamic regret over Riemannian manifolds builds on the foundation of dynamic regret in Euclidean spaces. \cite{zinkevich2003online} introduced the concept of dynamic regret for the Euclidean OGD method applied to convex functions, and \cite{mokhtari2016online} derived the dynamic regret for strongly convex functions. Additionally, \cite{zhang2017improved} extended the dynamic regret of the OGD to convex and smooth functions. Recent advancements in Euclidean dynamic regret include the OGD with a restarting technique~\citep{besbes2015non} and online Frank-Wolfe learning~\citep{wan2023improved}.

 To achieve a tighter bound, \cite{zhang2018adaptive} first introduced a meta-expert framework to the OGD algorithm, achieving an optimal dynamic regret bound without prior knowledge of the path length $P_T$. Building on this work, \cite{zhao2020dynamic} applied the meta-expert framework to the optimistic mirror descent algorithm, incorporating a novel online optimistic hedge technique in the meta-algorithm. The work of~\cite{zhao2020dynamic} yielded a gradient-variation dynamic regret bound, a small-loss dynamic regret bound, and a best-of-both-worlds dynamic regret bound in Euclidean space. Those meta-expert framework above requires $\log(T)$ gradient queries per iteration. Most recently, \cite{zhao2024adaptivity} improved the framework by enabling gradient sharing among experts, thereby achieving the optimal dynamic regret with only one gradient query per iteration.

\chapter{Riemannian Online Optimistic Gradient Descent}\label{chap:chap6}

In the previous chapter, we introduced the Riemannian Online Corrected Extragradient (R-OCEG) algorithm for dynamic regret. The extragradient framework requires two gradient computations per iteration: one at the extrapolated point $x_t'$ and the other at $y_t$. In this chapter, we present the Riemannian Online Optimistic Gradient Descent (R-OOGD) algorithm, which extends the optimistic framework from Euclidean spaces to Riemannian manifolds. The R-OOGD algorithm achieves a dynamic regret bound similar to that of the R-OCEG algorithm while requiring only one gradient computation per iteration.  

We will also introduce the meta-expert adaptation for the R-OOGD algorithm, which eliminates the need for an optimal step size that depends on prior knowledge of $P_T$. This adaptation results in the Adaptive Online Optimistic Gradient Descent method (R-AOOGD). The R-AOOGD achieves the same regret bound while requiring only half of the number of the gradient queries. We summarize the regret bounds and gradient query comparisons in Table~\ref{tab:chap6-regret}.

\begin{table}[t]
\centering
\begin{tabular}{ccc}
\hline
\toprule
\multirow{2}{*}{{Algorithm}} &   {Dynamic} &  Gradient \\
&  {Regret} &  {Queries} \\
R-OOGD & $\calO\left(\frac{\zeta_1^2}{\sigma_1}   \eta V_T + \frac{P_T}{\eta} \right)$ & 1 \\
R-OCEG &  $\calO\left( \eta (\zeta_0+\tilsigma_0) V_T + \frac{P_T}{\eta} \right)$ & 2 \\
\hline
R-AOOGD & $\tilde\calO\Big(\frac{\zeta_1}{\sqrt{\sigma_1}}\sqrt{\left(\frac{1+P_T}{\sigma_0}+V_T\right)(1+P_T)}\Big)$ & $N+2$\\
R-OAGV & $\tilde\calO\left(\sqrt{(\zeta_0+\tilsigma_0)\big(\frac{1 + P_T}{\delta^2\sigma_0} + V_T\big)(1 + P_T)}\right)$& $2N'+2$\\
\bottomrule
\end{tabular}  
\caption{Regret bounds and gradient consumption of the R-OOGD algorithm. The constants $\zeta_0$, $\tilsigma_0$ are curvature-related parameters defined in~\eqref{eq:chap5-constant}. The constants $\zeta_1$, $\sigma_1$ are curvature-related parameters defined in~\eqref{eq:chap6-constant}. $\tilde{\calO}$ denotes the Big $\calO$ with omission of the $\calO(\log \log T)$ term. The numbers $N$ and $N'$ represent the number of experts in the R-OCEG and R-OOGD algorithms, respectively.}
\label{tab:chap6-regret}
\end{table}

\section{The Algorithm: Riemannian  Optimistic Descent}
We present the Riemannian Online Optimistic Gradient Descent (R-OOGD) algorithm below. The key idea of R-OOGD is to use the past gradient as an optimistic vector incorporating historical information by parallel transporting it between $x_{t-1}$ and $x_t$. By leveraging the past gradient, R-OOGD reduces the number of gradient queries, requiring only half as many queries as R-OCEG in Chapter~\ref{chap:chap5}.

\begin{mybox}{Riemannian Online Optimistic Gradient Descent Algorithm (R-OOGD)}
{\bf Initialize} Riemannian manifold $\M$, convex set $\K\subseteq\M$, step size $\eta$, initial point $x_{-1} = x_0 = x_1\in \K$.

\medskip

For $t=1,2,\dots,T$, the learner  DO
\begin{itemize}
    \item Play $x_t$ and receive $\nabla \bff_t(x_t)$;
    \item Assign $g_t = 2 \nabla \bff_t(x_t) - \Gamma^{x_t}_{x_{t-1}} \nabla \mathbf{f}_{t-1}(x_{t-1}) $;
    \item Update $x_{t+1} = \exp_{x_t}(-\eta g_t)$.
\end{itemize}
\end{mybox}

For further analysis, we impose the following assumptions.
\begin{assumption}\label{asm:chap6-curvature-bound}
  The Riemannian manifold $\M$ is complete and simply connected. There exist constants $\unka \le \ovka$ such that the sectional curvature of $\M$ lies in $[\unka, \ovka]$.
  \end{assumption}

\begin{assumption}\label{asm:chap6-fea-sol}
	There exists   $x^* \in \K$ such that  $ x^* = \arg\min \sum_{t=1}^T \bff_t(x) $.
\end{assumption}

\begin{assumption}\label{asm:chap6-bdd}
	The set $\K$ is  uni-gsc-convex   with a diameter $D<\frac{1}{2}\bfD(\ovka)$.
\end{assumption}

\begin{assumption}\label{asm:chap6-cvx}
  The functions $\bff_t$ are gsc-convex and $G$-gsc-Lipschitz on $\K$, i.e., there exists   $G>0$ such that $\|\grad \bff_t(x)\| \leq G$ for all $t\in [T]$ and $x\in \K$. 
\end{assumption}

\begin{assumption}\label{asm:chap6-smooth}
  The loss functions $\bff_t$ are $L$-gsc-smooth on $\K$, i.e., there exists   $L>0$ such that $\|\grad \bff_t(x) - \Gamma_y^x\nabla \bff_t(y)\| \leq Ld(x,y)$ for all $t\in [T]$ and $x,y\in \K$. 
\end{assumption}

\begin{assumption}\label{asm:chap6-iteration}
        All iterations of the R-OOGD algorithm lie in the set $\K$.
\end{assumption}
\section{Achievable  Regret}
We establish the dynamic regret bound for the R-OOGD algorithm. For simplicity, we define the constants
\begin{align}\label{eq:chap6-constant}
   & \zeta_1 = \zeta(\unka, D), \nonumber \\
   & \sigma_1 = \sigma(\ovka, D),
\end{align}
where $\zeta$ and $\sigma$ are as defined in~\eqref{eq:chap2-zeta} and~\eqref{eq:chap2-sigma}.

\begin{theorem}\label{thm:chap6-roogd}
    Suppose that Assumptions \ref{asm:chap6-curvature-bound}-\ref{asm:chap6-iteration} hold. Then, the dynamic regret bound of the R-OOGD algorithm satisfies
    \begin{align}
    \dregret(u_1,u_2,\dots,u_T) \le \frac{D^2+2DP_T}{\eta} + \eta \frac{4\zeta_1^2}{\sigma_1} (G^2+V_T), 
    \end{align}
for any step size $\eta \le \frac{\sigma_1}{4\zeta_1 L}$ and comparator sequence $\{u_1, u_2, \dots, u_T\} \subset \K$.
\end{theorem}
\begin{remark}
Theorem~\ref{thm:chap6-roogd} establishes a dynamic regret bound of $$
\calO\left(\frac{D^2 + 2DP_T}{\eta} + \eta \frac{4\zeta_1^2}{\sigma_1} (G^2 + V_T)\right).
$$
Furthermore, it achieves $$\calO((1 + P_T)\sqrt{V_T})$$ dynamic regret and an $\calO(\sqrt{V_T})$ static regret when prior knowledge of $V_T$ is available. 
\end{remark}

\subsection{Proof of Theorem~\ref{thm:chap6-roogd}}
We first introduce a lemma about the bi-Lipschitz condition of the exponential map.
\begin{lemma}[\cite{ahn2020nesterov}]\label{lemma:chap6-lipexp}
        Let $A,B,C$ be points on Riemannian manifold $\M$ with sectional curvatures upper bounded by $\ovka \ge 0$. If $d(A,C) \le \frac{1}{2}\bfD(\ovka)$, then 
        \begin{align*}
            \| \expinv{A}{B}- \expinv{A}{C} \|  \le \frac{2}{\sqrt{\sigma(\ovka,d(A,B))}} d(B,C). 
        \end{align*}
\end{lemma}

Now we begin our proof.

\noindent\textit{Proof of Theorem~\ref{thm:chap6-roogd}.} 

     To ease the notation, we define $v_t = \sup_{x\in\K} \| \nabla \bff_t(x)- \nabla \bff_{t-1}(x) \|^2$, $\nabla_t = \nabla\bff_t(x_t)$ and $\Gamma_t = \Gamma_{x_t}^{x_{t+1}}$. By the gsc-convexity of $\bff_{t+1}$, we have
       \begin{align}\label{eq:chap6-oogd-1}
           \bff_{t+1}(x_{t+1}) - \bff_{t+1}(u_{t+1}) \le \langle \expinv{x_{t+1}}{u_{t+1}}, - \nabla_{t+1} \rangle.
        \end{align}
        Applying Theorem~\ref{thm:chap2-comparison} in the geodesic triangle $\triangle x_{t+1}u_{t+1} x_t$ we have,
        \begin{align*}
            & 2\langle  \expinv{x_{t+1}}{u_{t+1}} , \expinv{x_{t+1}}{x_t}  \rangle \\
            \ge &  d^2(x_{t},u_{t+1}) - d^2(x_{t+1},u_{t+1}) + \sigma_1 d^2(x_{t+1},x_t).
        \end{align*}
        Notice that $x_{t+1} = \exp_{x_t} (-2\eta \nabla_t + \eta \Gamma_{t-1} \nabla_{t-1}) $, which gives us 
        \begin{align*}
            \expinv{x_{t+1}}{x_t} = \eta ( \Gamma_t (2\nabla_t - \Gamma_{t-1} \nabla_{t-1}) ).
        \end{align*}
        Thus, we have
        \begin{align} \label{eq:chap6-oogd-ge0}
            0  \le &  \langle  \expinv{x_{t+1}}{u_{t+1}} ,  \Gamma_t (2\nabla_t - \Gamma_{t-1} \nabla_{t-1}) \rangle  \nonumber \\
            & +\frac{1}{2\eta} (d^2(x_{t+1},u_{t+1}) - d^2(x_{t},u_{t+1})) - \frac{\sigma_1}{2\eta} d^2(x_{t+1},x_t).
        \end{align}
         Combining \eqref{eq:chap6-oogd-1} and \eqref{eq:chap6-oogd-ge0}, we have
        \begin{align}\label{eq:chap6-ftsum}
            &\bff_{t+1}(x_{t+1}) - \bff_{t+1}(u_{t+1}) \nonumber \\ 
            \le &  \langle \expinv{x_{t+1}}{u_{t+1}}, - \nabla_{t+1} + \Gamma_t (2\nabla_t - \Gamma_{t-1} \nabla_{t-1}) \rangle  \nonumber \\
            & - \frac{\sigma_1}{2\eta} d^2(x_{t+1},x_t) +\frac{1}{2\eta} (d^2(x_{t+1},u_{t+1}) - d^2(x_{t},u_{t+1})) \nonumber\\
            = & \langle \expinv{x_{t+1}}{u_{t+1}}, - \nabla_{t+1} +  \Gamma_t \nabla_t \rangle \nonumber \nonumber\\
            & - \langle \expinv{x_{t+1}}{u_{t+1}} ,  \Gamma_t (\nabla_t - \Gamma_{t-1} \nabla_{t-1}) \rangle \nonumber\\
            & +\frac{1}{2\eta} (d^2(x_{t+1},u_{t+1}) - d^2(x_{t},u_{t+1})) - \frac{\sigma_1}{2\eta} d^2(x_{t+1},x_t).
        \end{align}

        In the following, we analyze the terms
        \begin{align}\label{eq:chap6-term}
         -\langle \expinv{x_{t+1}}{u_{t+1}} ,  \Gamma_t (\nabla_t - \Gamma_{t-1} \nabla_{t-1}) \rangle - \frac{\sigma_1}{2\eta}d^2(x_t,x_{t+1}).
        \end{align}   
        For simplicity, we denote
        \begin{align*}
            & A_t = \langle \expinv{x_t}{u_{t+1}} , \nabla_t - \Gamma_{t-1} \nabla_{t-1} \rangle, \\
            & B_t = \langle \expinv{x_t}{u_t} ,  \nabla_t - \Gamma_{t-1} \nabla_{t-1} \rangle, \\
            & C_t =  \langle \expinv{x_{t+1}}{u_{t+1}} ,  \Gamma_t (\nabla_t - \Gamma_{t-1} \nabla_{t-1}) \rangle.
        \end{align*}
        By above notations, we rewrite \eqref{eq:chap6-term} as
        \begin{align}\label{eq:chap6-oogd-start}
            &  - \langle \expinv{x_{t+1}}{u_{t+1}} ,  \Gamma_t (\nabla_t - \Gamma_{t-1} \nabla_{t-1}) \rangle - \frac{\sigma_1}{2\eta}d^2(x_t,x_{t+1})  \nonumber \\
             = & (-C_t + A_t) +(B_t-A_t) - B_t - \frac{\sigma_1}{2\eta} d^2(x_{t+1},x_t).
        \end{align}
        By Theorem~\ref{thm:chap2-tau}, we have 
        \begin{align}
             & -C_t + A_t \nonumber \\
             = & \langle -\expinv{x_{t+1}}{u_{t+1}} + \Gamma_t\expinv{x_t}{u_{t+1}},  \Gamma_t (\nabla_t - \Gamma_{t-1} \nabla_{t-1}) \rangle \nonumber\\
             \le & \zeta_1 d(x_{t+1},x_t)\| \nabla_t - \Gamma_{t-1} \nabla_{t-1} \| \nonumber \\
             \le & \frac{\zeta_1^2}{\sigma_1} \eta \|\nabla_t - \Gamma_{t-1} \nabla_{t-1} \|^2 + \frac{\sigma_1}{4\eta}d^2(x_t,x_{t+1}).
        \end{align}
        The latter inequality is due to the Young's inequality $\langle a,b\rangle \le \frac{\alpha\|a\|^2}{2} + \frac{\|b\|^2}{2\alpha}$. 
         Also, By Lemma \ref{lemma:chap6-lipexp}, we have
        \begin{align}
             B_t-A_t = & \langle  -\expinv{x_t}{u_{t+1}} + \expinv{x_t}{u_t} ,  \nabla_t - \Gamma_{t-1} \nabla_{t-1} \rangle \nonumber \\
             \le & \frac{2}{\sqrt \sigma_1}d(u_t,u_{t+1}) \|\nabla_t - \Gamma_{t-1} \nabla_{t-1} \| \nonumber \\
             \le & \frac{1}{\sigma_1} \eta  \|\nabla_t - \Gamma_{t-1} \nabla_{t-1} \|^2 + \frac{d^2(u_{t+1},u_t)}{\eta} \nonumber \\
             \le & \frac{1}{\sigma_1} \eta  \|\nabla_t - \Gamma_{t-1} \nabla_{t-1} \|^2 + \frac{d(u_{t+1},u_t)D}{\eta}.
        \end{align}
        Since $\bff_t$ is gsc-$L$-smooth, we have
        \begin{align} \label{eq:chap6-oogd-end}
        & \|\nabla_t - \Gamma_{t-1} \nabla_{t-1} \|^2  \nonumber\\ 
        \le & 2 \| \nabla_t - \nabla\bff_{t-1}(x_t) \|^2 +2\| \nabla\bff_{t-1}(x_t) - \Gamma_{t-1} \nabla_{t-1} \|^2  \nonumber\\
        \le &  2v_t +  2L^2d^2(x_t,x_{t-1}).
        \end{align}
        Putting \eqref{eq:chap6-oogd-start}-\eqref{eq:chap6-oogd-end} together, we have
        \begin{align*}
            & \bff_{t+1}(x_{t+1}) - \bff_{t+1}(u_{t+1}) \\
            & \le -B_{t+1} + B_t +\frac{1}{2\eta}(d^2(x_{t+1},u_{t+1}) - d^2(x_{t},u_{t+1})) \\
            & \quad + \frac{2(1+\zeta_1^2)}{\sigma_1} \eta v_t  +\frac{2L^2(1+\zeta_1^2)}{\sigma_1} \eta d(x_t,x_{t-1}) \\
            &\quad + \frac{d(u_t,u_{t+1})D}{\eta} - \frac{\sigma_1}{4\eta}d^2(x_t,x_{t+1}),
        \end{align*}
        which implies
        \begin{align}\label{eq:tobesum}
            & \bff_{t+1}(x_{t+1}) - \bff_{t+1}(u_{t+1}) \nonumber \\
            \le &  - B_{t+1} + B_t +\frac{1}{2\eta}(d^2(x_{t+1},u_{t+1}) - d^2(x_{t},u_{t})) \nonumber \\
            & + \frac{2(1+\zeta_1^2)}{\sigma_1} \eta v_t  +\frac{2L^2(1+\zeta_1^2)}{\sigma_1} \eta d^2(x_t,x_{t-1}) \nonumber \\
            &  + \frac{2 d(u_t,u_{t+1})D}{\eta} - \frac{\sigma_1}{4\eta}d^2(x_t,x_{t+1}).
        \end{align}
        Summing \eqref{eq:tobesum} from $t=0$ to $T-1$ together, we have
        \begin{align*}
            &\dregret(u_1,u_2,\dots,u_T) = \sum_{t=0}^{T-1} \bff_{t+1}(x_{t+1}) - \bff_{t+1}(u_{t+1}) \\
            & \le  -B_{T} + B_0 + \frac{1}{2\eta} d^2(x_{T},u_{T}) - \frac{1}{2\eta} d^2(x_{0},u_{0})\\
            & \quad + \sum_{t=0}^{T-1} \big( \frac{2L^2(1+\zeta_1^2)}{\sigma_1}\eta d^2(x_t,x_{t-1}) - \frac{\sigma_1}{4\eta}d^2(x_t,x_{t+1}) \big) \\
            & \quad + \frac{2(1+\zeta_1^2)}{\sigma_1} \eta V_T  +  \frac{2D P_T}{\eta}. \\
            & \le  -B_{T} + B_0 + \frac{1}{2\eta} d^2(x_{T},u_{T}) +  \frac{2L^2(1+\zeta_1^2)}{\sigma_1}\eta d^2(x_0,x_{-1}) \\
            & \quad + \sum_{t=0}^{T-1} \big( \frac{2L^2(1+\zeta_1^2)}{\sigma_1}\eta d^2(x_t,x_{t+1}) - \frac{\sigma_1}{4\eta}d^2(x_t,x_{t+1}) \big) \\
            & \quad + \frac{2(1+\zeta_1^2)}{\sigma_1} \eta V_T  +  \frac{2D P_T}{\eta}.
        \end{align*}
        Since $\eta \le \frac{\sigma_1}{4\zeta_1L}$, we have $\frac{4L^2\zeta_1^2\eta}{\sigma_1} \le  \frac{\sigma_1}{4\eta} $. Therefore, we have
        \begin{align*}
            & \dregret(u_1,u_2,\dots,u_T)  \\
            \le & - B_{T} + B_0 + \frac{1}{2\eta} d^2(x_{T},u_{T}) +  \frac{2L^2(1+\zeta_1^2)}{\sigma_1}\eta d^2(x_0,x_{-1}) \\
            & + \frac{2(1+\zeta_1^2)}{\sigma_1} \eta V_T  + \frac{2D P_T}{\eta}.
        \end{align*}
        As $x_{-1}=x_0=x_1$, we can see that $ \nabla_{0} = \nabla_{-1} $ and $d(x_0,x_{-1}) = 0$. In this way, we can see that 
        \begin{align*}
            &\dregret(u_1,u_2,\dots,u_T)  \\
            \le & \langle \expinv{x_{T}}{u_{T}} , -\nabla_{T} + \Gamma_{x_{T-1}}\nabla_{T-1} \rangle  + \frac{1}{2\eta}d^2(x_{T},u_{T}) + \frac{4\zeta_1^2}{\sigma_1} \eta V_T  +  \frac{2D P_T}{\eta}\\
            \le & 2DG + \frac{D^2}{2\eta} + \frac{4\zeta_1^2}{\sigma_1} \eta V_T  +  \frac{2D P_T}{\eta}\\
            \le & \frac{D^2 + 2D P_T}{\eta} +  \frac{4\zeta_1^2}{\sigma_1}   \eta (V_T + G^2),
        \end{align*}
        which completes our proof. \hfill$\square$
\section{Optimistic Meta-expert Adaptation}
In this section, we employ the meta-expert framework to R-OOGD as we have done in Chapter~\ref{chap:chap5}, resulting in the Riemannian Adaptive Online Optimistic Gradient Descent method (R-AOOGD). The R-AOOGD approaches optimal regret without requiring prior knowledge of the path length $P_T$. The algorithm is presented below.

\begin{mybox}{R-AOOGD: Meta Algorithm}
{\bf Initialize}  manifold $\M$, learning rate $\beta$, step size pool $\mathcal{H} = \{\eta_i\}_{i\in[N]}$, initial point $x_0$ and initial weights $w_{0,1}=w_{0,2}=\dots=w_{0,N} = 1/N$.
\medskip

For $t=1,2,\dots,T$, the learner  DO
\begin{itemize}
    \item Receive $x_{t,i}$ from $N$ expert algorithms with step size $\eta_i$;
    \item Set $\bar x_t = \arg\min_{x} \sum_{i=1}^N \bfw_{t-1,i} d^2(x,x_{t,i})$;
    \item Update $\bfw_{t,i} \propto e^{\big(-\beta(\sum_{s=1}^{t-1}\bfl_{s,i} + \bfm_{i,t})\big)}$ by
    \begin{align*}
        \begin{cases}
            \bfl_{i,t} = \llangle  \nabla \bff_t(x_t) , \expinv{x_t}{x_{t,i}} \rrangle\\
            \bfm_{i,t} = \llangle \nabla \bff_t(\bar x_t) , \expinv{\bar x_t}{x_{t,i}} \rrangle;\\
        \end{cases}
    \end{align*}
    \item Set $x_t = \arg\min_{x}\sum_{i=1}^N \bfw_{t,i} d^2(x,x_{t,i})$.
\end{itemize}
\end{mybox}

\begin{mybox}{R-AOOGD: Expert Algorithm}
{\bf Initialize} Manifold $\M$, feasible set $\K$ and step size $\eta_i$ from the pool $\mathcal{H}$.
\medskip

For $t=1,2,\dots,T$, the learner  DO
\begin{itemize}
    \item Send $x_{t,i}$ to the meta algorithm;
    \item Set $g_t = 2 \nabla \bff_t(x_{t,i}) - \Gamma^{x_{t,i}}_{x_{t-1,i}} \nabla \bff_{t-1}(x_{t-1,i})$;
    \item Update $x_{t+1,i} = \exp_{x_{t,i}}(-\eta_i g_t)$.
\end{itemize}
\end{mybox}

The following theorem provides the dynamic regret bound of the R-AOOGD algorithm.

\begin{theorem}\label{thm:chap6-aoogd}
 Suppose that Assumptions \ref{asm:chap6-curvature-bound}-\ref{asm:chap6-iteration} hold.
Set 
\begin{align*}
    \mathcal{H} &=\Bigg \{ \eta_i = 2^{i-1} \sqrt{\frac{\sigma_1 D^2}{16\zeta_1^2 G^2 T}}\Bigg \}, \\
    \beta &= \min\Big( \sqrt{\frac{\sigma_1}{12D^4L^2+D^2G^2\zeta_1^2}} , \sqrt{\frac{2+\log N}{3D^2(V_T+G^2)}}\Big), \\
    N &= \Big\lceil \frac{1}{2}\log_2\big(\frac{\sigma_1 G^2 T}{D^2 L^2}\big) \Big\rceil+1. 
\end{align*}
Then the R-AOOGD algorithm incurs the dynamic regret
\begin{align*}
\dregret(u_1,u_2,\dots,u_T) \le \tilde \calO\Big(\frac{\zeta_1}{\sqrt{\sigma_1}}\sqrt{\left(\frac{1+P_T}{\sigma_1}+V_T\right)(1+P_T)}\Big).
\end{align*}
\end{theorem}

In Theorem~\ref{thm:chap6-aoogd}, we establish a regret bound of $$ \tilde\calO\Big(\sqrt{(1 + V_T + P_T)(1 + P_T)}\Big)$$ with the geometric scaling factor $\frac{\zeta_1}{\sqrt{\sigma_1}}$. This result aligns with the findings for R-OAGV in Chapter~\ref{chap:chap5} and its counterpart in Euclidean spaces~\citep{zhao2020dynamic}.

We compare the number of gradient queries between the R-AOOGD and R-OAGV algorithms. In the R-AOOGD algorithm, the $N$ expert algorithms query $N$ gradients per iteration, while the meta-algorithm queries $2$ gradients per iteration. Therefore, the total number of gradient queries in each iteration of the R-AOOGD algorithm is $N + 2$.

For the R-OAGV algorithm, the algorithm requires 
$$
N' = \Big\lceil \frac{1}{2}\log_2\Big(\frac{4\sigma_1 G^2 T}{D^2 L^2}\Big) \Big\rceil + 1
$$ expert algorithms. In this case, the $N'$ expert algorithms query $2N'$ gradients per iteration, and the meta-algorithm queries $2$ gradients per iteration. Thus, the total number of gradient queries per iteration is $2N' + 2$.

Given the fact that $N = N' + 1$, our R-AOOGD algorithm achieves the same order of regret bound, as the R-OAGV algorithm while utilizing only half the number of gradients. We summarize the results in Table~\ref{tab:comp}.

\begin{table}[t]
\centering
\begin{tabular}{c|c|c}
\hline
Algorithm & R-AOOGD & R-OAGV \\
\hline
Number of & \multirow{2}{*}{$N= \Big\lceil \frac{1}{2}\log_2\big(\frac{\sigma_1 G^2 T}{D^2 L^2}\big) \Big\rceil+1$} & \multirow{2}{*}{$N' = N+1$} \\
Experts & & \\
\hline
Gradient & \multirow{2}{*}{$N+2$} & \multirow{2}{*}{$2N+4$} \\
Queries & & \\
\hline
DReg & \multicolumn{2}{c}{$\tilde\calO\Big(\sqrt{(1+V_T+P_T)(1+P_T)}\Big)$} \\
\hline
\end{tabular}  
\caption{Comparison between R-AOOGD and R-OAGV}
\label{tab:comp}
\end{table}

\subsection{Proof of Theorem~\ref{thm:chap6-aoogd}}
 We follow the idea to of decomposing the dynamic regret into the meta-regret and expert-regret as in the proof of Theorem~\ref{thm:chap5-roagv}. For any $ i\le N $, it holds that
    \begin{align*}
        &\quad \sum_{t=1}^T \bff_t(x_t) - \bff_t(u_t) \\ 
        &= \underbrace{\sum_{t=1}^T \bff_t(x_t) - \bff_t(x_{t,i})}_{\mathtt{meta-regret}} +  \underbrace{\sum_{t=1}^T \bff_t(x_{t,i}) - \bff_t(u_t)}_{\mathtt {expert-regret}}.
    \end{align*}
    Applying Lemma~\ref{lemma:chap5-metareg}, we obtain the bound of the meta-regret as
    \begin{align*}
        & \sum_{t=1}^T \bff_t(x_t) - \bff_t(x_{t,i})\\
        \le &  \frac{2+\log N}{\beta} + 3D^2\beta(V_T+G^2) + \\
        & +\sum_{t=2}^T\big( \frac{3\beta}{\sigma_1}(D^4L^2+D^2G^2\zeta_1^2)- \frac{1}{4\beta} \big)\| \bfw_t - \bfw_{t-1}\|_1^2\\
        \le & \max\Big( 2\sqrt{3D^2(V_T+G^2)(2+\log N)}, \\
        &\qquad\qquad\qquad \frac{2(2+\log N)}{\sigma_1}\sqrt{12(D^4L^2+D^2G^2\zeta_1^2)} \Big).
    \end{align*}
    
    Moreover, according to the dynamic regret in Theorem \ref{thm:chap6-roogd}, for any index $i$ with step size $\eta_i$, we have
    \begin{align*}
        \sum_{t=1}^T \bff_t(x_{t,i}) - \bff_t(u_t)
        \le \frac{D^2+2DP_T}{\eta_i} + \frac{4\zeta_1^2}{\sigma_1}\eta_i(V_T+G^2).
    \end{align*}
    Our step size pool $\mathcal{H} = \Big\{ \eta_i = 2^{i-1} \sqrt{\frac{D^2}{16\zeta_1^2 G^2 T}} \Big\}$ ensures that
    \begin{align*}
        \begin{cases}
            \min{\mathcal{H}} = \sqrt{\frac{D^2}{16\zeta_1^2 G^2 T}} \le \sqrt{\frac{D^2+2DP_T}{4\zeta_1^2 (G^2+V_T)}},\\
            \max{\mathcal{H}} \ge \frac{\sigma_1}{4 \zeta_1L}.
        \end{cases}
    \end{align*}
    So for the optimal step size $\eta^* = \min(\sqrt{\frac{D^2+2DP_T}{4\zeta_1^2 (G^2+V_T)}}, \frac{\sigma_1}{4 \zeta_1L})$, there exists $i^* \le N$ such that $\eta_{i^*} \le \eta^* \le 2 \eta_{i^*}$. Taking $i=i^*$, we bound the expert-regret as
    \begin{align*}
        &\bff_t(x_{t,i^*}) - \bff_t(u_t) \\
        \le & \frac{D^2+2DP_T}{\eta_{i^*}} + \frac{4\zeta_1^2}{\sigma_1}\eta_{i^*}(V_T+G^2)\\
        \le & \frac{4\zeta_1^2}{\sigma_1}(V_T+G^2) \sqrt{\frac{D^2+2DP_T}{4\zeta_1^2 (G^2+V_T)}} \\
        & + (D^2+2DP_T) (\sqrt{\frac{4\zeta_1^2 (G^2+V_T)}{D^2+2DP_T}} + \frac{4\zeta_1 L}{\sigma_1})\\
        \le  & \frac{4\zeta_1}{\sqrt{\sigma_1}}\sqrt{(D^2+2DP_T)((V_T+G^2) )}  + (D^2+2DP_T) \frac{4\zeta_1 L}{\sigma_1}.
    \end{align*}
    Combining meta-regret and expert-regret together, we finally get
    \begin{align*}
        \sum_{t=1}^T \bff_t(x_t) - \bff_t(u_t) = \tilde\calO(\frac{\zeta_1}{\sqrt{\sigma_1}}\sqrt{\left(\frac{1+P_T}{\sigma_1}+V_T\right)(1+P_T)})
    \end{align*}
    which completes our proof. 
\section{Bibliographical Remarks}

Theorems~\ref{thm:chap6-roogd} and~\ref{thm:chap6-aoogd} are sourced from~\cite{wang2023riemannian}. These results extend online optimistic algorithms from Euclidean spaces to Riemannian manifolds, preserving the same dependence on $V_T$ and $P_T$. The key distinction is that, in the Riemannian setting, iterations must remain within the strategy set to ensure feasibility. 

Optimistic algorithms for Euclidean online learning were first proposed in~\cite{rakhlin2013online}, who introduced the online optimistic mirror descent algorithm and analyzed its static regret. Dynamic regret bounds were subsequently developed in~\cite{jadbabaie15online, zhao2020dynamic}. More recent advancements can be found in~\cite{mertikopoulos2018optimistic, daskalakis2017training, kangarshahi2018let, flaspohler2021online, chen2024optimistic}.

\backmatter
\printbibliography
\end{document}